\documentclass[a4paper,10pt]{article}
\usepackage{amsmath}
\usepackage{amssymb}
\usepackage{amsthm}
\usepackage{amsfonts}
\usepackage{graphicx,capt-of}
\usepackage{xcolor,microtype,tikz,needspace}
\usetikzlibrary{arrows.meta,decorations.pathreplacing}
\usepackage{enumitem}

\usepackage[colorlinks=true]{hyperref}
\usepackage{sidecap}
\usepackage[mathscr]{euscript}
\usepackage{times}
\usepackage[left=2.5cm, right=2.5cm, top=2.5cm, bottom=2.5cm]{geometry}

\hypersetup{hidelinks,pdftitle={A Global Balance Principle in Bifurcation Theory for Set Contractions},
  pdfauthor={Robert Skiba}}

\newcommand{\TBrev}[1]{#1}

\DeclareMathOperator{\ind}{ind}

\DeclareMathOperator{\sgn}{sgn}

\newcommand{\tm}{\times}
\newcommand{\one}{\mathbf{1}}

\newcommand{\N}{{\mathbb N}}

\newcommand{\R}{{\mathbb R}}

\newcommand{\Z}{{\mathbb Z}}

\newcommand{\cB}{{\mathcal B}}
\newcommand{\cC}{{\mathcal C}}

\newcommand{\cS}{{\mathcal S}}

\newcommand{\cT}{{\mathcal T}}

\newcommand{\fC}{{\mathfrak C}}

\renewcommand{\d}{\,{\mathrm d}}

\newcommand{\fall}{\quad\text{for all }}

\newcommand{\abs}[1]{\left|#1\right|}
\newcommand{\norm}[1]{\left\|#1\right\|}

\newcommand{\iprod}[1]{\langle\!\!\langle#1\rangle\!\!\rangle}

\newtheorem{theorem}{Theorem}[section]
\newtheorem{corollary}[theorem]{Corollary}
\newtheorem*{localcorollary}{Corollary}
\newtheorem{lemma}[theorem]{Lemma}
\newtheorem{prop}[theorem]{Proposition}
\theoremstyle{definition}
\newtheorem{definition}{Definition}[section]
\theoremstyle{remark}
\newtheorem{example}{Example}[section]
\newtheorem{remark}{Remark}[section]
\theoremstyle{plain}
\newtheorem*{hypo*}{Hypothesis}

\newcommand{\cref}[1]{Cor.~\ref{#1}}

\newcommand{\corr}[1]{#1}

\numberwithin{equation}{section}

\newcommand{\col}[2]{#2}

\allowdisplaybreaks

\title{A Global Balance Principle in Bifurcation Theory\\
       for Set Contractions}
\author{Robert Skiba\thanks{Corresponding author\enspace\href{mailto:robert.skiba@mat.umk.pl}{robert.skiba@mat.umk.pl}}\\
	Faculty of Mathematics and Computer Science\\
	Nicolaus Copernicus University in Toru{\'n}\\
	ul.~Chopina 12/18\\
	87-100 Toru{\'n}, Poland}
\date{\today}
\begin{document}
	\maketitle

\vspace{-2em}
\begin{abstract}
We establish a global balance principle for bifurcation from the trivial
branch $x=0$ of the fixed point equation $x=F(x,\alpha)$ in a real Banach space.
We assume a joint Darbo estimate and a first-order expansion in $x$ at
zero, uniform on compact parameter intervals. This allows us to treat
maps that are differentiable in $x$ only at zero.

For the linearization $T(\alpha)=I-D_xF(0,\alpha)$, we relate Nussbaum's
degree for strict set contractions to the parity used in the degree theory
of Fitzpatrick, Pejsachowicz and Rabier. When the critical parameters
(those for which $T(\alpha)$ is not invertible) are isolated, the balance
principle sharpens the Rabinowitz alternative. Consider a connected
component of the closure of the nontrivial solutions. If the jumps in
local degree at its intersections with the trivial branch do not cancel,
the component is unbounded or its closure meets the boundary of the domain.
When critical parameters accumulate or form intervals, we replace individual
jumps by changes in degree across finitely many parameter intervals.

To compute these changes, we construct a local bifurcation function
$\beta$ as the determinant of a Schur complement of $T$. For regular
parameters $a<b$ in its domain, we obtain
$\sigma(T,[a,b])=\operatorname{sgn}(\beta(a)\beta(b))$.
In particular, a sign change of $\beta$ at an isolated interior critical
parameter implies bifurcation there. We also show how to use the
bifurcation function to compute the global balance.

Applying these results to period maps yields local and global bifurcation
criteria for periodic orbits. We conclude by outlining applications to
population models with seasonal growth and spatial dispersal.
\end{abstract}


	\section{Introduction}
	\label{sec:introduction}

	The bifurcation theory of strict set contractions has a long history,
	with established results on local bifurcation, global continuation,
	and the topology of connected solution sets.
	Its development rests on extensions of topological degree and
	fixed-point index beyond compact maps, notably those of Nussbaum
	\cite{nussbaum:71,Nussbaum1972}.
	Stuart and Toland~\cite{stuart:toland:73} gave a spectral formula
	for the fixed-point index of a linear $k$-set contraction.

	Stuart~\cite[Theorem~1.6]{stuart:73} extended the global alternative
	of Rabinowitz~\cite{rabinowitz:71} to nonlinear eigenvalue problems involving
	$k$-set contractions, using odd algebraic multiplicity to detect
	a change of local degree.
	His alternative also allows the parameter to approach the thresholds
	of the region where the contraction estimate ensures applicability
	of the degree, and his applications include differential equations
	on the half-line.
	Thomas~\cite{thomas:73} developed a Krasnosel'skii-type local bifurcation criterion
	for strict set contractions and related the local fixed-point index
	to the spectrum of the derivative.
	His paper also gives a regular-value formula and an axiomatic
	uniqueness result for the degree in the differentiable setting.

	Nussbaum~\cite{Nussbaum1975} established global bifurcation results based directly on
	changes of fixed-point index, without requiring Fr\'echet
	differentiability along the trivial branch.
	One of his criteria obtains such a change from a transition between
	attractivity and ejectivity of the trivial fixed point.
	In his balance theorem~\cite[Theorem~1.2, p.~328]{Nussbaum1975},
	Nussbaum assumes a locally finite exceptional set containing all
	bifurcation parameters. On a bounded component issuing from a point
	with nonzero index jump, the sum of the local index jumps vanishes.
	The abstract results are applied to periodic solutions of delay
	equations, including existence results for prescribed periods.

	L\'opez-G\'omez~\cite{lopezgomez:01,lopezgomez:16} studied related balance principles.
	L\'opez-G\'omez and Sampedro~\cite{lopezgomez:sampedro:24} used the
	Fitzpatrick--Pejsachowicz--Rabier degree for Fredholm maps of index zero.
	Their global theory requires orientability of the family of state derivatives.
	An orientation assigns signs to regular points so that the parity of the
	state derivative along any path joining two such points equals the product
	of their signs. For each bounded component of the augmented solution set,
	the changes in local degree across the associated intervals sum to zero.
	Combining this balance theorem with their local bifurcation theorem,
	they obtained a global alternative of Rabinowitz type.

	{
		A second line of development replaces compactness by approximation-properness.
		Toland~\cite{toland:77} observed that the global alternative of Rabinowitz extends, via Galerkin's method,
		to equations in Hilbert spaces whose nonlinear and linear parts are A-proper, using the generalized degree
		of Browder and Petryshyn~\cite{browder:petryshyn:69}; see also Petryshyn~\cite{petryshyn:78}.
		Webb and Welsh~\cite{webb:welsh:85,webb:welsh:86} and Welsh~\cite{welsh:85,welsh:87} developed this approach
		for equations $Ax-T(\lambda)x-R(x,\lambda)=0$ between possibly different Banach spaces $X$ and $Y$.
		In their alternative, the component issuing from $(0,\lambda_0)$ is unbounded, meets the trivial branch at
		another characteristic value, or approaches an endpoint of the parameter interval on which the A-properness
		hypotheses hold.
		Their remainder condition, $\|R(x,\lambda)\|=o(\|x\|)$ uniformly on bounded parameter intervals, together with
		the continuity of $\lambda\mapsto T(\lambda)$, corresponds to \textup{(H3$'$)} below.
		The required change of degree is detected there by an odd kernel dimension under a transversality condition,
		by an odd algebraic multiplicity under a segment condition~\cite{welsh:87}, or by positivity conditions for
		polynomial families.
		The applications include periodic solutions of ordinary differential equations whose nonlinearity depends on
		the highest derivative.
		The A-proper framework admits more general linear parts, but it requires an approximation scheme and a degree
		that is multivalued in general.

		A third line of development concerns perturbations of nonlinear Fredholm maps.
		Benevieri and Furi introduced an orientation and a degree for Fredholm maps of index
		zero~\cite{benevieri:furi:98,benevieri:furi:00} and used them to obtain local and global bifurcation results
		for continuous families of Fredholm maps~\cite{benevieri:furi:01}.
		Their criterion is a sign jump of the linearization, that is, a change of sign of
		$\det\bigl((T(\lambda)+A)^{-1}T(\lambda)\bigr)$, where $A$ is a finite-rank corrector of $T(\lambda_0)$;
		the bifurcating set is noncompact or returns to the trivial branch at another parameter.
		Conditions for a sign jump, including a condition of Crandall--Rabinowitz type, are given
		in~\cite{benevieri:furi:pera:spadini:03}.
		Benevieri, Calamai and Furi~\cite{benevieri:calamai:furi:05,benevieri:calamai:furi:06} extended the degree to
		$\alpha$-Fredholm maps $g-k$, in which $g$ is Fredholm of index zero and the continuous perturbation $k$
		satisfies $\alpha_p(k)<\omega_p(g)$ locally.
		For $g=I$ this degree agrees with Nussbaum's degree, \TBrev{so each fixed-parameter residual $I_X-F(\cdot,\alpha)$ under \textup{(H2)} belongs to this class in infinite dimensions.}
		On this basis, Benevieri and Calamai~\cite{benevieri:calamai:08} proved global results on atypical
		bifurcation from $\operatorname{Ker}L\times\{0\}$ for equations $Lx+\lambda(h(x)+k(x))=0$, with applications to
		periodic solutions of ordinary differential equations (see also~\cite{benevieri:furi:martelli:pera:05}).
		\TBrev{Stuart~\cite[Theorems~3.8 and~3.10]{stuart:21} obtained global bifurcation for maps $G+K$ at isolated singular points of negative parity. In both results $G$ is $C^1$ with Fredholm state derivative of index zero, and the continuous perturbation $K$ satisfies a measure-of-noncompactness inequality on bounded subsets of each parameter slice. Theorem~3.8 assumes G\^ateaux differentiability of $K$ at zero in the state variable together with conditions (3.15)--(3.16). Theorem~3.10 uses weak Hadamard differentiability and conditions (3.16) and (3.18). The component is unbounded, has distance zero from the boundary, or meets the trivial branch at another bifurcation point.}
		Stuart~\cite{stuart:14} had previously developed the corresponding local theory.
	}

In this paper we study bifurcation problems for strict set contractions
by combining Nussbaum's topological degree, the parity of paths of
Fredholm operators of index zero, and a scalar bifurcation function.

Ize~\cite{ize:76} used sign changes of a reduced determinant to detect
bifurcation. Fitzpatrick and Pejsachowicz~\cite{fitzpatrick:pejsachowicz:91}
proved that Lyapunov--Schmidt reduction preserves local parity at an
isolated singular point. They computed this parity from the signs of the
reduced determinant on either side of the point~\cite[p.~999, Eq.~(11)]{fitzpatrick:pejsachowicz:90}.
L\'opez-G\'omez and Sampedro~\cite{lopezgomez:sampedro:21} identified the
linearization of the reduced equation with a Schur complement.

In the classical reduction, Kielh\"ofer~\cite{Kielhoefer2012} applies the
implicit function theorem to the nonlinear range equation, assuming a
continuous state derivative near the chosen point on the trivial branch.
Our construction requires state derivatives only along the branch.
We use a duality pairing to compute the Schur complement of the
linearization and take its determinant as our local bifurcation function.
With consistent orientations, the endpoint signs give each interval's
contribution to the global balance, even for nonisolated critical parameters.

We consider the fixed point equation
	\[
	u=F(u,\alpha),\qquad (u,\alpha)\in\mathcal U\times A,
	\]
	where $\mathcal U$ is an open neighborhood of zero in a real Banach space $X$
	and $A\subset\mathbb R$ is an interval with nonempty interior.
	The map $F$ is continuous and bounded on bounded cylinders,
	and $F(0,\alpha)=0$. For every bounded interval $J\subset A$,
	we impose the joint Darbo estimate
	\begin{equation}
		\label{eq:intro-joint} \chi\bigl(F(B\times J)\bigr)\leq k_J\chi(B),
		\qquad k_J<1,
	\end{equation}
	for every bounded $B\subset\mathcal U$, where $\chi$ is the Kuratowski
	measure of noncompactness. This ensures admissibility of the degree
	homotopies and compactness of bounded closed solution sets in interior
	cylinders. A common contraction constant for all parameter slices
	does not suffice for~\eqref{eq:intro-joint} (Example~\ref{ex:sc-slices}).

Condition \textup{(H3$'$)} requires a first-order expansion at zero
that is uniform on compact parameter intervals and norm continuity of
$\alpha\mapsto D_1F(0,\alpha)$. In applications, this allows us to treat
maps differentiable in $u$ only at zero, without imposing a Lipschitz
bound on the remainder. These assumptions differ from
Stuart's~\cite{stuart:14,stuart:21}.
To describe the linearization along the trivial branch
and the associated set of critical parameters, we put
	\[
	T(\alpha)=I_X-D_1F(0,\alpha),
	\qquad
	\Sigma=\{\alpha\in A:T(\alpha)\text{ is not invertible}\}.
	\]
For $F(u,\alpha)=\alpha\Gamma(u)$, Fr\'echet differentiability of $\Gamma$
at zero implies \textup{(H3$'$)} (Section~\ref{subsec:global-stuart-comparison}).
In general, without uniformity in $\alpha$, bifurcation can occur even
at a regular parameter (Section~\ref{subsec:global-linearization}).

	As in \cite[Section~5]{lopezgomez:sampedro:24}, $\Sigma$ may have accumulation points.
	At regular $\alpha$, the local degree $d(\alpha)$ at zero is a sign.
	For regular $a<b$, we have $d(b)=d(a)\,\sigma(T,[a,b])$.
	Fitzpatrick and Pejsachowicz~\cite{fitzpatrick:pejsachowicz:90,fitzpatrick:pejsachowicz:91}
	defined the parity $\sigma(T,[a,b])$ as the product of the Leray--Schauder
	degrees at the endpoints of the path regularized by a parametrix.
	They used parity to extend Krasnosel'skii's local bifurcation theorem
	to $C^1$ Fredholm maps. With Rabier, they then developed a degree theory
	based on parity for nonlinear Fredholm maps of index zero
	\cite{fitzpatrick:pejsachowicz:rabier:92,FitPejRab}.
	Pejsachowicz and Rabier extended this theory to $C^1$ Fredholm maps
	\cite{pejsachowicz:rabier:98} (see also~\cite{lopezgomez:sampedro:24}).
	For $T(\alpha)=I_X-S(\alpha)$ with $q_\chi(S(\alpha))<1$,
	Proposition~\ref{prop:sc-fredholm-parity} identifies Fredholm parity with
	the product of the two endpoint signs given by Nussbaum's degree.

	The global balance theorem is formulated for an arbitrary relatively
	closed critical set $\Sigma$.
	Its components may accumulate, and it may contain intervals or
	perfect sets (nonempty closed sets without isolated points, such as Cantor-type sets).
	We distinguish the closure $\mathcal S$ of the nontrivial
	solutions from the augmented set
	$\mathcal S^\sharp=\mathcal S\cup(\{0\}\times\Sigma)$.
	The latter includes all critical trivial points, whether or not
	they are bifurcation points, and is used in the general balance
	theorem.
	For a compact component of $\mathcal S^\sharp$ in $\mathcal U\times\operatorname{int}A$,
	a separating neighborhood $\Omega$ selects the compact set
	$
	K_\Omega
	=\{\alpha\in\Sigma:(0,\alpha)\in\overline\Omega\}.
	$
	We cover $K_\Omega$ by finitely many disjoint intervals $[a_j,b_j]$
	with regular endpoints and $\{0\}\times[a_j,b_j]\subset\Omega$.
	If regular parameters exist, fix one, $\alpha_\ast$, and a sign $\varepsilon_\ast\in\{-1,1\}$.
	For each regular $\alpha$, let $e(\alpha)$ be $\varepsilon_\ast$ times the
	parity of $T$ on the interval joining $\alpha_\ast$ and $\alpha$
	(see~\eqref{eq:closed-critical-transport}).
	Theorem~\ref{thm:block} then gives
	\[
	\sum_j\bigl(e(b_j)-e(a_j)\bigr)
	=\sum_j e(a_j)\bigl(\sigma(T,[a_j,b_j])-1\bigr)=0.
	\]
	The signed balance implies the weaker identity $\prod_j\sigma(T,[a_j,b_j])=1$.

The sum is finite even if $K_\Omega$ has infinitely many components.
At accumulation points, $K_\Omega$ may contain parameters whose trivial
solutions lie outside the enclosed component. For discrete $\Sigma$,
one can select exactly the critical points on that component. A similar
localization holds for a locally finite family of critical components.

	As a consequence, negative parity at an isolated critical parameter in $\operatorname{int}A$
	gives a Rabinowitz-type global alternative.
	The issuing component of $\mathcal S$ is unbounded in $X\times\mathbb R$, \col{blue}{contains another bifurcation point on the trivial branch, or its
	ambient closure meets the boundary of $\mathcal U\times A$}.
Only the initial critical parameter needs to be isolated.

	In Section~\ref{sec:bifurcation-function-parity} we form the Schur complement
	$B(\alpha)$ of the invertible block of $T(\alpha)$ near a critical
	parameter $\alpha_0$ and set $\beta_{\alpha_0}(\alpha)=\det B(\alpha)$.
	For regular $\alpha$ in this neighborhood, a direct factorization yields
	\[
	d(\alpha)=\varepsilon_{\alpha_0}
	\operatorname{sgn}\beta_{\alpha_0}(\alpha),
	\qquad \varepsilon_{\alpha_0}\in\{-1,1\},
	\]
	with one orientation factor independent of $\alpha$.
	Consequently, for regular $a<b$ in the same neighborhood,
	\[
	\sigma(T,[a,b])
	=\operatorname{sgn}\bigl(\beta_{\alpha_0}(a)
	\beta_{\alpha_0}(b)\bigr).
	\]
	Whether the endpoint signs differ is independent of the bases and complements.
	At an isolated critical parameter in $\operatorname{int}A$, a sign change implies local bifurcation
	and the global alternative above.

Suppose each $[a_j,b_j]$ admits a local bifurcation function $\beta_j$.
Choose its sign so that $\operatorname{sgn}\beta_j(a_j)=e(a_j)$.
Then $\operatorname{sgn}\beta_j(b_j)=e(b_j)$ by Proposition~\ref{prop:bf-parity},
and \eqref{eq:blockbalance}--\eqref{eq:blockproduct} give
\[
	\sum_{j=1}^{m}\bigl(\operatorname{sgn}\beta_j(b_j)
	-\operatorname{sgn}\beta_j(a_j)\bigr)=0,
	\qquad
	\prod_{j=1}^{m}\operatorname{sgn}\bigl(\beta_j(a_j)\beta_j(b_j)\bigr)=1.
\]
Thus the number of intervals on which $\beta_j$ is negative at the left
endpoint and positive at the right endpoint equals the number of intervals
with the opposite sign pattern. The product is independent of these sign
choices (Corollary~\ref{cor:bf-product-balance}).

    Example~\ref{ex:augmentation-distinction} distinguishes critical points from bifurcation points.
    In Example~\ref{ex:fredholm-balance} the balance forces an unbounded component
    even though the critical set contains an interval and differentiability fails
    arbitrarily close to the trivial branch.
    In Example~\ref{ex:bf-local-global-return} a compact component joins two trivial solutions with opposite degree jumps.

Section~\ref{sec:topological-tools} reviews degree and parity.
Section~\ref{sec:global-balance} establishes the global balance principle
and derives a Rabinowitz-type alternative from it.
Section~\ref{sec:bifurcation-function-parity} expresses parity in terms of
the bifurcation function and proves a global Crandall--Rabinowitz theorem.
Section~\ref{sec:periodic-orbits} applies these results to periodic orbits.
For the global alternative, passing from initial values to entire orbits
at the boundary requires additional compactness
(Section~\ref{subsec:periodic-global}). The local criterion allows
noninvariant domains (Section~\ref{subsec:periodic-local}).

Section~\ref{sec:applications} outlines applications to population dynamics
from joint work with C.~P{\"o}tzsche~\cite{poetzsche:skiba:IDE,poetzsche:skiba:topological:26}.
In the spatial Maynard Smith--Slatkin model, the bifurcation function detects
when $2$-periodic solutions branch from zero. In a model with a partially
sedentary population, the global alternative alone allows a bounded component
containing all three bifurcation points. The balance principle shows that
at least one of them lies on an unbounded component.

	\section{Topological tools}
	\label{sec:topological-tools}
Throughout, $X$ is a real Banach space. We use Nussbaum's degree
to compute parity from the endpoint degrees of a linear path.
Proposition~\ref{prop:sc-fredholm-parity} identifies this parity with
that of Fitzpatrick and Pejsachowicz.

	\subsection{Duality pairing}
Many function spaces arising in applications are not Hilbert spaces,
and their full duals can be difficult to work with. By the Riesz
representation theorem, for instance, the dual of $C([0,1],\R)$ with
the supremum norm consists of all finite signed regular Borel measures
on $[0,1]$. A duality pairing allows us to construct the bifurcation
function using a smaller space of functionals. In
Example~\ref{ex:fredholm-balance}, the span of the point evaluations
suffices because the range of the linearization at each critical
parameter consists precisely of the functions $u$ satisfying $u(0)=0$.

For a real normed space $Y$, a \emph{duality pairing} $\iprod{Y,X}$
is a bilinear form $\iprod{\cdot,\cdot}:Y\times X\to\R$ that separates
points in both variables \cite{heuser:82}. Throughout the paper every
pairing is assumed to be \emph{bounded}. Thus for some $C\geq0$,
	\[
	\abs{\iprod{y,x}}
	\leq C\norm{y}_Y\norm{x}
	\qquad\text{for all }x\in X,\ y\in Y.
	\]
	With respect to this pairing, vectors $x\in X$ and $y\in Y$ are said to be \emph{orthogonal} when $\iprod{y,x}=0$.
	For a subspace $Y_0\subseteq Y$, its \emph{orthogonal complement} in $X$ is $Y_0^\perp:=\{x\in X:\iprod{y,x}=0 \text{ for every }y\in Y_0\}$.
	Given $T\in L(X)$, an operator $T'\in L(Y)$ is called a \emph{dual operator} of $T$ if
	\begin{equation}
		\iprod{y,Tx}=\iprod{T'y,x}
		\fall x\in X,\,y\in Y.
		\label{nodualdef}
	\end{equation}
For $Y=X'$ with $\iprod{y,x}=y(x)$, every $T$ has a dual operator.
For general pairings existence must be checked, and non-degeneracy
gives uniqueness \cite[p.~85]{heuser:82}.
	When $X=Y$, the operator $T$ is called \emph{symmetric}
	if $T=T'$, and \emph{normal} if $TT'=T'T$.

	\subsection{Set contractions}
Write $I_X$ for the identity on $X$ and $B_r(x)$ for the open ball
of radius $r>0$ centered at $x$.
For bounded $B\subset X$, the \emph{Kuratowski measure of noncompactness}
$\chi(B)$ is the infimum of all $d>0$ for which $B$ has a finite cover by
sets of diameter at most $d$. It vanishes precisely on relatively compact
sets, including $\varnothing$. We use the standard properties
\cite{akhmerov:etal:92,banas:goebel:80}. The measure is monotone, absolutely
homogeneous and subadditive under Minkowski addition. It is unchanged
by closure, convexification, addition of a nonempty relatively compact set,
or passage to a closed subspace containing $B$. For bounded sets $B_1,B_2$,
$\chi(B_1\cup B_2)=\max_{i=1,2}\chi(B_i)$ in a common space and
$\chi(B_1\times B_2)\leq\max_{i=1,2}\chi(B_i)$ in the maximum norm.

	\begin{definition}
		\label{def:set-contraction}
		Let $D\subset X$ and $k\geq 0$. A continuous map $F:D\to X$ that maps
		bounded sets into bounded sets is a \emph{$k$-set contraction} if
		$\chi(F(B))\leq k\,\chi(B)$ for every bounded $B\subset D$.
		We call $F$ a \emph{strict set contraction} if it is a $k$-set contraction
		for some $k\in[0,1)$.
	\end{definition}

Throughout, \emph{set contraction} means \emph{strict set contraction}.
We use Nussbaum's degree~\cite{nussbaum:71, Nussbaum1972}.

	\begin{theorem}[Degree for strict set contractions]
		\label{thm:sc-degree-properties}
		\TBrev{A triple $(I_X-F,U,0)$ is admissible if $U\subset X$ is bounded and open,
		$F:\overline U\to X$ is a strict set contraction, and $0\notin(I_X-F)(\partial U)$.
		Its degree $\deg(I_X-F,U,0)\in\mathbb Z$ is well defined and independent
		of the choice of $k<1$ in Definition~\ref{def:set-contraction}. Put $Z:=\{x\in U:x=F(x)\}$.}
		\begin{enumerate}[label={$(d_{\arabic*})$}]
			\item\label{d:normalization}
			\TBrev{\emph{Normalization.} If $0\in U$, then $\deg(I_X,U,0)=1$.
			The degree on the empty set is zero.}

			\item\label{d:additivity}\label{d:excision}
			\TBrev{\emph{Additivity and excision.}} If $U_1,\ldots,U_m\subset U$ are pairwise disjoint open sets such that
			$Z\subseteq\bigcup_{j=1}^{m}U_j$, then $\deg(I_X-F,U,0)=\sum_{j=1}^{m}\deg(I_X-F,U_j,0)$.
			\TBrev{The case $m=1$ gives excision.}

			\item\label{d:varying-domains}\label{d:homotopy}
			\TBrev{\emph{Homotopy invariance.} Let $\mathcal V$ be a bounded, relatively open subset of
			$X\times[0,1]$, with closure and boundary taken in this product. Let
			$H:\overline{\mathcal V}\to X$ be continuous and bounded. Suppose that for some $k\in[0,1)$,}
			\TBrev{\[
				\chi\bigl(H((B\times[0,1])\cap\overline{\mathcal V})\bigr)
				\leq k\,\chi(B)\qquad\text{for every bounded }B\subset X.
			\]}%
			\TBrev{If $x\neq H(x,t)$ on $\partial\mathcal V$, then
			$\deg(I_X-H(\cdot,t),V_t,0)$ is independent of $t\in[0,1]$, where
			$V_t:=\{x\in X:(x,t)\in\mathcal V\}$. Taking $\mathcal V=U\times[0,1]$
			gives homotopy invariance on a fixed domain.}

			\item\label{d:classical}
			\emph{Consistency with the classical degrees.} If $F$ is compact, then $\deg(I_X-F,U,0)=\deg_{\mathrm{LS}}(I_X-F,U,0)$.
			\TBrev{If $F(\overline U)$ lies in a finite-dimensional subspace $M\subseteq X$, put
			$U_M:=U\cap M$. The degree then reduces to the Brouwer degree
			$\deg_{\mathrm B}(I_M-F|_{\overline{U_M}},U_M,0)$, with the same orientation
			in the domain and range. This includes $M=X$ when $X$ is finite dimensional.}

			\item\label{d:product} \emph{Cartesian products.}
			\TBrev{Let $(T_i,U_i,0)$ be admissible triples in $X_i$, with $T_i=I_{X_i}-F_i$ for $i=1,2$.
			With the maximum norm on $X_1\times X_2$, the product triple is admissible and}
			\[
				\TBrev{\deg(T_1\times T_2,U_1\times U_2,(0,0))
				=\deg(T_1,U_1,0)\,\deg(T_2,U_2,0).}
			\]
			\item\label{d:conjugacy} \emph{Linear changes of coordinates.} Let $Q:X\to Y$ be a bounded linear isomorphism between real
			Banach spaces. Suppose that $\widetilde F:=QFQ^{-1}:Q\overline U\to Y$ is a set contraction.
			Then $(I_Y-\widetilde F,QU,0)$ is admissible and $\deg(I_Y-\widetilde F,QU,0)=\deg(I_X-F,U,0)$.

			\item\label{d:composition}\emph{Multiplicativity under composition (see \TBrev{\cite{moench:vonharten:78}}).}
			Let $F,G\in L(X)$ be set contractions such that $I_X-F$ and $I_X-G$ are invertible.
			Assume that $H:=F+G-F\circ G$ is also a set contraction. Then $(I_X-F)(I_X-G)=I_X-H$,
			and, for every bounded open neighborhood $U$ of zero,
			\[
			\deg\left((I_X-F)(I_X-G),U,0\right)=\deg(I_X-F,U,0)\deg(I_X-G,U,0).
			\]
		\end{enumerate}
	\end{theorem}

To deduce \ref{d:varying-domains} from homotopy invariance on a fixed domain,
let $K:=\{(x,t)\in\overline{\mathcal V}:x=H(x,t)\}$ and let $B$ be its projection onto $X$.
Since $B\subset H((B\times[0,1])\cap\overline{\mathcal V})$, we have
$\chi(B)\leq k\chi(B)$, so $K$ is compact and lies in $\mathcal V$.
For any $t_0$, cover the slice $K_{t_0}$ by finitely many open balls whose
closed balls lie in $V_t$ for all $t$ near $t_0$.
By compactness of $K$, their union contains $K_t$ for all such $t$ after
shrinking the parameter interval. Excision and homotopy invariance on this
fixed union give local constancy, hence constancy on $[0,1]$.
If $K_{t_0}$ is empty, the nearby slices are empty as well and the degree is zero.

To verify \ref{d:product} and \ref{d:conjugacy}, we reduce $F$ to a compact map.
Let $F:\overline U\to X$ be a $k$-set contraction with $k<1$. Set
\[
C_0=\overline{\operatorname{co}}\bigl(\{0\}\cup F(\overline U)\bigr),\qquad
C_{n+1}=\overline{\operatorname{co}}\bigl(\{0\}\cup F(\overline U\cap C_n)\bigr).
\]
These closed convex sets decrease and contain zero. Since
$\chi(C_{n+1})\leq k\chi(C_n)$, their intersection $C$ is compact.
Choose a continuous retraction $r:X\to C$ by \cite[Corollary~4.2]{dugundji:51}.
The homotopy $H_t=(1-t)F+t\,r\circ F$ satisfies the joint estimate in
\ref{d:homotopy} since its image of $B\subset\overline U$ lies in the convex hull of
$F(B)\cup C$. If $x=H_t(x)$, then $x\in C_0$ and inductively $x\in C_n$ for every $n$.
Thus $F(x)\in C$, so $x=F(x)$. In particular, no boundary fixed point occurs.

For \ref{d:product}, apply the two homotopies simultaneously. The product
homotopy satisfies the joint estimate with constant $\max\{k_1,k_2\}$ in the
maximum norm, and its fixed points are pairs of fixed points of the factors.
For \ref{d:conjugacy}, use $QH_tQ^{-1}$. Its joint estimate follows from the
assumed set contraction property of $\widetilde F$ and compactness of $Q(C)$.
In both cases \ref{d:homotopy} and \ref{d:classical} reduce the claim to the
corresponding property of the Leray--Schauder degree.

Other properties include the existence principle, normalization on convex
sets and stabilization. The last follows from \ref{d:product} and
\ref{d:normalization} with $T_2=I_{X_2}$ and $0\in U_2$.

In \ref{d:composition}, the assumption that $H$ is a strict set contraction
does not follow from the hypotheses on $F$ and $G$. For example, on an infinite-dimensional
$X$, the maps $F=G=-\tfrac12 I_X$ are $\tfrac12$-set contractions with
$I_X-F=I_X-G=\tfrac32 I_X$. For $H=-\tfrac54 I_X$ and the closed unit ball $B_X$,
$\chi(H(B_X))=\tfrac54\chi(B_X)>\chi(B_X)$.

Example~\ref{ex:sc-slices} shows why \ref{d:homotopy} requires a joint
estimate even when every slice is compact.

	\begin{example}
		\label{ex:sc-slices} Let $X$ be any infinite-dimensional real Banach space.
By the Josefson--Nissenzweig theorem \cite{josefson:75,nissenzweig:75}
(see also \cite{BanakhGabriyelyan2023, MarciszewskiSobota2024}),
there are $f_n\in X'$ of norm one with $f_n(x)\to0$ for every $x\in X$.
Choose $v_n\in X$ of norm at most one with $|f_n(v_n)|>1/2$. Then $u_n=v_n/f_n(v_n)$
satisfies $f_n(u_n)=1$ and $\|u_n\|<2$. By reversing the signs of both
entries of successive pairs $(u_{n+1},f_{n+1})$ if necessary, we obtain
$c_n:=f_n(u_{n+1})+f_{n+1}(u_n)\geq0$.

Let $u(t),f(t)$ interpolate the values $u_n,f_n$ linearly between
successive nodes $t=1/n$ on $(0,1]$. At $t=(1-s)/n+s/(n+1)$, $0\leq s\leq1$,
\[
 f(t)(u(t))=(1-s)^2+s^2+s(1-s)c_n\geq\tfrac12 .
\]
		Define $S_t x := 2\,\frac{f(t)(x)}{f(t)(u(t))}\,u(t) \quad(t>0), \quad S_0x:=0$.
Each $S_t$ has finite rank and satisfies $S_t^2=2S_t$, so
$(I_X-S_t)^2=I_X$. Thus zero is the only fixed point of each $S_t$.
The path is norm-continuous for $t>0$. As $t\downarrow0$,
$\|S_tx\|\leq8|f(t)(x)|\to0$ for every $x$. The bound $\|S_t\|\leq8$
therefore gives joint continuity of $(x,t)\mapsto S_tx$ and boundedness
on bounded cylinders. All slices have contraction constant zero.

For $t>0$, $S_t$ has range $M_t=\R u(t)$ and $S_tu(t)=2u(t)$.
Thus $(I_X-S_t)|_{M_t}=-I_{M_t}$. By normalization and reduction to
this line, for every $r>0$,
\[
 \deg(I_X-S_0,B_r(0),0)=1,\qquad
 \deg(I_X-S_t,B_r(0),0)
 =\deg_{\mathrm B}(-I_{M_t},B_r(0)\cap M_t,0)=-1\quad(t>0).
\]
To see the failure of the joint estimate directly, put $B=\{u_n:n\geq1\}$.
A norm-convergent subsequence $u_{n_j}\to u$ would give
$1=f_{n_j}(u_{n_j})=f_{n_j}(u)+f_{n_j}(u_{n_j}-u)\to0$.
Hence $\chi(B)>0$. Since $S_{1/n}u_n=2u_n$,
$\chi(\bigcup_{t\in[0,1]}S_t(B))\geq2\chi(B)$.
The same inequality holds for $\varepsilon B\subset B_r(0)$ whenever
$0<\varepsilon<r/2$.
	\end{example}
	For $S\in L(X)$, define
	\[
	q_{\chi}(S)=\inf\{c\geq0:\chi(S(B))\leq c\chi(B)
	\text{ for every bounded }B\subset X\}.
	\]
	This quantity is distinct from the operator norm. It satisfies
	\begin{equation}\label{eq:sc-q-rules}
		\begin{gathered}
			q_{\chi}(S+R)\leq q_{\chi}(S)+q_{\chi}(R),\qquad
			q_{\chi}(SR)\leq q_{\chi}(S)q_{\chi}(R),\qquad q_{\chi}(S)\leq\|S\|,\\
			|q_{\chi}(S)-q_{\chi}(R)|\leq\|S-R\|,\qquad
			q_{\chi}(S+K)=q_{\chi}(S)\quad\text{if }K\text{ is compact and linear}.
		\end{gathered}
	\end{equation}
These rules follow from the properties of $\chi$. In particular,
subadditivity and $q_\chi(S)\leq\|S\|$ give the Lipschitz bound, and
$q_\chi(K)=0$ gives invariance under compact perturbations.
	\begin{lemma}
		\label{lem:sc-linear-family}
		Let $P$ be a compact metric space and $S:P\to L(X)$ be continuous in the operator norm. If $q_{\chi}(S(p))<1$ for every
		$p\in P$, then there is $k<1$ such that
		\[
		\chi\left(\{S(p)x:p\in P,\ x\in B\}\right)\leq k\chi(B) \quad \text{ for all bounded }B\subset X.
		\]
	\end{lemma}

	\begin{proof}
		If $P=\varnothing$, take $k=0$. Otherwise, by \eqref{eq:sc-q-rules}, the function $p\mapsto q_{\chi}(S(p))$ is continuous. Compactness of $P$ therefore
		implies that $k:=\max_{p\in P}q_{\chi}(S(p))<1$.
		Fix a nonempty bounded set $B\subset X$ and write $R:=\sup_{x\in B}\|x\|,\quad A:=\{S(p)x:p\in P,\ x\in B\}$.
		The set $A$ is bounded because the operator norms $\|S(p)\|$ are uniformly bounded on $P$. Let $\varepsilon>0$. Since $S(P)$ is compact in the operator norm,
		there exist $p_1,\ldots,p_m\in P$ such that, for every $p\in P$, $\|S(p)-S(p_j)\|<\varepsilon$
		for some $j\in\{1,\ldots,m\}$. Set $A_\varepsilon:=\bigcup_{j=1}^{m}S(p_j)B$.
		For every $p\in P$ and $x\in B$, the corresponding index $j$ satisfies $\|S(p)x-S(p_j)x\| \leq\|S(p)-S(p_j)\|\cdot\|x\| \leq\varepsilon R$.
		Consequently, $A\subseteq A_\varepsilon+\varepsilon R\,\overline{B_1(0)}.$ By the finite-union property of the Kuratowski measure,
		\[
		\chi(A_\varepsilon)
		=\max_{1\leq j\leq m}\chi(S(p_j)B)
		\leq\max_{1\leq j\leq m}q_{\chi}(S(p_j))\,\chi(B)
		\leq k\chi(B).
		\]
		Using monotonicity and subadditivity under Minkowski addition, together with $\chi(\overline{B_1(0)})\leq2$, we obtain
		\[
		\chi(A)
		\leq\chi(A_\varepsilon)
		+\chi\bigl(\varepsilon R\,\overline{B_1(0)}\bigr)
		\leq k\chi(B)+2\varepsilon R.
		\]
		Letting $\varepsilon \to 0$ with $\varepsilon>0$ proves $\chi(A)\leq k\chi(B)$. The case $B=\varnothing$ is immediate.
	\end{proof}

In Example~\ref{ex:sc-slices}, joint continuity of $(x,t)\mapsto S_tx$
does not imply the norm continuity required in Lemma~\ref{lem:sc-linear-family}.
Indeed, $S_tu(t)=2u(t)$ gives $\|S_t-S_0\|\geq2$ for every $t>0$.

	\subsection{Parity}
	\label{subsec:real-parity}
We describe parity for paths of operators $I_X-S$ with $S$ a linear
strict set contraction. These perturbations of the identity lie between
the compact perturbations $I_X-K$ and the Fredholm operators of index zero.
Both inclusions are strict in infinite dimensions. For norm-continuous
paths $T=I_X-S$ with invertible endpoints, we compute the
Fitzpatrick--Pejsachowicz parity from the endpoint spectra of $S$.
When a single local bifurcation function is defined on the entire interval,
Proposition~\ref{prop:bf-parity} also expresses parity as the product of its endpoint signs.

We compute spectra on the complexification $X_{\mathbb C}$ with norm
$\|x+iy\|_{\mathbb C}=\sup_{\theta\in[0,2\pi]}\|x\cos\theta+y\sin\theta\|$.
For the complex extension $S_{\mathbb C}$ of $S\in L(X)$ and the Kuratowski
measure $\chi_{\mathbb C}$ on $X_{\mathbb C}$, we have
$q_{\chi_{\mathbb C}}(S_{\mathbb C}^n)=q_\chi(S^n)$ for every $n\geq1$
\cite[pp.~919--920 and Proposition~11]{malletparet:nussbaum:11}.
Thus Nussbaum's formula~\cite{Nussbaum1970} gives
\[
r_{\mathrm{ess}}(S)=\lim_{n\to\infty}q_\chi(S^n)^{1/n}\leq q_\chi(S).
\]

For $S\in L(X)$ with $q_\chi(S)<1$, each $\lambda\in\sigma(S)\cap(1,\infty)$
is an isolated eigenvalue with finite-dimensional generalized eigenspace
$E_\lambda(S)=\bigcup_{j\geq1}N((S-\lambda I_X)^j)$.
Its \emph{algebraic multiplicity} is
$\operatorname{algmult}(\lambda;S):=\dim E_\lambda(S)=\dim N((S-\lambda I_X)^m)$
for all sufficiently large $m$. It may exceed the geometric multiplicity
$\dim N(S-\lambda I_X)$.

	\begin{theorem}[Spectral formula for a linear map \cite{Nussbaum1970,nussbaum:71,stuart:toland:73}]
		\label{thm:sc-spectral}
		Let $S\in L(X)$ satisfy $q_{\chi}(S)<1$, and suppose $T=I_X-S\in GL(X)$. Let
		\[
		\nu(S)=\sum_{\lambda\in\sigma(S)\cap(1,\infty)}
		\operatorname{algmult}(\lambda;S).
		\]
		Then the sum is finite, and for every bounded open neighborhood $U$ of zero,
		\begin{equation}\label{eq:sc-spectral-degree}
			\deg(T,U,0)=(-1)^{\nu(S)}\in\{-1,1\}.
		\end{equation}
		We write $\varepsilon(T)$ for this common value.
	\end{theorem}

For an isolated fixed point $x_0$ of a strict set contraction $F$, the
\emph{local index} $\ind(F,x_0)=\deg(I_X-F,B_r(x_0),0)$ is independent
of $r$ by excision whenever $\overline{B_r(x_0)}$ lies in the domain
and contains no other fixed point.

	\begin{theorem}[Linearization at an isolated solution; cf.~\cite{nussbaum:71,Nussbaum1972}]
		\label{thm:sc-linearization} Let $F$ be a $k$-set contraction with $0\leq k<1$
		on a neighborhood of $x_0$. Assume that $F(x_0)=x_0$ and that $F$ is Fr\'echet differentiable at $x_0$.
		Put $S=DF(x_0)$. Then $q_\chi(S)\leq k<1$. If $I_X-S$ is invertible, then
$\varepsilon(I_X-S)$ is defined, $x_0$ is an isolated fixed point, and
		\begin{equation}\label{eq:sc-local-formula}
			\ind(F,x_0)=\deg(I_X-F,B_r(x_0),0)=\varepsilon(I_X-S)=(-1)^{\nu(S)}
		\end{equation}
		for all sufficiently small $r>0$.
	\end{theorem}
\begin{proof}
For bounded $B\subset X$, the maps $b\mapsto t^{-1}(F(x_0+tb)-x_0)$ converge
uniformly on $B$ to $S$ as $t\downarrow0$. Their images have measure of
noncompactness at most $k\chi(B)$, so $\chi(SB)\leq k\chi(B)$.
If $I_X-S$ is invertible, choose $c>0$ with $\|(I_X-S)v\|\geq c\|v\|$.
For all sufficiently small $v$,
$\|F(x_0+v)-x_0-Sv\|\leq c\|v\|/2$.
Hence the straight-line homotopy from $F$ to $x\mapsto x_0+S(x-x_0)$
has no fixed point near $x_0$ other than $x_0$.
Its joint image of any set in a small closed ball lies in the convex hull of
the two endpoint images, so the bound $k$ applies throughout.
By \ref{d:homotopy} the two local indices agree.
Translating the affine map to the origin gives the index of $S$ at zero.
Indeed, apply \ref{d:varying-domains} to $x\mapsto sx_0+S(x-sx_0)$ on
$B_r(sx_0)$ for $0\leq s\leq1$. The translation terms lie in a compact segment.
Theorem~\ref{thm:sc-spectral} now gives \eqref{eq:sc-local-formula}.
\end{proof}
	\begin{corollary}[Composition of invertible linear maps]
		\label{cor:sc-linear-composition} Let $T_i=I_X-S_i\in GL(X)$, with $q_{\chi}(S_i)<1$, for
		$i=1,2$. Assume also that
		\begin{equation}\label{eq:sc-composition-condition}
			q_{\chi}(I_X-T_1T_2)=q_{\chi}(S_1+S_2-S_1S_2)<1.
		\end{equation}
		Then
		\begin{equation}\label{eq:sc-linear-product}
			\varepsilon(T_1T_2)=\varepsilon(T_1)\varepsilon(T_2).
		\end{equation}
		In particular, \corr{if $T=I_X-S\in GL(X)$ with $q_\chi(S)<1$ and $T^{-1}=I_X-R$ with $q_\chi(R)<1$}, then $\varepsilon(T^{-1})=\varepsilon(T)$.
	\end{corollary}

	\begin{proof}
		By \eqref{eq:sc-composition-condition}, the operator $S_1+S_2-S_1S_2$ is a set contraction.
		Thus property~\ref{d:composition}, applied to $S_1$ and $S_2$, implies the following equality:
		$\deg(T_1T_2,U,0)=\deg(T_1,U,0)\deg(T_2,U,0)$ for every bounded open neighborhood $U$ of zero. Since all three operators
		are admissible and invertible, Theorem~\ref{thm:sc-spectral} identifies their degrees with $\varepsilon(T_1T_2)$, $\varepsilon(T_1)$, and $\varepsilon(T_2)$,
		respectively, proving \eqref{eq:sc-linear-product}. If $T^{-1}$ also belongs to the admissible class, the same formula
		applies to $T$ and $T^{-1}$,
		since \corr{$q_\chi(I_X-TT^{-1})=q_\chi(0)=0<1$}. Consequently, normalization yields
		$
		1=\varepsilon(I_X)=\varepsilon(T)\varepsilon(T^{-1}).
		$
		Finally, because both factors belong to $\{-1,1\}$, we obtain $\varepsilon(T^{-1})=\varepsilon(T)$. This completes the proof.
	\end{proof}

Corollary~\ref{cor:sc-linear-composition} computes the sign of a product
subject to \eqref{eq:sc-composition-condition}. For coordinate changes,
property~\ref{d:conjugacy} gives $\varepsilon(QTQ^{-1})=\varepsilon(T)$
for any bounded linear isomorphism $Q:X\to Y$ and $T=I_X-S\in GL(X)$
with $q_\chi(S),q_\chi(QSQ^{-1})<1$. This requires no admissibility
assumption on $Q$ or $Q^{-1}$ as separate factors.

	Let $S:[a,b]\to L(X)$ be continuous with respect to the operator norm, with $q_{\chi}(S(\alpha))<1$ for every $\alpha$, and put
	\[
	T(\alpha)=I_X-S(\alpha)\quad \text{ and }\quad\Sigma=\{\alpha\in [a,b]:T(\alpha)\notin GL(X)\}.
	\]
	Assume that $T(a)$ and $T(b)$ are invertible. The degree defines the \emph{set-contractive parity}
	\begin{equation}\label{eq:sc-parity}
		\sigma(T,[a,b]):=\varepsilon(T(a))\varepsilon(T(b))
		=\ind(S(a),0)\ind(S(b),0)\in\{-1,1\}.
	\end{equation}
	This definition only uses the endpoint degrees. In particular,
	\begin{equation}\label{eq:sc-parity-spectral}
		\sigma(T,[a,b])=(-1)^{\nu(S(a))+\nu(S(b))}.
	\end{equation}

	\Needspace{4\baselineskip}
	\begin{prop}[Properties of the parity]
		\label{prop:sc-parity-properties}
		The following hold.
		\begin{enumerate}[label=\textup{(P\arabic*)},leftmargin=3.4em]
			\item If $T(\alpha)$ is invertible for all $\alpha\in[a,b]$, then $\sigma(T,[a,b])=1$.

			\item If $a<c<b$ and $T(c)$ is invertible, then $\sigma(T,[a,b])=\sigma(T,[a,c])\,\sigma(T,[c,b]).$

			\item Let $S(s,\alpha)$ be norm-continuous on $[0,1]\times[a,b]$, and suppose that every $S(s,\alpha)$ is a set contraction and that
			$I_X-S(s,a)$ and $I_X-S(s,b)$ are invertible for all $s\in[0,1]$. Then $\sigma(I_X-S(0,\cdot),[a,b])=\sigma(I_X-S(1,\cdot),[a,b]).$

			\item Let $T_1$ and $T_2$ be two such paths on $X_1$ and $X_2$. \corr{Here $X_1\oplus X_2$ carries the maximum norm.} Then $\sigma(T_1\oplus T_2,[a,b])=\sigma(T_1,[a,b])\,\sigma(T_2,[a,b]).$

		\end{enumerate}
	\end{prop}

	\begin{proof}
		Recall that for an invertible operator $A=I_X-S$ with $q_{\chi}(S)<1$, the number
		$\varepsilon(A)=\deg(A,B_r(0),0)\in\{-1,1\}$ is independent of $r>0$, and
		$\sigma(T,[a,b])=\varepsilon(T(a))\,\varepsilon(T(b)).$
		\begin{enumerate}[label=\textup{(P\arabic*)},leftmargin=3.4em]

			\item Let $T(\alpha)=I_X-S(\alpha)$ and fix $r>0$. By Lemma~\ref{lem:sc-linear-family}, there exists $k<1$ such that
			\[
			\chi\left(\{S(\alpha)x:\alpha\in[a,b],\ x\in B\}\right)\leq k\chi(B)
			\]
			for every bounded set $B\subset X$. By norm-continuity of $S$, the map $(x,\alpha)\mapsto S(\alpha)x$ is
			continuous and bounded on $\overline{B_r(0)}\times[a,b]$. Moreover, invertibility of $T(\alpha)$ gives
			$x-S(\alpha)x\neq0$ for $x\in\partial B_r(0)$ and $\alpha\in[a,b].$ Hence, after a linear change of variable mapping $[a,b]$ onto $[0,1]$,
			the homotopy invariance of the degree yields $\varepsilon(T(a))=\deg(T(a),B_r(0),0)=\deg(T(b),B_r(0),0)=\varepsilon(T(b)).$
			Since these numbers belong to $\{-1,1\}$, we obtain $\sigma(T,[a,b])=\varepsilon(T(a))^2=1.$

			\item Since $T(c)$ is invertible, $\varepsilon(T(c))$ is defined and $\varepsilon(T(c))^2=1$. Hence
			\[
			\sigma(T,[a,c])\,\sigma(T,[c,b])=\varepsilon(T(a))\,\varepsilon(T(c))\,
			\varepsilon(T(c))\,\varepsilon(T(b))=\varepsilon(T(a))\,\varepsilon(T(b))=\sigma(T,[a,b]).
			\]

			\item Fix $r>0$ and an endpoint $\alpha\in\{a,b\}$. The family $s\mapsto S(s,\alpha)$ is norm-continuous on $[0,1]$
			and consists of set contractions. Lemma~\ref{lem:sc-linear-family} yields the joint noncompactness
			estimate needed to apply homotopy invariance to $H_\alpha(x,s):=S(s,\alpha)x.$ This homotopy is continuous and bounded on
			$\overline{B_r(0)}\times[0,1]$. Since $I_X-S(s,\alpha)$ is invertible for every $s\in[0,1]$, the equation $x-S(s,\alpha)x=0$ has no
			solution on $\partial B_r(0)$. Homotopy invariance therefore gives
			$\varepsilon(I_X-S(0,\alpha))=\varepsilon(I_X-S(1,\alpha))$ for all $\alpha\in\{a,b\}$. Multiplying the equalities for $\alpha=a$ and $\alpha=b$ yields
			\begin{align*}
				\sigma(I_X-S(0,\cdot),[a,b])&=\varepsilon(I_X-S(0,a))\,\varepsilon(I_X-S(0,b))\\&=\varepsilon(I_X-S(1,a))\,\varepsilon(I_X-S(1,b))=\sigma(I_X-S(1,\cdot),[a,b]).
			\end{align*}

			\item Write $T_i(\alpha)=I_{X_i}-S_i(\alpha)$ for $i=1,2$ and equip $X_1\oplus X_2$ with the maximum norm. Then
			$T_1(\alpha)\oplus T_2(\alpha)=I_{X_1\oplus X_2}-\left(S_1(\alpha)\oplus S_2(\alpha)\right).$ The direct-sum family is norm-continuous, and
			\[
			q_{\chi}\left(S_1(\alpha)\oplus S_2(\alpha)\right)\leq\max\{q_{\chi}(S_1(\alpha)),q_{\chi}(S_2(\alpha))\}<1.
			\]
			\corr{Indeed, for a bounded set $B\subset X_1\oplus X_2$ with coordinate projections $\pi_iB$, we have
				$(S_1(\alpha)\oplus S_2(\alpha))B\subset S_1(\alpha)\pi_1B\times S_2(\alpha)\pi_2B$ and $\chi(\pi_iB)\le\chi(B)$, so the product
				property of $\chi$ gives this estimate.}
			Its endpoints are invertible, since those of $T_1$ and $T_2$ are. For the maximum norm, $B_r^{X_1\oplus X_2}(0)=B_r^{X_1}(0)\times B_r^{X_2}(0).$
			The Cartesian product property of the degree therefore gives
			\[
			\varepsilon\bigl(T_1(\alpha)\oplus T_2(\alpha)\bigr)
			=
			\varepsilon(T_1(\alpha))\,\varepsilon(T_2(\alpha)) \quad \text{ for all }\alpha\in\{a,b\}.
			\]
			Consequently,
			\[
			\sigma(T_1\oplus T_2,[a,b])=\varepsilon(T_1(a))\,\varepsilon(T_2(a))\,
			\varepsilon(T_1(b))\,\varepsilon(T_2(b))
			=\sigma(T_1,[a,b])\,\sigma(T_2,[a,b]).
			\]

		\end{enumerate}
	\end{proof}

	\begin{prop}[Reduction to a subspace]
		\label{prop:sc-parity-reduction} Let $S:[a,b]\to\mathcal L(X)$ be norm-continuous, with
		$q_{\chi}(S(\alpha))<1$ for every $\alpha\in[a,b]$. Suppose that the path $T(\alpha):=I_X-S(\alpha)$
		has invertible endpoints. Let $M\subset X$ be a closed linear subspace such that
		$S(\alpha)(X)\subseteq M$ for $\alpha\in[a,b]$. Define $S_M(\alpha):=S(\alpha)|_M$ and  $T_M(\alpha):=I_M-S_M(\alpha).$
		Then $T_M$ has invertible endpoints and $\sigma(T,[a,b])=\sigma(T_M,[a,b]).$ In particular, if $M$ is finite-dimensional, then
		$\sigma(T,[a,b])=\operatorname{sgn}\left(\det T_M(a)\det T_M(b)\right).$
	\end{prop}

	\begin{proof}
		It is clear that $S_M$ is norm-continuous. Since the Kuratowski measure of a bounded subset of $M$ is the same whether computed in $M$
		or in $X$, we have $q_{\chi}(S_M(\alpha))\leq q_{\chi}(S(\alpha))<1.$ Fix $\alpha\in\{a,b\}$. Injectivity of $T_M(\alpha)$ follows
		from injectivity of $T(\alpha)$. To prove surjectivity, let $y\in M$ and set $x:=T(\alpha)^{-1}y$. Then
		$x=y+S(\alpha)x\in M,$ so $T_M(\alpha)x=y$. Thus $T_M(\alpha)$ is invertible, with inverse given by the
		restriction of $T(\alpha)^{-1}$ to $M$. We next compare the algebraic multiplicities appearing in
		Theorem~\ref{thm:sc-spectral}. Let $\pi:X\to X/M$ be the quotient map.
		Since $\pi S(\alpha)=0$, for every real $\lambda\neq0$ and every integer $j\geq1$,
		$\pi\left(S(\alpha)-\lambda I_X\right)^j=(-\lambda)^j\pi.$ Consequently,
		$N((S(\alpha)-\lambda I_X)^j)\subseteq M,$ and hence $N((S(\alpha)-\lambda I_X)^j)=N((S_M(\alpha)-\lambda I_M)^j).$
		In particular, $S(\alpha)$ and $S_M(\alpha)$ have exactly the same real eigenvalues greater than one, with the same algebraic
		multiplicities. The spectral formula therefore gives $\varepsilon(T(\alpha))=\varepsilon(T_M(\alpha))$
		for $\alpha\in\{a,b\}.$ Multiplying the endpoint identities yields
		\[
		\sigma(T,[a,b])
		=\varepsilon(T(a))\,\varepsilon(T(b))
		=\varepsilon(T_M(a))\,\varepsilon(T_M(b))
		=\sigma(T_M,[a,b]).
		\]
		If $M$ is finite-dimensional, the degree of an invertible linear map on $M$ equals the sign of its determinant.
		Thus $\varepsilon(T_M(\alpha))=\operatorname{sgn}\det T_M(\alpha)$ for $\alpha\in\{a,b\},$
		which proves the last assertion.
	\end{proof}

	\begin{prop}[Composition of paths]
		\label{prop:sc-parity-composition}
		Let $T_i(\alpha)=I_X-S_i(\alpha),$ $i=1,2,$ be norm-continuous paths on $[a,b]$ with invertible endpoints, where $q_{\chi}(S_i(\alpha))<1$
		for every $\alpha\in[a,b]$. Assume also that
		\[
		q_{\chi}\left(S_1(\alpha)+S_2(\alpha)-S_1(\alpha)S_2(\alpha)\right)<1\quad \text{ for all }\alpha\in[a,b].
		\]
		Then the product path $(T_1T_2)(\alpha):=T_1(\alpha)T_2(\alpha)$ satisfies
		$\sigma(T_1T_2,[a,b])=\sigma(T_1,[a,b])\sigma(T_2,[a,b]).$ In particular, if $T_1(\alpha)$ is invertible for every
		$\alpha\in[a,b]$, then $\sigma(T_1T_2,[a,b])=\sigma(T_2,[a,b]).$
		The analogous conclusion holds with the roles of $T_1$ and $T_2$ interchanged.
	\end{prop}

\begin{proof}
The identity $T_1(\alpha)T_2(\alpha)=I_X-\left(S_1(\alpha)+S_2(\alpha)-S_1(\alpha)S_2(\alpha)\right)$
and the additional hypothesis show that the product is a norm-continuous path of strict set-contractive perturbations
of the identity. Its endpoints are invertible. By Corollary~\ref{cor:sc-linear-composition},
$\varepsilon(T_1(\alpha)T_2(\alpha))=\varepsilon(T_1(\alpha))\,\varepsilon(T_2(\alpha))$ for $\alpha\in\{a,b\}$. Therefore,
\begin{align*}
	\sigma(T_1T_2,[a,b])&=\varepsilon(T_1(a)T_2(a))
	\varepsilon(T_1(b)T_2(b))\\
	&=\varepsilon(T_1(a))\,\varepsilon(T_2(a))
	\varepsilon(T_1(b))\,\varepsilon(T_2(b))
	=\sigma(T_1,[a,b])\,\sigma(T_2,[a,b]).
\end{align*}
If $T_1(\alpha)$ is invertible throughout $[a,b]$, property \textup{(P1)} gives $\sigma(T_1,[a,b])=1$, proving the
stated consequence. The argument for $T_2$ is identical.
\end{proof}

	Let $\alpha_0\in\Sigma\cap(a,b)$ be an isolated point of $\Sigma$. We define
	$\sigma(T,\alpha_0):=\sigma\left(T,[\alpha_0-\corr{\delta},\alpha_0+\corr{\delta}]\right),$
	where $\corr{\delta}>0$ is chosen so that $[\alpha_0-\corr{\delta},\alpha_0+\corr{\delta}]\subset(a,b)$ and
	$\Sigma\cap[\alpha_0-\corr{\delta},\alpha_0+\corr{\delta}]=\{\alpha_0\}.$ By properties \textup{(P1)} and \textup{(P2)}, this value is
	independent of the choice of such $\corr{\delta}$.

\begin{prop}[Agreement with Fredholm parity]
	\label{prop:sc-fredholm-parity}
	Let $X$ be a real Banach space and let $S:[a,b]\to L(X)$ be norm-continuous
	with $q_\chi(S(\alpha))<1$ for every $\alpha$. Suppose that
	$T(\alpha)=I_X-S(\alpha)$ is invertible at $a$ and $b$. Then $T$ is a path
	of Fredholm operators of index zero, and its Fitzpatrick--Pejsachowicz parity satisfies
	\[
	\sigma_{\mathrm{FP}}(T,[a,b])
	=\varepsilon(T(a))\,\varepsilon(T(b))
	=\sigma(T,[a,b]).
	\]
\end{prop}

\begin{proof}
	For $q_\chi(S)<1$, the essential spectral radius estimate
	$r_{\mathrm{ess}}(S)\le q_\chi(S)$ established above implies that
	$I_X-tS$ is Fredholm for $0\le t\le1$. Its index is zero by continuity
	from $t=0$. By \eqref{eq:sc-q-rules}, the class of all such $I_X-S$ is convex.
	Thus straight-line interpolation deforms $T$, with its endpoints fixed,
	to the broken line from $T(a)$ to $I_X$ and then to $T(b)$ in that class.

	Consider one segment $L(t)=I_X-tS$, with $I_X-S$ invertible. Let $E$ be
	the sum of the real generalized eigenspaces for the real eigenvalues of
	$S$ greater than $1$. By the spectral description in Theorem~\ref{thm:sc-spectral},
	$E$ is finite-dimensional. The corresponding Riesz projection on the
	complexification commutes with conjugation, so it gives a real invariant
	splitting $X=E\oplus M$. The spectrum of $S|_M$ is disjoint from
	$[1,\infty)$, since $1$ is in the resolvent of $S$. Thus $I_M-tS|_M$ is
	invertible for $0\le t\le1$. The continuous family $P(t)=I_E\oplus(I_M-tS|_M)^{-1}$
	is a parametrix for $L$, since $P(t)L(t)=(I_E-tS|_E)\oplus I_M$
	differs from $I_X$ by a finite-rank operator. By the definition of
	Fredholm parity \cite{fitzpatrick:pejsachowicz:90,fitzpatrick:pejsachowicz:91},
	we multiply the two endpoint Leray--Schauder degrees. The initial degree
	is $1$. Finite-dimensional reduction gives the terminal degree as $\operatorname{sgn}\det(I_E-S|_E)=(-1)^{\dim E}=\varepsilon(I_X-S)$.
	Indeed, each eigenvalue $\lambda>1$ contributes one negative factor
	$1-\lambda$ per algebraic multiplicity, and the empty determinant is $1$.
	Fredholm parity is invariant under the above homotopy and under reversal,
	and multiplies under concatenation. Applying the segment calculation
	to the two parts of the broken line gives the endpoint product in
	\eqref{eq:sc-parity}.
\end{proof}

\TBrev{The linear case of Property~\ref{d:composition} also follows directly from
Proposition~\ref{prop:sc-fredholm-parity}, whose proof does not use that property.
Indeed, put $A=I_X-F$, $B=I_X-G$ and $A_t=I_X-tF$.
Both $A_t$ and $A_tB$ are admissible paths, since
$I_X-A_tB=(1-t)G+tH$. If $P_t$ is a parametrix for $A_t$,
then $B^{-1}P_t$ is one for $A_tB$, and the regularized operators
are conjugate by $B$. Invariance of the endpoint Leray--Schauder degrees
under conjugation therefore gives
$\varepsilon(B)\varepsilon(AB)=\sigma_{\mathrm{FP}}(A_tB,[0,1])
=\sigma_{\mathrm{FP}}(A_t,[0,1])=\varepsilon(A)$, as required.}

\section{The global balance principle}
\label{sec:global-balance}

Our main result, Theorem~\ref{thm:block}, gives a global balance principle
for arbitrary relatively closed sets of critical parameters. Even when
critical parameters accumulate, a separating neighborhood of a compact
component allows us to compute the balance over finitely many intervals.
We then derive a Rabinowitz-type global alternative
(Corollary~\ref{thm:rabinowitz-global-alternative}).

\subsection{Setting and compactness}
\label{subsec:global-setting}

Let $X$ be a real Banach space, let $\mathcal U\subset X$ be open with
$0\in\mathcal U$, and let $A\subset\R$ be an interval with nonempty
interior. Unless otherwise stated, parameter intervals $J\subset A$ may be singletons.
Consider
\begin{equation}
	\label{eq:fixed}
	u=F(u,\alpha),\qquad (u,\alpha)\in\mathcal U\times A,
\end{equation}
under the following assumptions:
\begin{enumerate}
	\item[(H0)] $F(0,\alpha)=0$ for every $\alpha\in A$.
	\item[(H1)] $F:\mathcal U\times A\to X$ is continuous.
	\item[(H2)] For every bounded interval $J\subset A$, the map $F$
	is bounded on every bounded cylinder $B\times J$, where
	$B\subset\mathcal U$, and there exists $k_J\in[0,1)$ such that
	\begin{equation}
		\label{eq:uniform-Darbo}
		\chi\bigl(F(B\times J)\bigr)\leq k_J\chi(B)
		\quad\text{for every bounded }B\subset\mathcal U.
	\end{equation}
	\item[(H3)] $F$ is continuously Fr\'echet differentiable with respect
	to $u$ in a neighborhood of $\{0\}\times A$, and $D_1F(u,\alpha)$ depends continuously on $(u,\alpha)$ in the operator norm.
\end{enumerate}
Here $\chi$ denotes the Kuratowski measure of noncompactness. Put
\[
G(u,\alpha):=u-F(u,\alpha),\qquad
T(\alpha):=D_1G(0,\alpha)=I_X-D_1F(0,\alpha).
\]
By (H0), the distinguished branch is $u^\ast(\alpha)\equiv0$.
We retain the branch notation $\fC_{u^\ast}$ and $\cS^0_{u^\ast}$,
and write $G_\alpha:=G(\cdot,\alpha)$.

Condition \textup{(H2)} makes the degree homotopies admissible and
gives the following compactness property. For a compact interval
$J\subset A$ and a bounded closed set $D\subset X\times\mathbb R$
contained in $\mathcal U\times J$, let
$Z_D=\{(u,\alpha)\in D:G(u,\alpha)=0\}$. Its state projection $B$
satisfies $B\subset F(B\times J)$, so $\chi(B)\le k_J\chi(B)$.
Hence $\overline B$ is compact, and $Z_D$ is closed in the compact
set $\overline B\times J$.

Define the critical set by $\Sigma:=\fC_{u^\ast} =\{\alpha\in A:T(\alpha)\text{ is not invertible}\}$.
A parameter in $A\setminus\Sigma$ is called regular. Continuity of the state derivative near the trivial branch implies
norm-continuity of $T$, so $\Sigma$ is relatively closed in $A$.

\begin{figure}[!htb]
    \centering
\begin{tikzpicture}[
  x=1cm,y=1cm,font=\small,inner sep=1.4pt,
  heading/.style={anchor=base,font=\small\bfseries,inner sep=0pt},
  separator/.style={draw=black!38,line width=.35pt},
  axis/.style={draw=black!62,line width=.43pt,-{Stealth[length=1.65mm]}},
  trivial/.style={axis,dash pattern=on 2.45pt off 1.8pt},
  arcpart/.style={draw=black,line width=1.12pt,line cap=round,
                  -{Stealth[length=2.05mm,width=1.75mm]}},
  bif/.style={circle,fill=black,draw=white,line width=.55pt,
              minimum size=5.1pt,inner sep=0pt},
  ticklabel/.style={font=\footnotesize,inner sep=.8pt}
]
  \node[heading] at (1.84,1.56) {Equation};
  \node[heading] at (6.80,1.56) {Closure $\mathcal S$};
  \node[heading] at (12.65,1.56) {Augmented set $\mathcal S^\sharp$};
  \draw[separator] (0,1.33)--(15.60,1.33);
  \draw[separator] (0,-1.23)--(15.60,-1.23);
  \node at (1.84,.56) {$u(\alpha^2+u^2)=0$};
  \node at (1.84,-.09) {$\Sigma=\{0\}$};
  \node at (1.84,-.56) {$\mathcal B=\varnothing$};
  \node at (1.84,-1.99) {$u\bigl(u-h(\alpha)\bigr)=0$};
  \node at (1.84,-2.46) {$h(\alpha)=\operatorname{dist}(\alpha,[0,1])^2$};
  \node at (1.84,-3.22) {$\Sigma=[0,1]$};
  \node at (1.84,-3.69) {$\mathcal B=\{0,1\}$};
  \foreach \pos/\aug in {6.80/0,12.65/1}{
    \begin{scope}[xshift=\pos cm]
      \draw[trivial] (-2.60,0)--(2.48,0) node[right] {$\alpha$};
      \draw[axis] (0,-.39)--(0,.84) node[above] {$u$};
      \node[ticklabel,below left=2pt] at (0,0) {$0$};
      \ifnum\aug=1
        \filldraw[fill=black!55,draw=black!72,line width=.45pt]
          (0,.115)--(.115,0)--(0,-.115)--(-.115,0)--cycle;
        \node at (0,-.83) {$\mathcal S^\sharp=\{(0,0)\}$};
      \else
        \node at (0,-.83) {$\mathcal S=\varnothing$};
      \fi
      \begin{scope}[yshift=-3.44cm]
        \draw[trivial] (-2.60,0)--(2.48,0) node[right] {$\alpha$};
        \draw[axis] (-.75,-.39)--(-.75,1.69) node[above] {$u$};
        \ifnum\aug=1
          \draw[black!50,line width=3pt,line cap=butt] (-.75,0)--(.75,0);
          \node at (0,-.83) {One connected component};
        \else
          \node at (0,-.83) {Two connected components};
        \fi
        \draw[arcpart] (-.75,0) .. controls (-1.25,0) and (-1.75,.5) .. (-2.25,1.5);
        \draw[arcpart] ( .75,0) .. controls ( 1.25,0) and ( 1.75,.5) .. ( 2.25,1.5);
        \node[bif] at (-.75,0) {};
        \node[bif] at ( .75,0) {};
        \node[ticklabel,below left=2pt] at (-.75,0) {$0$};
        \node[ticklabel,below=2pt] at (.75,0) {$1$};
      \end{scope}
    \end{scope}
  }
\end{tikzpicture}%
    \caption[The closure and the augmented solution set]{%
    The two solution sets in Example~\ref{ex:augmentation-distinction}.
    The dashed line represents the trivial branch $u=0$.
    The black dots mark bifurcation points. In the first row, augmentation
    adds the isolated critical point $(0,0)$ (gray diamond). In the second,
    it adds $\{0\}\times(0,1)$ (gray segment), joining the two components of $\cS$.}
    \label{fig:closure-augmentation}
\end{figure}
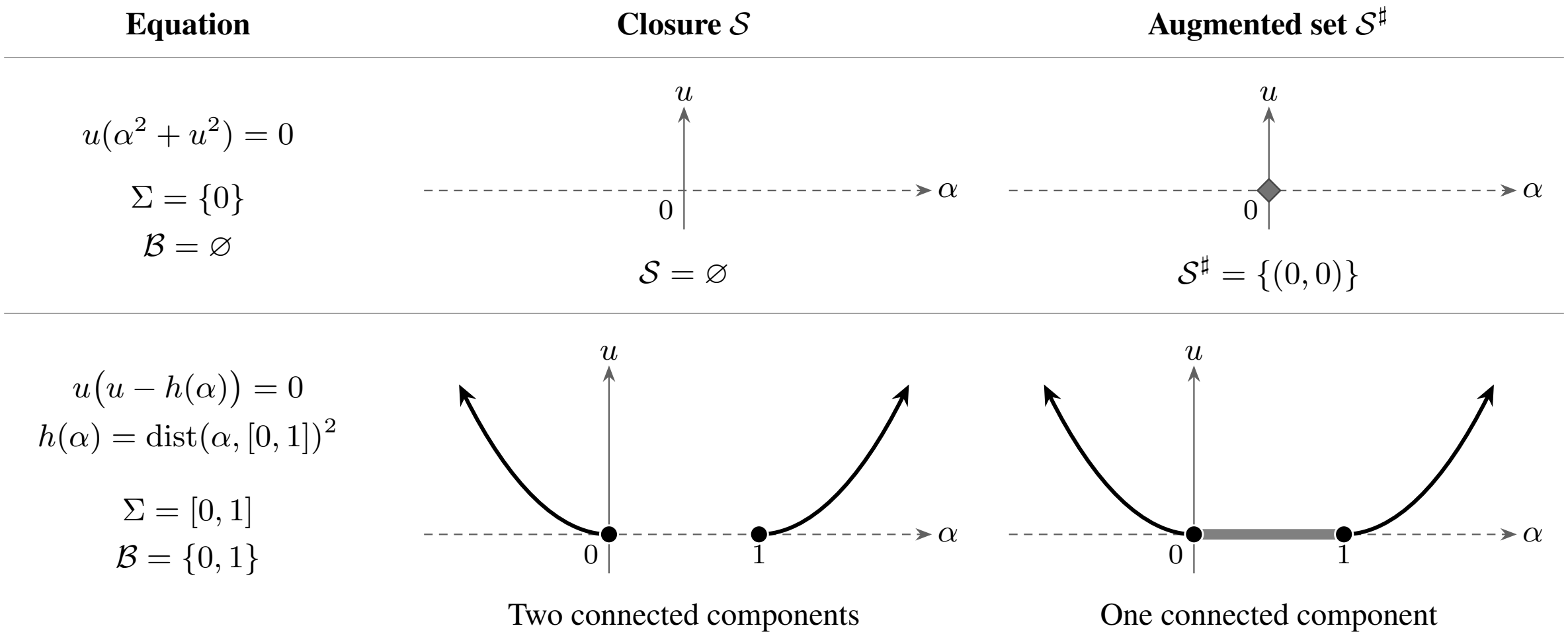

We distinguish two solution sets, illustrated in Figure~\ref{fig:closure-augmentation}. Let
\begin{equation}
	\label{eq:nontrivial-solution-closure}
	\cS:=
	\overline{
		\{(u,\alpha)\in\mathcal U\times A:
		u\neq0,\ G(u,\alpha)=0\}
	}^{\,\mathcal U\times A}.
\end{equation}
Its intersection with the trivial branch consists precisely of
the bifurcation points. We denote their parameter set by
\begin{equation}
	\label{eq:bifurcation-parameter-set}
	\cB:=\{\alpha\in A:(0,\alpha)\in\cS\}.
\end{equation}
By Lemma~\ref{lem:weaker-branch-properties}\textup{(b)} below, regular parameters
cannot be bifurcation parameters. Thus $\cB\subseteq\Sigma$, possibly strictly.
For the balance theorem we set
\begin{equation}
	\label{eq:closed-critical-augmented-set}
	\cS^\sharp:=\cS^0_{u^\ast}
	=\cS\cup\bigl(\{0\}\times\Sigma\bigr).
\end{equation}
Thus the two sets meet the trivial branch in
\begin{equation}
	\label{eq:closed-critical-axis}
	\cS\cap(\{0\}\times A)=\{0\}\times\cB,\qquad
	\cS^\sharp\cap(\{0\}\times A)=\{0\}\times\Sigma.
\end{equation}
Both sets are relatively closed in $\mathcal U\times A$ and consist
of zeros of $G$. Their intersections with $D$ are therefore compact
subsets of $Z_D$. We use $\cS$ for the global alternative and
$\cS^\sharp$ for the separation in Remark~\ref{rem:role-of-augmentation}.

\begin{example}[Critical points and the effect of augmentation]
	\label{ex:augmentation-distinction}
	Let $X=\mathcal U=A=\mathbb R$ and put $F(u,\alpha)=u-G(u,\alpha)$.
	For $G(u,\alpha)=u(\alpha^2+u^2)$,
	the linearization is $T(\alpha)=\alpha^2$, so $\Sigma=\{0\}$.
	There are no nontrivial solutions. Thus $\cB=\varnothing$,
	$\cS=\varnothing$, and $\cS^\sharp=\{(0,0)\}$. This shows that a
	critical trivial point need not be a bifurcation point.

	Augmentation can also join distinct components. Set
	\[
	h(\alpha)=\operatorname{dist}(\alpha,[0,1])^2,\qquad
	G(u,\alpha)=u\bigl(u-h(\alpha)\bigr).
	\]
	Then $T(\alpha)=-h(\alpha)$ and $\Sigma=[0,1]$, whereas
	\[
	\cS
	=\{(\alpha^2,\alpha):\alpha\leq0\}
	\;\cup\;
	\{((\alpha-1)^2,\alpha):\alpha\geq1\}.
	\]
	These two sets are the two connected components of $\cS$, and
	$\cB=\{0,1\}$. Adding $\{0\}\times[0,1]$ joins them into one
	component of $\cS^\sharp$. In particular, the intervening critical
	trivial points are not bifurcation points.
	Both examples satisfy \textup{(H0)--(H3)}: the maps are continuous,
	the state derivatives are jointly continuous, and the maps are
	bounded on bounded cylinders. In finite dimensions
	\textup{(H2)} holds with $k_J=0$.
\end{example}

\subsection{Uniform differentiability and linearization}
\label{subsec:global-linearization}

Under \textup{(H0)--(H2)}, the degree and parity arguments for the
balance theorem and global alternative allow us to replace
\textup{(H3)} by the following assumption.
\begin{enumerate}
	\item[\textup{(H3$'$)}]
	There is a family $S:A\to\mathcal L(X)$, continuous in the operator norm, such that, for every compact interval $J\subset A$,
	\begin{equation}\label{eq:uniform-branch-remainder}
		\omega_J(r):=\sup_{\substack{\alpha\in J\\0<\|u\|\leq r}}
		\frac{\|F(u,\alpha)-S(\alpha)u\|}{\|u\|}
		\longrightarrow0 \qquad(r\downarrow0).
	\end{equation}
\end{enumerate}
Here $\overline B_r(0)\subset\mathcal U$. For a given error tolerance
one radius works for every $\alpha\in J$, although it may depend on $J$.
Thus $D_1F(0,\alpha)=S(\alpha)$ and $T(\alpha)=I_X-S(\alpha)$.
No derivative at a nonzero state is required.
\begin{lemma}[Joint Darbo estimate for the linearization]
	\label{lem:joint-linearization}
	Assume \textup{(H0)--(H2)} and \textup{(H3$'$)}.
	Then, for every compact interval $J\subset A$ and every bounded
	set $B\subset X$, $\chi\bigl(\{S(\alpha)x:\alpha\in J,\ x\in B\}\bigr) \leq k_J\chi(B)$,
	where $k_J\in[0,1)$ is the constant in
	\eqref{eq:uniform-Darbo}.
\end{lemma}

\begin{proof}
	The assertion is immediate for $B=\varnothing$. Assume $B\neq\varnothing$.
	Fix a compact interval $J\subset A$ and a bounded set $B\subset X$. Choose $R>0$ such that $\|x\|\leq R$ for every $x\in B$.
	For sufficiently small $t>0$, we have $tB\subset\mathcal U$. By \eqref{eq:uniform-branch-remainder} and \textup{(H0)},
	\[
	\sup_{\substack{\alpha\in J\\x\in B}}
	\left\|t^{-1}F(tx,\alpha)-S(\alpha)x\right\|
	\leq R\omega_J(tR)=:\varepsilon_t,
	\]
	where $\varepsilon_t\to0$ as $t\downarrow0$. Indeed, for $x\neq0$,
	\[
	\left\|t^{-1}F(tx,\alpha)-S(\alpha)x\right\|= t^{-1}\|F(tx,\alpha)-S(\alpha)(tx)\| \leq \omega_J(tR)\|x\|,
	\]
	and the same estimate is immediate for $x=0$. Set
	$
	\mathcal L_B:=\{S(\alpha)x:\alpha\in J,\ x\in B\}.
	$
	Norm-continuity of $S$ and compactness of $J$ imply $\sup_{\alpha\in J}\|S(\alpha)\|<\infty$, so $\mathcal L_B$
	is bounded. The preceding estimate gives $\mathcal L_B\subset t^{-1}F(tB\times J)+\varepsilon_t\overline B_1(0)$.
	Using monotonicity, subadditivity, and homogeneity of $\chi$, together with \textup{(H2)}, we obtain
	\begin{align*}
		\chi(\mathcal L_B)
		\leq t^{-1}\chi\left(F(tB\times J)\right) +\varepsilon_t\chi\left(\overline B_1(0)\right)
		\leq t^{-1}k_J\chi(tB)+2\varepsilon_t =k_J\chi(B)+2\varepsilon_t.
	\end{align*}
	Letting $t\downarrow0$ proves the assertion.
\end{proof}

\begin{lemma}[Consequences of uniform differentiability along the trivial branch]
	\label{lem:weaker-branch-properties}
	Assume \textup{(H0)--(H2)} and \textup{(H3$'$)}, and put
	\[
	G(u,\alpha):=u-F(u,\alpha),\qquad T(\alpha):=I_X-S(\alpha),\qquad
	\Sigma:=\{\alpha\in A:T(\alpha)\text{ is not invertible}\}.
	\]
	Then the following assertions hold:
	\begin{enumerate}
		\item[(a)]
		The path $T$ is continuous in the operator norm, each $T(\alpha)$ is Fredholm of index zero, and $\Sigma$
		is relatively closed in $A$.

		\item[(b)]
		For every compact interval $J\subset A\setminus\Sigma$,
		there exist constants $r_J>0$ and $c_J>0$ such that
		$\overline B_{r_J}(0)\subset\mathcal U$ and
		\[
		\|G(u,\alpha)\|
		\geq \frac{c_J}{2}\|u\|
		\qquad
		(\alpha\in J,\ \|u\|\leq r_J).
		\]
		Thus the trivial solution is uniformly isolated over $J$.
		In particular, every bifurcation parameter on the trivial
		branch belongs to $\Sigma$.

		\item[(c)]
		For every regular parameter $\alpha$, the local degree satisfies
		\[
		d(\alpha)
		:=\deg(G(\cdot,\alpha),B_r(0),0)
		=\deg(T(\alpha),B_r(0),0)\in\{-1,1\},
		\]
		where $r>0$ is sufficiently small. For any regular endpoints $a<b$ in $A$,
		$
		d(b)=d(a)\,\sigma(T,[a,b]).
		$
	\end{enumerate}
	Moreover, \textup{(H3)} implies \textup{(H3$'$)}.
\end{lemma}

\begin{proof}
	By Lemma~\ref{lem:joint-linearization}, $q_\chi(S(\alpha))<1$.
The essential spectral radius satisfies
$r_{\mathrm{ess}}(S(\alpha))\leq q_\chi(S(\alpha))$ by Section~\ref{subsec:real-parity}
(see also~\cite{stuart:73}). Hence $I_X-tS(\alpha)$ is Fredholm
for $0\leq t\leq1$. Its index is constant along this path and is
zero at $t=0$, so $T(\alpha)$ has index zero. Norm-continuity of $S$
and openness of the invertible operators give the remaining
assertions in~\textup{(a)}.
	To prove \textup{(b)}, fix a compact interval $J\subset A\setminus\Sigma$. Continuity of inversion gives $M_J:=\sup_{\alpha\in J}\|T(\alpha)^{-1}\|<\infty$.
	Set $c_J:=(1+M_J)^{-1}>0$. Then $\|T(\alpha)u\|\geq c_J\|u\|$ for $\alpha\in J,\ u\in X$.
	By \textup{(H3$'$)}, we may choose $r_J>0$ such that $\overline B_{r_J}(0)\subset\mathcal U$ and
	$\omega_J(r_J)<c_J/2$. Consequently, for $\alpha\in J$ and $0<\|u\|\leq r_J$,
	\begin{align*}
		\|G(u,\alpha)\|
		=\|T(\alpha)u-(F(u,\alpha)-S(\alpha)u)\|
		&\geq \|T(\alpha)u\|-\|F(u,\alpha)-S(\alpha)u\|\\
		&\geq \left(c_J-\omega_J(r_J)\right)\|u\|\geq \frac{c_J}{2}\|u\|.
	\end{align*}
	The estimate also holds for $u=0$. Every regular parameter has a relative neighborhood in $A$
	contained in a compact interval of regular parameters. The preceding estimate excludes nontrivial solutions near
	the corresponding trivial point, proving the necessary condition for bifurcation. For \textup{(c)}, fix a regular parameter
	$\alpha$ and consider
	\[
	H_s(u):=(1-s)F(u,\alpha)+sS(\alpha)u,\qquad 0\leq s\leq1.
	\]
	By \textup{(H2)} and Lemma~\ref{lem:joint-linearization}, this is a homotopy of set contractions.
	Indeed, its joint image of a bounded set $B$ is contained in the convex hull of
	$F(B\times\{\alpha\})\cup S(\alpha)B$, so the Darbo estimate holds uniformly in $s$.
	\corr{Taking $J=\{\alpha\}$ and using $\omega_J(r_J)<c_J/2$ as in the proof of \textup{(b)}, we obtain, for $0<r\leq r_J$,}
	\begin{align*}
		\|u-H_s(u)\|
		=\|T(\alpha)u-(1-s)(F(u,\alpha)-S(\alpha)u)\|
		\geq \frac{c_J}{2}\|u\|>0
	\end{align*}
	whenever $\|u\|=r$, uniformly in $s\in[0,1]$. Homotopy invariance therefore yields $\deg(G(\cdot,\alpha),B_r(0),0)=\deg(T(\alpha),B_r(0),0)$.
	Since $T(\alpha)$ is invertible and $S(\alpha)$ is a linear strict set contraction, the latter degree belongs to
	$\{-1,1\}$. The degree--parity identity for the linear path $T$ now gives
	$
	d(b)=d(a)\,\sigma(T,[a,b])
	$
	for arbitrary regular endpoints $a<b$.

	Finally, under \textup{(H3)}, define $S(\alpha)=D_1F(0,\alpha)$.
	For every compact interval $J\subset A$, all $\alpha\in J$ and all sufficiently small $u$,
	\[
	F(u,\alpha)-S(\alpha)u
	=
	\int_0^1
	\bigl(D_1F(su,\alpha)-D_1F(0,\alpha)\bigr)u\,ds.
	\]
	Operator-norm continuity of the state derivative and compactness
	of $\{0\}\times J$ imply
	\[
	\sup_{\substack{\alpha\in J\\\|v\|\leq r}}
	\|D_1F(v,\alpha)-D_1F(0,\alpha)\|
	\longrightarrow0
	\qquad(r\downarrow0).
	\]
	Dividing the integral estimate by $\|u\|$ proves
	\eqref{eq:uniform-branch-remainder}, and hence
	\textup{(H3$'$)}.
\end{proof}

Condition \eqref{eq:uniform-branch-remainder} cannot be replaced by differentiability at the points of the trivial branch, even if the resulting derivatives depend continuously on the parameter in the operator norm. To see this, let $X=\mathcal U=A=\mathbb R$, choose $\psi\in C_c^\infty((1/2,3/2))$ with $0\leq\psi\leq1$ and $\psi(1)=1$, extend $\psi$ by zero to $\mathbb R$, and set
\begin{equation}\label{eq:pointwise-branch-example}
	F(u,\alpha)=
	\begin{cases}
		u\,\psi(u/\alpha^2),&\alpha\neq0,\\
		0,&\alpha=0.
	\end{cases}
\end{equation}
The support of $\psi$ gives continuity at $(u,0)$ for $u\ne0$, and
$|F(u,\alpha)|\le |u|$ gives continuity at the origin and boundedness
on bounded cylinders. Thus \textup{(H0)--(H2)} hold with $k_J=0$.
Every slice is smooth and vanishes near zero, so $S(\alpha)=0$ and
$T(\alpha)=I_{\mathbb R}$ throughout. Yet
$F(\alpha^2,\alpha)=\alpha^2$ for $\alpha\ne0$. These nontrivial
solutions approach $(0,0)$, giving bifurcation at a regular
parameter. Their relative error is one, so
\eqref{eq:uniform-branch-remainder} fails on every nondegenerate
interval containing zero. Since $\psi'(1)=0$, we also have
$D_1F(\alpha^2,\alpha)=1$ for $\alpha\ne0$, whereas $D_1F(0,0)=0$.

Joint continuity of the state derivative suffices for the uniform
estimate by Lemma~\ref{lem:weaker-branch-properties}.
To see that the estimate can also hold with a discontinuous state derivative,
take $F(u,\alpha)=u^2\sin(1/u)$ for $u\ne0$ and $F(0,\alpha)=0$. Here
$S(\alpha)=0$ and $\omega_J(r)\le r$ on every compact parameter interval $J$,
while $D_1F(u,\alpha)=2u\sin(1/u)-\cos(1/u)$ for $u\ne0$ has no limit at zero.

For Stuart's equation $u=\alpha\Gamma(u)$, condition \textup{(H3$'$)}
follows from differentiability of $\Gamma$ at zero
(Section~\ref{subsec:global-stuart-comparison}).

\subsection{Parity transport and separating neighborhoods}
\label{subsec:global-separation}
Unless stated otherwise, we assume \textup{(H0)--(H2)} and \textup{(H3$'$)}
throughout the rest of this section.
For regular $\alpha$, let $d(\alpha):=\deg(G_\alpha,B_\delta(0),0)\in\{-1,1\}$,
where $\delta>0$ is sufficiently small. This local degree is independent
of the sufficiently small radius. The degree--parity
compatibility gives, for regular $a<b$,
\begin{equation}
	\label{eq:closed-critical-degree-parity}
	d(b)=d(a)\sigma(T,[a,b]).
\end{equation}
In particular, $d$ is constant on every regular parameter interval. Whenever regular parameters exist, fix one
regular reference parameter $\alpha_\ast$ and one sign $\varepsilon_\ast\in\{-1,1\}$. For every regular $\alpha$, define
\begin{equation}
	\label{eq:closed-critical-transport}
	e(\alpha)
	:=\varepsilon_\ast
	\sigma(T,[\min\{\alpha_\ast,\alpha\},\max\{\alpha_\ast,\alpha\}]).
\end{equation}
At $\alpha=\alpha_\ast$, the parity factor is understood as $1$. Multiplicativity of parity and
\eqref{eq:closed-critical-degree-parity} yield
\begin{equation}
	\label{eq:closed-critical-compatibility}
	e(b)=e(a)\sigma(T,[a,b]),
	\quad
	d(\alpha)=\eta e(\alpha),
	\quad
	\eta=d(\alpha_\ast)\varepsilon_\ast\in\{-1,1\}.
\end{equation}
The reference parameter and sign are fixed throughout the section.
Changing $\varepsilon_\ast$ reverses every endpoint difference and
leaves all balance identities unchanged. If there are no regular
parameters, the statements below involving regular endpoints have
only their empty-family cases.

\begin{lemma}[Separating neighborhoods of compact components]
	\label{lem:general-separation}
	Let $\mathcal Z$ be either $\cS$ or $\cS^\sharp$.
	Let $\cC$ be a compact connected component of $\mathcal Z$ contained
	in $\mathcal U\times\operatorname{int}A$. For every open neighborhood
	$V$ of $\cC$, there exists a bounded open set
	$\Omega\subset X\times\mathbb R$ such that
	\[
	\cC\subset\Omega\subset\overline\Omega
	\subset V\cap(\mathcal U\times\operatorname{int}A),
	\qquad
	\partial\Omega\cap\mathcal Z=\emptyset.
	\]
	The parameter projection of $\overline\Omega$ may be required to lie
	in a compact subinterval of $\operatorname{int}A$.
\end{lemma}

\begin{figure}[!htb]
    \centering
\begin{tikzpicture}[
  x=1cm,y=1cm,font=\small,inner sep=1.4pt,
  frameW/.style={draw=black!60,line width=.55pt},
  component/.style={draw=black,line width=1.16pt},
  remainder/.style={draw=black!68,line width=1.16pt,line cap=round},
  leader/.style={draw=black!70,line width=.43pt},
  crossing/.style={circle,fill=black,draw=white,line width=.5pt,
                   inner sep=0pt,minimum size=4.8pt},
  sepboundary/.style={draw=black,line width=.8pt,
                      dash pattern=on 3.2pt off 2.25pt}
]
  \foreach \offset/\stepno in {0/1,8.00/2}{
    \begin{scope}[xshift=\offset cm]
      \draw[frameW] (0,0) rectangle (7.12,4.04);
      \node at (.40,3.69) {$W$};
      \ifnum\stepno=2
        \path[fill=black!10,sepboundary]
          (3.38,2.98)
          arc[start angle=36.869898,end angle=323.130102,radius=1.60cm]
          arc[start angle=-126.869898,end angle=126.869898,radius=1.20cm]
          --cycle;
      \fi
      \draw[component] (2.10,2.02) circle[radius=.72cm];
      \draw[component] (4.10,2.02) circle[radius=.32cm];
      \node at (2.10,2.02) {$\mathcal C$};
      \draw[black!35,line width=1.05pt] (5.39,-.32)
        .. controls (5.52,-.21) and (5.68,-.10) .. (5.84,0);
      \draw[remainder] (5.84,0)
        .. controls (6.85,.63) and (6.76,1.42) .. (6.17,2.02)
        .. controls (5.58,2.62) and (5.50,3.42) .. (6.29,4.04);
      \draw[black!35,line width=1.05pt] (6.29,4.04)
        .. controls (6.43,4.15) and (6.57,4.24) .. (6.69,4.34);
      \node[crossing] at (5.84,0) {};
      \node[crossing] at (6.29,4.04) {};
      \node at (5.90,1.23) {$M_1$};
      \ifnum\stepno=1
        \node at (3.10,3.36) {$M_0$};
        \draw[leader] (2.82,3.22)--(2.40,2.77);
        \draw[leader] (3.37,3.22)--(3.96,2.42);
        \node at (3.56,-.56)
          {$M=\mathcal Z\cap\overline W=M_0\mathbin{\dot\cup}M_1$};
      \else
        \node at (2.10,3.16) {$\Omega$};
        \node at (4.40,3.57) {$\partial\Omega$};
        \draw[leader] (4.31,3.37)--(4.21,3.22);
        \node at (3.56,-.56)
          {$\overline\Omega\subset W,\qquad\partial\Omega\cap\mathcal Z=\varnothing$};
      \fi
    \end{scope}
  }
\end{tikzpicture}%
    \caption[Separating neighborhoods of compact components]{%
    Construction of $\Omega$ in Lemma~\ref{lem:general-separation}.
    The two circles form $M_0$, with $\cC$ the larger circle.
    The gray arc in $\overline W$ is $M_1$, and the black dots mark
    $\mathcal Z\cap\partial W$. In this example, the shaded neighborhood
    satisfies $\Omega\cap\mathcal Z=M_0\supsetneq\cC$ and its dashed boundary
    is disjoint from $\mathcal Z$.}
    \label{fig:separating-neighborhood}
\end{figure}
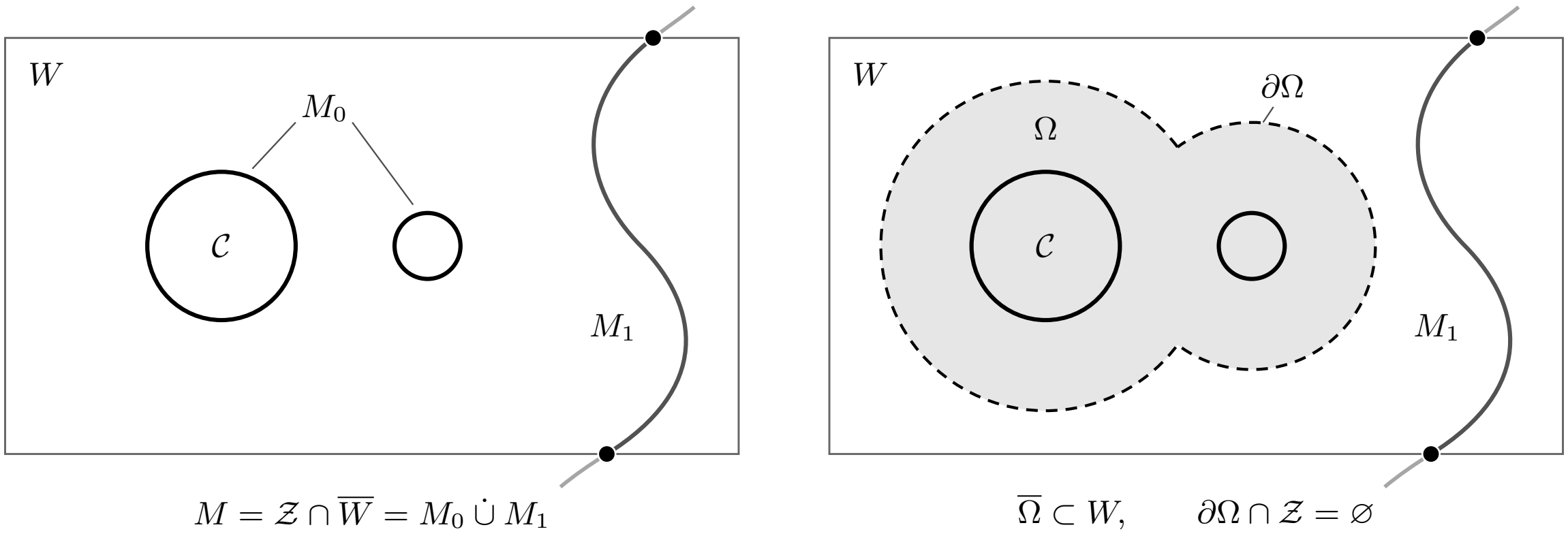

\begin{proof}
	By compactness of $\cC$, choose a bounded open neighborhood $W$ whose closure is contained in
	$V\cap(\mathcal U\times\operatorname{int}A)$ and whose parameter projection lies in a compact subinterval of $\operatorname{int}A$.
	The standing compactness property implies that $M:=\mathcal Z\cap\overline W$ is compact. No connected component of $M$ meets both $\cC$ and
	$\partial W$: every connected subset of $\mathcal Z$ intersecting $\cC$ is contained in $\cC$, and $\cC\subset W$.
	The separation lemma for compact metric spaces \cite{Whyburn} therefore gives
	disjoint compact sets $M_0,M_1$ such that
	\[
	M=M_0\cup M_1,
	\qquad
	\cC\subset M_0,
	\qquad
	M\cap\partial W\subset M_1.
	\]
	In particular, $M_0\subset W$. Choose an open metric neighborhood
	$\Omega$ of $M_0$ sufficiently small that
	$\overline\Omega\subset W$ and
	$\overline\Omega\cap M_1=\emptyset$.
	Its boundary misses both $M_0$ and $M_1$ (see Figure~\ref{fig:separating-neighborhood}).
	Since $\partial\Omega\subset W$, every point of
	$\partial\Omega\cap\mathcal Z$ would belong to $M$.
	Thus $\partial\Omega\cap\mathcal Z=\emptyset$.
	The remaining assertions follow from the choice of $W$.
\end{proof}

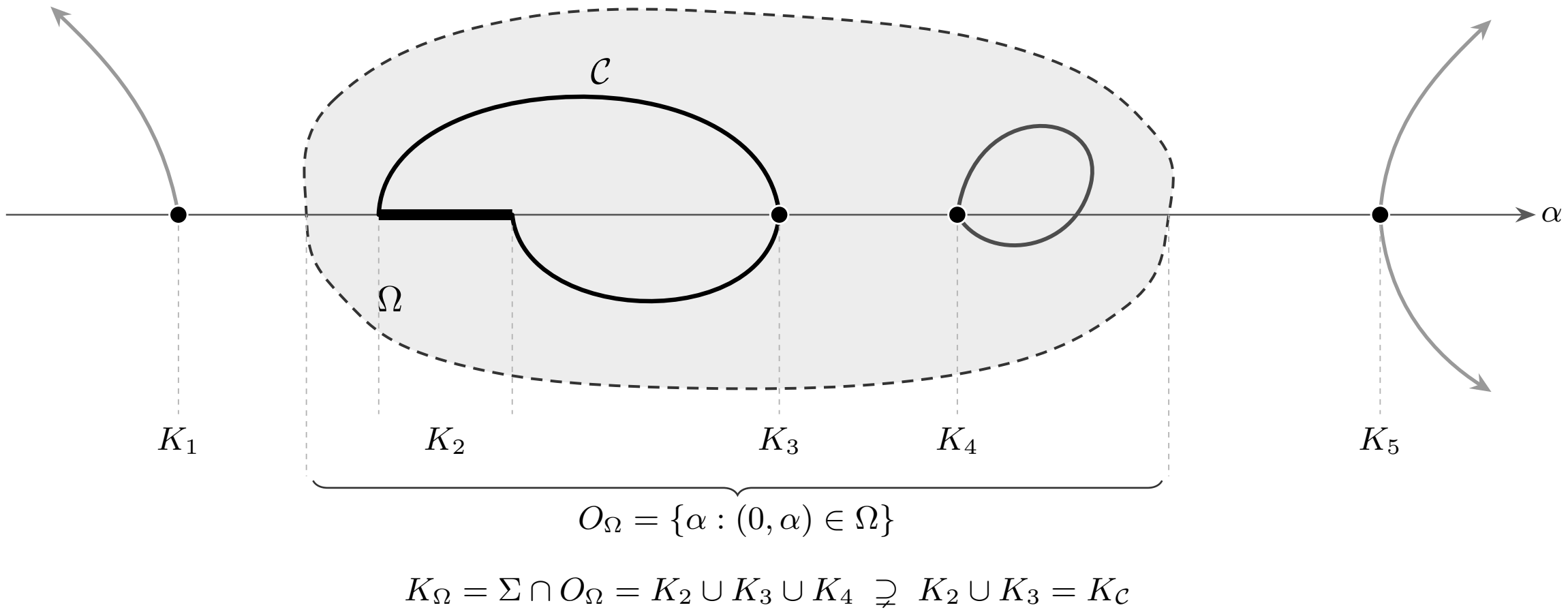
\begin{figure}[!htb]
    \centering
\begin{tikzpicture}[
  x=1.08cm,y=.86cm,font=\small,inner sep=1.2pt,
  axis/.style={draw=black!65,line width=.5pt,-{Stealth[length=2mm]}},
  omega/.style={fill=black!7,draw=black!80,line width=.75pt,
                dash pattern=on 3.2pt off 2.2pt},
  component/.style={draw=black,line width=1.2pt,line cap=round},
  second/.style={draw=black!70,line width=1.1pt,line cap=round},
  other/.style={draw=black!40,line width=1pt,line cap=round},
  runs out/.style={other,-{Stealth[length=2mm,width=1.7mm]}},
  crit point/.style={circle,fill=black,draw=white,line width=.55pt,
                     inner sep=0pt,minimum size=5pt},
  crit seg/.style={draw=black,line width=3pt,line cap=butt},
  guide/.style={draw=black!30,line width=.35pt,dash pattern=on 1.5pt off 1.5pt},
  brace/.style={draw=black!80,decorate,
                decoration={brace,mirror,amplitude=4pt},line width=.5pt}
]
  \draw[omega] plot[smooth cycle,tension=.7] coordinates
    {(2.35,0) (2.6,1.3) (4.2,2.2) (6.6,2.25) (8.8,1.85) (9.95,.95) (10.1,0)
     (9.7,-1.05) (8.2,-1.8) (5.6,-1.95) (3.6,-1.65) (2.65,-.9)};
  \node[font=\normalsize] at (3.1,-.95) {$\Omega$};

  \draw[axis] (-.35,0)--(13.4,0) node[right] {$\alpha$};

  \draw[runs out] (1.2,0) .. controls (1.05,1.1) and (.55,1.75) .. (.05,2.35);
  \draw[runs out] (12,0) .. controls (12.05,1.0) and (12.5,1.6) .. (13,2.2);
  \draw[runs out] (12,0) .. controls (12.05,-1.0) and (12.5,-1.6) .. (13,-2.0);

  \draw[component] (3,0) .. controls (3.05,1.7) and (6.45,1.85) .. (6.6,0);
  \draw[component] (4.2,0) .. controls (4.3,-1.25) and (6.5,-1.35) .. (6.6,0);
  \node[font=\normalsize] at (5.0,1.62) {$\mathcal C$};
  \draw[second] (8.2,0) .. controls (8.35,1.35) and (9.55,1.2) .. (9.4,.35)
                        .. controls (9.25,-.45) and (8.45,-.55) .. (8.2,0);

  \draw[crit seg] (3,0)--(4.2,0);
  \foreach \t in {1.2,6.6,8.2,12} \node[crit point] at (\t,0) {};

  \foreach \t in {1.2,3,4.2,6.6,8.2,12} \draw[guide] (\t,-.12)--(\t,-2.25);
  \foreach \t in {2.35,10.1} \draw[guide] (\t,0)--(\t,-2.95);
  \node at (1.2,-2.55) {$K_1$};
  \node at (3.6,-2.55) {$K_2$};
  \node at (6.6,-2.55) {$K_3$};
  \node at (8.2,-2.55) {$K_4$};
  \node at (12,-2.55) {$K_5$};
  \draw[brace] (2.41,-3.0)--(10.04,-3.0);
  \node at (6.22,-3.45) {$O_\Omega=\{\alpha:(0,\alpha)\in\Omega\}$};
  \node at (6.5,-4.25)
    {$K_\Omega=\Sigma\cap O_\Omega=K_2\cup K_3\cup K_4
      \;\supsetneq\; K_2\cup K_3=K_{\mathcal C}$};
\end{tikzpicture}
    \caption[The critical part selected by a separating neighborhood]{%
    The five connected components $K_1,\ldots,K_5$ of $\Sigma$ are marked
    on the $\alpha$-axis. The shaded neighborhood $\Omega$ contains two
    components of $\cS^\sharp$, with $\partial\Omega\cap\cS^\sharp=\emptyset$.
    The component $\cC$ meets the trivial
    branch over $K_{\cC}:=\{\alpha\in\Sigma:(0,\alpha)\in\cC\}=K_2\cup K_3$.
    The second component contributes $K_4$, so $K_\Omega$ strictly contains $K_{\cC}$.}
    \label{fig:selected-critical-part}
\end{figure}

We describe the critical set selected by a separating neighborhood
before stating the balance theorem. Let $\Omega\subset X\times\mathbb R$
be bounded and open. Assume that, for some compact interval
$J\subset\operatorname{int}A$,
\begin{equation}
	\label{eq:closed-critical-separating-domain}
	\overline\Omega\subset\mathcal U\times J,
	\qquad
	\partial\Omega\cap\cS^\sharp=\emptyset.
\end{equation}
Define
\[
O_\Omega:=\{\alpha:(0,\alpha)\in\Omega\},
\qquad
K_\Omega:=\{\alpha\in\Sigma:(0,\alpha)\in\overline\Omega\}.
\]
The set $O_\Omega$ is bounded and open, and $K_\Omega$ is a compact
subset of $J$. Every critical trivial point in $\overline\Omega$
belongs to $\cS^\sharp$ and hence cannot lie on $\partial\Omega$.
Therefore,
\begin{equation}
	\label{eq:closed-critical-selected-set}
	K_\Omega=\Sigma\cap O_\Omega\subset O_\Omega.
\end{equation}
A separating neighborhood $\Omega$ of a compact component $\cC$ of
$\cS^\sharp$ may also contain critical trivial points outside $\cC$
(see Figure~\ref{fig:selected-critical-part}).

\begin{remark}[Why the balance theorem uses the augmented set]
	\label{rem:role-of-augmentation}
If $\partial\Omega$ avoided only $\cS$, it could contain
$(0,\alpha)$ with $\alpha\in\Sigma\setminus\cB$.
Then \eqref{eq:closed-critical-selected-set} could fail, obstructing
the choice of regular endpoints. For any connected component $K$ of $\Sigma$,
the set $\{0\}\times K$ is a connected subset of $\cS^\sharp$.
Thus every component of $\cS^\sharp$ that meets $\{0\}\times K$
contains it. Corollary~\ref{thm:sum-J-parity-compact} uses this fact,
which can fail for $\cS$ (Example~\ref{ex:augmentation-distinction}).
\end{remark}

A \emph{finite interval decomposition} of $K_\Omega$ is a family
of pairwise disjoint compact intervals
\[
[a_1,b_1],\ldots,[a_m,b_m]\subset O_\Omega,
\qquad
a_1<b_1<a_2<b_2<\cdots<a_m<b_m,
\]
whose endpoints are regular and whose critical parts
$K_{\Omega,j}:=\Sigma\cap[a_j,b_j]$ are nonempty and satisfy
\begin{equation}
	\label{eq:decomp}
	K_\Omega=\bigcup_{j=1}^m K_{\Omega,j}.
\end{equation}
If $K_\Omega=\emptyset$, the decomposition is the empty family, with $m=0$. The sets $K_{\Omega,j}$ need not be connected and may have
infinitely many connected components.

Such a decomposition always exists. Indeed, the connected components of $O_\Omega$ meeting $K_\Omega$ are disjoint open intervals covering
this compact set. A finite subcover shows that only finitely many of these components meet $K_\Omega$; denote them by
$H_1,\ldots,H_m$ in increasing order. Each $K_\Omega\cap H_j$ is compact: its complement in $K_\Omega$
is the union of the other finitely many relatively open pieces. Choose
\[
a_j<\min(K_\Omega\cap H_j)
\leq\max(K_\Omega\cap H_j)<b_j,
\qquad
[a_j,b_j]\subset H_j.
\]
By \eqref{eq:closed-critical-selected-set}, every critical parameter in $H_j$ already belongs to $K_\Omega$.
The endpoints are therefore regular and $\Sigma\cap[a_j,b_j]=K_\Omega\cap H_j$.
This proves \eqref{eq:decomp}. The finite family is obtained from compactness, without restricting the number of critical components.

\subsection{Balance for arbitrary closed critical sets}
\label{subsec:global-balance-principle}

\begin{theorem}[Parity balance for an arbitrary closed critical set]
	\label{thm:block} Assume \textup{(H0)--(H2)} and \textup{(H3$'$)}.
Let $\Omega\subset X\times\mathbb R$ be bounded and open and satisfy
	\eqref{eq:closed-critical-separating-domain}. For every finite interval decomposition
	$\{[a_j,b_j]\}_{j=1}^m$ of $K_\Omega$,
	\begin{align}
		\sum_{j=1}^m\bigl(e(b_j)-e(a_j)\bigr)&=0,
		\label{eq:blockbalance}\\
		\prod_{j=1}^m\sigma(T,[a_j,b_j])&=1.
		\label{eq:blockproduct}
	\end{align}
	The empty sum is zero and the empty product is one. Every compact connected component of $\cS^\sharp$ in the interior domain has such separating neighborhoods inside every prescribed
	open neighborhood.
\end{theorem}
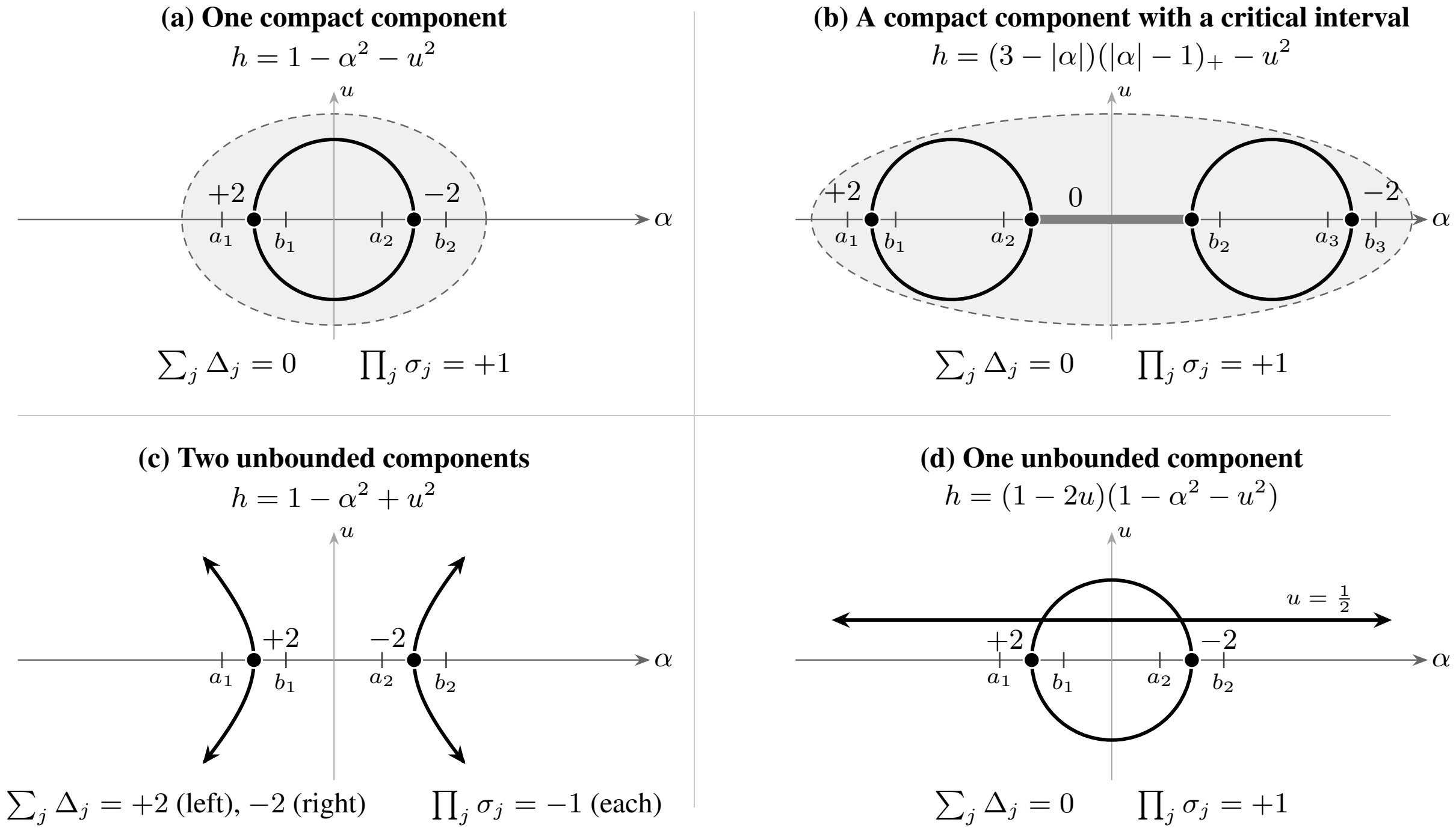
\begin{figure}[!tbp]
    \centering
\begin{tikzpicture}[
  x=.88cm,y=.88cm,font=\small,inner sep=1pt,
  case title/.style={font=\small\bfseries,inner sep=0pt},
  main curve/.style={draw=black,line width=1.1pt,line cap=round,line join=round},
  runs out/.style={main curve,{Stealth[length=2mm,width=1.7mm]}-{Stealth[length=2mm,width=1.7mm]}},
  trivial/.style={draw=black!60,line width=.45pt,-{Stealth[length=1.7mm]}},
  u axis/.style={draw=black!35,line width=.35pt,-{Stealth[length=1.4mm]}},
  contact/.style={circle,fill=black,draw=white,line width=.6pt,
                  minimum size=5pt,inner sep=0pt},
  region/.style={fill=black!6,draw=black!60,line width=.47pt,
                 dash pattern=on 2.6pt off 1.85pt},
  guide/.style={draw=black!25,line width=.32pt},
  value/.style={font=\small,inner sep=1pt},
  endpoint/.style={draw=black!75,line width=.5pt},
  endlabel/.style={font=\scriptsize,inner sep=1pt,anchor=north}
]
  \draw[guide] (4.5,-7.35)--(4.5,2.6);
  \draw[guide] (-3.95,-2.45)--(13.2,-2.45);
  \foreach \hpos/\vpos/\kind in {0/0/1,9/0/2,0/-5.1/3,9/-5.1/4}{
    \begin{scope}[xshift=\hpos*.95cm,yshift=\vpos*.95cm]
      \ifnum\kind=1
        \draw[region] (0,0) ellipse[x radius=1.9,y radius=1.32];
      \fi
      \ifnum\kind=2
        \draw[region] (0,0) ellipse[x radius=3.75,y radius=1.32];
      \fi
      \draw[trivial] (-3.95,0)--(3.95,0) node[right] {$\alpha$};
      \draw[u axis] (0,-1.5)--(0,1.6) node[right,font=\scriptsize,inner sep=1.5pt] {$u$};
      \ifcase\kind\relax
      \or
        \node[case title] at (0,2.5) {(a) One compact component};
        \node at (0,2.05) {$h=1-\alpha^2-u^2$};
        \draw[main curve] (0,0) circle[radius=1];
        \foreach \x in {-1,1} \node[contact] at (\x,0) {};
        \node[value,anchor=south east] at (-1.06,.14) {$+2$};
        \node[value,anchor=south west] at ( 1.06,.14) {$-2$};
        \foreach \t/\lab in {-1.4/a_1,-.6/b_1,.6/a_2,1.4/b_2}{
          \draw[endpoint] (\t,-.1)--(\t,.1);
          \node[endlabel] at (\t,-.12) {$\lab$};
        }
      \or
        \node[case title] at (0,2.5) {(b) A compact component with a critical interval};
        \node at (0,2.05) {$h=(3-|\alpha|)(|\alpha|-1)_+-u^2$};
        \draw[black!50,line width=2.9pt,line cap=butt] (-1,0)--(1,0);
        \foreach \x in {-2,2}
          \draw[main curve] (\x,0) circle[radius=1];
        \foreach \x in {-3,-1,1,3} \node[contact] at (\x,0) {};
        \node[value,anchor=south east] at (-3.08,.16) {$+2$};
        \node[value,anchor=south] at (-.45,.12) {$0$};
        \node[value,anchor=south west] at ( 3.08,.16) {$-2$};
        \foreach \t/\lab in {-3.3/a_1,-2.7/b_1,-1.35/a_2,1.35/b_2,2.7/a_3,3.3/b_3}{
          \draw[endpoint] (\t,-.1)--(\t,.1);
          \node[endlabel] at (\t,-.12) {$\lab$};
        }
      \or
        \node[case title] at (0,2.5) {(c) Two unbounded components};
        \node at (0,2.05) {$h=1-\alpha^2+u^2$};
        \foreach \sg in {-1,1}{
          \draw[runs out] plot[domain=-1.3:1.3,variable=\s,samples=81]
            ({\sg*sqrt(1+\s*\s)},{\s});
          \node[contact] at (\sg,0) {};
        }
        \node[value,anchor=south west] at (-.95,.08) {$+2$};
        \node[value,anchor=south east] at ( .95,.08) {$-2$};
        \foreach \t/\lab in {-1.4/a_1,-.6/b_1,.6/a_2,1.4/b_2}{
          \draw[endpoint] (\t,-.1)--(\t,.1);
          \node[endlabel] at (\t,-.12) {$\lab$};
        }
      \or
        \node[case title] at (0,2.5) {(d) One unbounded component};
        \node at (0,2.05) {$h=(1-2u)(1-\alpha^2-u^2)$};
        \draw[main curve] (0,0) circle[radius=1];
        \draw[runs out] (-3.5,.5)--(3.5,.5);
        \node[font=\scriptsize,anchor=south] at (2.6,.55) {$u=\tfrac12$};
        \foreach \x in {-1,1} \node[contact] at (\x,0) {};
        \node[value,anchor=south east] at (-1.05,.06) {$+2$};
        \node[value,anchor=south west] at ( 1.05,.06) {$-2$};
        \foreach \t/\lab in {-1.4/a_1,-.6/b_1,.6/a_2,1.4/b_2}{
          \draw[endpoint] (\t,-.1)--(\t,.1);
          \node[endlabel] at (\t,-.12) {$\lab$};
        }
      \fi
      \ifnum\kind=3
        \node at (0,-1.85)
          {$\sum_j\Delta_j=+2$ (left), $-2$ (right) \qquad $\prod_j\sigma_j=-1$ (each)};
      \else
        \node at (0,-1.85) {$\sum_j\Delta_j=0 \qquad \prod_j\sigma_j=+1$};
      \fi
    \end{scope}
  }
\end{tikzpicture}%
    \setlength{\abovecaptionskip}{5pt}
    \small
    \captionof{figure}[Signed balance on compact and unbounded components]{%
    Theorem~\ref{thm:block} for $G(u,\alpha)=u h(u,\alpha)$ on $\mathbb R^2$, with $r_+=\max\{r,0\}$ and $e(\alpha)=\sgn h(0,\alpha)$ at regular parameters.
    For each component of $\cS^\sharp$, we sum $\Delta_j=e(b_j)-e(a_j)$ and multiply $\sigma_j=\sigma(T,[a_j,b_j])$,
    isolating each critical point or interval separately; the ticks on the $\alpha$-axis mark the endpoints $a_j<b_j$.
    Shading marks $\Omega$ in (a) and (b). The segment $[-1,1]$ in (b) contributes zero.
    The jumps in (c) occur on different components. In (d) they cancel on one unbounded component.}
    \label{fig:balance-cases}
\end{figure}

\begin{proof}
	The last assertion follows from Lemma~\ref{lem:general-separation}. If $m=0$, the two identities are immediate. Assume $m\geq1$.
	\corr{Let $\pi$ denote the parameter projection, and choose $\alpha_a,\alpha_b\in\operatorname{int}A$ with
		$\alpha_a<\inf\pi(\overline\Omega)$ and $\alpha_b>\sup\pi(\overline\Omega)$; this is possible because
		$\pi(\overline\Omega)\subset J\subset\operatorname{int}A$ by \eqref{eq:closed-critical-separating-domain}.} These two parameters need not be
	regular. Since $\{0\}\times[a_j,b_j]\subset\Omega,$ compactness of these finitely many trivial segments gives $r_0>0$ such that
	\begin{equation}
		\label{eq:closed-critical-tubes}
		\overline B_{r_0}(0)\times[a_j,b_j]\subset\Omega,
		\qquad j=1,\ldots,m.
	\end{equation}
	Set
	\[
	J_0=[\alpha_a,a_1],
	\qquad
	J_j=[b_j,a_{j+1}]\quad(1\leq j<m),
	\qquad
	J_m=[b_m,\alpha_b],
	\]
	and write $\mathcal J=\bigcup_{j=0}^m J_j$. By the standing compactness property, the set $Z_{\mathcal J}:=\cS^\sharp\cap\overline\Omega\cap(X\times\mathcal J)$
	is compact. It does not meet the trivial branch. Otherwise, \eqref{eq:closed-critical-axis} would place the parameter
	of such a point in $K_\Omega\cap\mathcal J$, which is empty by \eqref{eq:decomp} and the regularity of all endpoints.
	If $Z_{\mathcal J}\neq\emptyset$, the norm of its first coordinate has a positive minimum. Choose $0<\rho<r_0$ below that minimum.
	If $Z_{\mathcal J}=\emptyset$, take any $0<\rho<r_0$. Since every nontrivial zero belongs to $\cS^\sharp$,
	\begin{equation}
		\label{eq:closed-critical-small-zeros}
		G_\alpha(u)\neq0
		\quad\text{whenever}\quad
		(u,\alpha)\in\overline\Omega,\quad
		\alpha\in\mathcal J,\quad
		0<\|u\|\leq\rho.
	\end{equation}
	For $\alpha\in A$, put $\Omega_\alpha:=\{u\in X:(u,\alpha)\in\Omega\}$. The degree
	\[
	\deg\left(G_\alpha,\Omega_\alpha\setminus\overline B_\rho(0),0\right)
	\]
	is well defined on each $J_j$. The outer boundary has no nontrivial zero by \eqref{eq:closed-critical-separating-domain}, and the inner boundary
	is zero-free by \eqref{eq:closed-critical-small-zeros}.
	\corr{To see that it is constant on $J_j$, put
		$\mathcal V_j:=\{(u,\alpha)\in\Omega:\alpha\in J_j,\ \|u\|>\rho\}$, a bounded relatively open subset of $X\times J_j$.
		\TBrev{Its relative boundary lies in
        $\bigl((\partial\Omega\cap\{\|u\|\geq\rho\})\cup
        (\overline\Omega\cap\{\|u\|=\rho\})\bigr)\cap(X\times J_j)$.} Zeros of $G$ in the first set are
		nontrivial and hence belong to $\cS^\sharp$, which is excluded by \eqref{eq:closed-critical-separating-domain}; zeros in the second set
		are excluded by \eqref{eq:closed-critical-small-zeros}. Property~\ref{d:varying-domains}, applied after an affine
		reparametrization of $J_j$ onto $[0,1]$ and with the Darbo estimate \textup{(H2)} on $[\alpha_a,\alpha_b]$, therefore shows that the
		degree is constant on $J_j$.} Denote these constants by $c_0,\ldots,c_m$. The sections at $\alpha_a$ and $\alpha_b$ are empty, so
	\begin{equation}
		\label{eq:closed-critical-end-degrees} c_0=c_m=0.
	\end{equation}
	Apply \ref{d:varying-domains} also to $\Omega\cap(X\times[a_j,b_j])$.
	Its relative boundary lies in $\partial\Omega$ and thus contains no nontrivial zero.
	The trivial zeros are interior by \eqref{eq:closed-critical-tubes}.
	Hence $\deg(G_\alpha,\Omega_\alpha,0)$ is constant on $[a_j,b_j]$.
	At each endpoint, \eqref{eq:closed-critical-small-zeros} shows that
	zero is the only zero in $\overline B_\rho(0)$. Excision identifies its degree on $B_\rho(0)$ with the local degree
	$d$ at that endpoint. Continuation on $[a_j,b_j]$ and additivity thus give
	\begin{equation}
		\label{eq:closed-critical-degree-balance}
		c_{j-1}+d(a_j)=c_j+d(b_j),
		\quad j=1,\ldots,m.
	\end{equation}
	Summation and \eqref{eq:closed-critical-end-degrees} yield $0=c_0-c_m=\sum_{j=1}^m\bigl(d(b_j)-d(a_j)\bigr)$.
	Using $d(\alpha)=\eta e(\alpha)$ from \eqref{eq:closed-critical-compatibility}, with one common nonzero
	sign $\eta$, proves \eqref{eq:blockbalance}. For every $j$,
	\[
	e(b_j)-e(a_j)=e(a_j)\left(\sigma(T,[a_j,b_j])-1\right).
	\]
	A positive parity contributes zero, and a negative parity contributes either $+2$ or $-2$. By \eqref{eq:blockbalance}, the numbers of positive
	and negative nonzero contributions are equal. Hence the total number of negative interval parities is even,
	which proves \eqref{eq:blockproduct}.

\end{proof}

\begin{figure}[!htb]
	\centering
    \begin{tikzpicture}[
        x=1.135cm,y=.79cm,font=\small,inner sep=1.3pt,
        axis/.style={draw=black!68,line width=.5pt,-{Stealth[length=2mm]}},
        omega boundary/.style={draw=black!83,dash pattern=on 4pt off 2.2pt,line width=.8pt},
        component/.style={draw=black,line width=1.35pt},
        cylinder/.style={draw=black!90,fill=black!32,line width=.7pt},
        partition/.style={draw=black!45,dash pattern=on 2pt off 1.8pt,line width=.4pt},
        cut edge/.style={draw=black!65,dash pattern=on 3pt off 2pt,line width=.5pt},
        interval brace/.style={draw=black!84,decorate,
            decoration={brace,mirror,amplitude=4pt},line width=.55pt},
        critical/.style={circle,fill=black,draw=white,line width=.55pt,
                         inner sep=0pt,minimum size=5.1pt}
    ]
        \fill[black!4] (6,0) ellipse[x radius=4.5,y radius=2.80];
        \begin{scope}
            \clip (6,0) ellipse[x radius=4.5,y radius=2.80];
            \fill[black!14] (0,-.36) rectangle (12,.36);
            \foreach \h in {-.36,.36}
                \draw[cut edge] (0,\h)--(12,\h);
            \foreach \t in {2.4,3.6,8.4,9.6}
                \draw[partition] (\t,0)--(\t,2.9);
        \end{scope}
        \foreach \t in {2.4,3.6,8.4,9.6}
            \draw[partition] (\t,-.78)--(\t,-2.91);
        \draw[partition] (12,-.10)--(12,-2.91);
        \draw[cylinder] (2.4,-.78) rectangle (3.6,.78);
        \draw[cylinder] (8.4,-.78) rectangle (9.6,.78);
        \draw[component] (6,0) ellipse[x radius=3,y radius=2.05];
        \draw[omega boundary] (6,0) ellipse[x radius=4.5,y radius=2.80];

        \draw[axis] (-.67,0)--(12.62,0) node[right] {$\alpha$};
        \draw[axis] (0,-2.91)--(0,2.91) node[above] {$u$};
        \foreach \t in {2.4,3.6,8.4,9.6,12}
            \draw[black!72,line width=.55pt] (\t,-.10)--(\t,.10);
        \foreach \t in {3,9} \node[critical] at (\t,0) {};
        \node at (3.33,.39) {$\alpha_1$};
        \node at (8.67,.39) {$\alpha_2$};
        \node[font=\normalsize] at (6,2.43) {$\Omega$};
        \node[font=\normalsize] at (7.52,1.18) {$\mathcal C$};
        \draw[black!70,line width=.42pt] (7.42,1.39)--(7.23,1.84);

        \foreach \t/\lab in {0/\alpha_a,2.4/a_1,3.6/b_1,8.4/a_2,9.6/b_2,12/\alpha_b}
            \node at (\t,-3.18) {$\lab$};
        \foreach \lo/\hi in {0/2.4,2.4/3.6,3.6/8.4,8.4/9.6,9.6/12}
            \draw[interval brace] (\lo,-3.47)--(\hi,-3.47);
        \foreach \t/\lab in {1.2/J_0,3/I_1,6/J_1,9/I_2,10.8/J_2}
            \node at (\t,-3.98) {$\lab$};
        \foreach \t/\lab in {1.2/{c_0=0},6/c_1,10.8/{c_2=0}}
            \node at (\t,-4.51) {$\lab$};

        \draw[cylinder] (1.39,-5.60) rectangle (2.00,-5.22);
        \node[anchor=west] at (2.12,-5.41)
            {$\overline B_{r_0}(0)\times I_j\subset\Omega$};
        \fill[black!14] (5.99,-5.60) rectangle (6.60,-5.22);
        \foreach \h in {-5.60,-5.22}
            \draw[cut edge] (5.99,\h)--(6.6,\h);
        \node[anchor=west] at (6.72,-5.41)
            {$\overline B_\rho(0)\quad(\alpha\in J_j),\qquad 0<\rho<r_0$};

        \node at (6,-6.38)
            {$c_j=\deg\!\left(G_\alpha,\Omega_\alpha\setminus\overline B_\rho(0),0\right)
              \quad(\alpha\in J_j)$};
        \node at (6,-7.15)
            {$c_{j-1}+d(a_j)=c_j+d(b_j),\qquad d(\alpha)=\eta e(\alpha)$};
        \node[font=\normalsize] at (6,-8.28)
            {$\displaystyle 0=c_0-c_2
             =\sum_{j=1}^{2}\bigl(d(b_j)-d(a_j)\bigr)
             =\eta\sum_{j=1}^{2}\bigl(e(b_j)-e(a_j)\bigr)$};
    \end{tikzpicture}
    \caption[Oriented balance for two isolated critical points]{Oriented balance in
        Theorem~\ref{thm:block} for two isolated critical points.
        For ease of reading, the axes have been interchanged, with $\alpha$
        on the horizontal axis and $u$ on the vertical axis.
        The solid curve represents $\mathcal C$ and the dashed curve
        bounds $\Omega$. The shaded rectangles represent the cylinders
        over $I_j=[a_j,b_j]$. The light horizontal strip represents the closed
        ball $\overline B_\rho(0)$ removed from the state sections on
        $J_0,J_1,J_2$.}
	\label{fig:oriented-balance}
\end{figure}

Theorem~\ref{thm:block} adapts the degree argument of
L\'opez-G\'omez~\cite[Chapter~6]{lopezgomez:01} and
L\'opez-G\'omez and Sampedro~\cite[Section~5]{lopezgomez:sampedro:24}.
In Theorem~5.9 of the preprint version of the latter paper, the degrees on punctured
sections telescope for an orientable $C^1$ residual, proper on
bounded closed sets, with Fredholm state derivatives of index zero.
Here \textup{(H2)} supplies both degree continuation and compactness
as in Section~\ref{subsec:global-setting}. The linear approximation
\textup{(H3$'$)} is required only along the trivial branch.
The two settings overlap for sufficiently regular maps.

In \cite[Section~5]{lopezgomez:sampedro:24}, a prescribed family of
regular intervals determines which intervening trivial segments are
adjoined. Even regular points on these segments can join otherwise
separate components. Here the equation determines $\cS^\sharp$.
We adjoin precisely the critical trivial points, then choose the
intervals after $\Omega$ has selected $K_\Omega$.

For a block $I$ in \cite[Section~5]{lopezgomez:sampedro:24}, choose
$a,b$ in the adjacent regular intervals, with $a<b$. With a common
reference orientation, Proposition~\ref{prop:sc-fredholm-parity}
and \eqref{eq:closed-critical-compatibility} identify the
$\mathcal J$-parity $\mathcal P(I)$ by
\[
  2\mathcal P(I)=e(b)-e(a)=e(a)\bigl(\sigma(T,[a,b])-1\bigr).
\]
The sign $e(a)$ uses the common orientation. For the product
\eqref{eq:bf-product-balance}, the local determinants in
\eqref{eq:bf-parity} may be oriented independently.

Up to the order of the coordinates, L\'opez-G\'omez
\cite[Eq.~(20)]{lopezgomez:16} uses the same augmented set.
His equation~(19) and Theorem~5.2 give the contribution
$(e(b)-e(a))/2$ for an admissible family of closed critical sets
fixed in advance. In Theorem~\ref{thm:block}, different separating
neighborhoods can select different sets, yet the sum vanishes for
each neighborhood, even if they are not nested.

\begin{remark}[Shrinking separating neighborhoods]
	\label{rem:shrinking-separating-neighborhoods} Let $\cC$ be a compact connected component of $\cS^\sharp$
	contained in $\mathcal U\times\operatorname{int}A$. By successive applications of
	Lemma~\ref{lem:general-separation}, one can choose bounded open neighborhoods $\Omega_n$ of $\cC$ such that
	\[
	\overline{\Omega_{n+1}}\subset\Omega_n, \quad \partial\Omega_n\cap\cS^\sharp=\emptyset,
	\quad \overline{\Omega_n}\subset \{z:\operatorname{dist}(z,\cC)<1/n\}.
	\]
Start in $\mathcal U\times\operatorname{int}J$ for a compact interval
$J\subset\operatorname{int}A$ enclosing the parameter projection of
$\cC$ in its interior. Intersect this open set with the $1$-neighborhood
of $\cC$, and at each subsequent step intersect $\Omega_n$ with the
$1/(n+1)$-neighborhood. Then $\bigcap_n\overline\Omega_n=\cC$ and
	\[
	K_{\Omega_{n+1}}\subset K_{\Omega_n}, \quad
	\bigcap_{n=1}^{\infty}K_{\Omega_n}=K_{\cC},
	\quad K_{\cC}:=\{\alpha\in\Sigma:(0,\alpha)\in\cC\}.
	\]
Theorem~\ref{thm:block} applies to every $K_{\Omega_n}$. The selected
blocks may vary with $n$, and nonisolated points of $K_{\cC}$ may
have no individual local indices. Thus the nested intersection alone
does not give a sum of such indices over $K_{\cC}$.

For example, let $X=\mathcal U=A=\mathbb R$ and put
\[
\Sigma=\{0\}\cup\{1/n:n=1,2,\ldots\},\qquad
G(u,\alpha)=\operatorname{dist}(\alpha,\Sigma)^2u+u^3.
\]
Then $D_1G(0,\alpha)=\operatorname{dist}(\alpha,\Sigma)^2$, so $\Sigma$ is precisely
the critical set. Since $G(u,\alpha)=0$ only for $u=0$, we have
$\cS=\varnothing$ and $\cS^\sharp=\{0\}\times\Sigma$.
The singleton $\cC=\{(0,0)\}$ is a connected component of $\cS^\sharp$.
Every separating neighborhood $\Omega$ of $\cC$ contains $(0,1/n)$ for all large $n$.
In fact, the block $K_{\Omega,j}$ containing $0$ also contains $1/n$ for all large $n$,
since the endpoints of $[a_j,b_j]$ are regular. Thus $K_{\cC}=\{0\}\subsetneq K_\Omega$.

	However, if $K_{\cC}$ is relatively open in $\Sigma$, then $K_{\Omega_n}=K_{\cC}$ for all sufficiently large $n$. Indeed, the set
	$E:=\{0\}\times\left((\Sigma\cap J)\setminus K_{\cC}\right)$ is compact and disjoint from $\cC$, so sufficiently small neighborhoods
	in the chosen family exclude $E$. In this case, the neighborhood balance becomes a balance directly for the critical part of $\cC$.
\end{remark}

\subsection{Consequences of the balance principle}
\label{subsec:global-consequences}

\begin{corollary}[Compensation of a negative parity]
	\label{cor:negative-parity-compensation} Under the assumptions of Theorem~\ref{thm:block}, let
	$\{[a_j,b_j]\}_{j=1}^m$ be a finite interval decomposition of $K_\Omega$.
	If $\sigma(T,[a_k,b_k])=-1$ for some $k$, then
	\begin{equation}
		\label{eq:negative-parity-compensation}
		\prod_{\substack{1\leq j\leq m\\ j\neq k}}
		\sigma(T,[a_j,b_j])=-1.
	\end{equation}
	Thus an odd number of the remaining intervals have parity $-1$.
	In particular, at least one other interval has negative parity.
\end{corollary}

\begin{proof}
	By \eqref{eq:blockbalance} and \eqref{eq:closed-critical-compatibility},
	\begin{equation}
		\label{eq:negative-parity-signed-balance}
		\sum_{j=1}^m e(a_j)\left(\sigma(T,[a_j,b_j])-1\right)=0.
	\end{equation}
	For every $j$, since $e(a_j)\in\{-1,1\}$ and $\sigma(T,[a_j,b_j])\in\{-1,1\}$, the summand
	$e(a_j)\left(\sigma(T,[a_j,b_j])-1\right)$ is either $0$, $2$, or $-2$. More precisely, if $\sigma(T,[a_j,b_j])=1$, then $e(a_j)\left(\sigma(T,[a_j,b_j])-1\right)=0$.
	If $\sigma(T,[a_j,b_j])=-1$, then
	\[
	e(a_j)\left(\sigma(T,[a_j,b_j])-1\right)=-2e(a_j)\in\{-2,2\}.
	\]
	Thus the nonzero summands in \eqref{eq:negative-parity-signed-balance} correspond exactly to the intervals with parity $-1$.
	Let
	\begin{align*}
		N_+&:=\#\left\{
		j\in\{1,\ldots,m\}:
		e(a_j)\left(\sigma(T,[a_j,b_j])-1\right)=2
		\right\},\\
		N_-&:=\#\left\{
		j\in\{1,\ldots,m\}:
		e(a_j)\left(\sigma(T,[a_j,b_j])-1\right)=-2
		\right\}.
	\end{align*}
	Then \eqref{eq:negative-parity-signed-balance} gives $2N_+-2N_-=0$, and hence $N_+=N_-$. Therefore, the number of indices $j$ for which
	$\sigma(T,[a_j,b_j])=-1$ is $N_++N_-=2N_+$ and is thus even. Consequently, $\prod_{j=1}^m\sigma(T,[a_j,b_j])=(-1)^{N_++N_-}=1$,
	which also yields \eqref{eq:blockproduct}. Finally, the prescribed interval $[a_k,b_k]$ has parity $-1$.
	After removing this interval, the number of the remaining intervals with negative parity is therefore odd. Hence
	\[
	\prod_{\substack{1\leq j\leq m\\ j\neq k}}\sigma(T,[a_j,b_j])=(-1)^{N_++N_--1}=-1,
	\]
	which proves \eqref{eq:negative-parity-compensation}.
\end{proof}

As the example in Remark~\ref{rem:shrinking-separating-neighborhoods} shows, a block
$K_{\Omega,j}$ can meet the parameter set of $\cC$ without being contained
in it. Its parity is defined even for a perfect critical set.
The signed balance \eqref{eq:blockbalance} implies \eqref{eq:blockproduct},
but the product alone cannot distinguish the two directions of a sign change.

\begin{remark}[Refining the parameter intervals]
\label{rem:closed-critical-refinement}
At a regular $c\in(a_j,b_j)$ remove a small open gap
$(c-\delta,c+\delta)$ with regular closure and discard pieces
containing no critical parameters. Regular intervals contribute zero
to the sum and one to the product. The two identities are therefore
preserved by telescoping and multiplicativity of parity.
\end{remark}

\begin{corollary}[A compact global component meets another bifurcation point]
	\label{cor:closed-critical-compact-obstruction} Let $[a_0,b_0]\subset\operatorname{int}A$
	satisfy $a_0<\alpha_0<b_0$, $[a_0,b_0]\cap\Sigma=\{\alpha_0\}$ and $\sigma(T,[a_0,b_0])=-1$.
	Then $\alpha_0\in\cB$.
	If the connected component $\cC$ of $\cS$ containing $(0,\alpha_0)$ is compact and contained in
	$\mathcal U\times\operatorname{int}A$, then it contains $(0,\alpha_1)$ for some $\alpha_1\in\cB\setminus\{\alpha_0\}$.
	No local finiteness assumption on $\Sigma$ is required.
\end{corollary}

\begin{proof}
	First suppose that $\alpha_0\notin\cB$. There are $r>0$
	and regular parameters $a<\alpha_0<b$ in $[a_0,b_0]$ such that
	$\overline B_r(0)\subset\mathcal U$ and the only zeros in
	$\overline B_r(0)\times[a,b]$ lie on the trivial branch.
	Degree continuation gives $d(a)=d(b)$, whereas
	\eqref{eq:closed-critical-degree-parity} gives
	$d(b)=-d(a)$, since the omitted parameter intervals are regular.
	This contradicts $d(a)\in\{-1,1\}$ and proves $\alpha_0\in\cB$.

	Suppose that $(0,\alpha_0)$ is the only critical trivial point in $\cC$. Choose a compact interval $J\subset\operatorname{int}A$
	whose interior contains the parameter projection of $\cC$. Since $\alpha_0$ is isolated in $\Sigma$, the set
	$E:=\{0\}\times\left((\Sigma\cap J)\setminus\{\alpha_0\}\right)$ is compact and disjoint from $\cC$. Choose an open neighborhood $V$ of $\cC$
	with closure in $\mathcal U\times\operatorname{int}J$ and disjoint from $E$.
	Lemma~\ref{lem:general-separation}, applied with $\mathcal Z=\cS$, gives a separating neighborhood
	$\Omega$ with $\overline\Omega\subset V$ and
	$\partial\Omega\cap\cS=\varnothing$. Its boundary also misses
	$\{0\}\times\Sigma$: all critical trivial points in its parameter
	range other than $(0,\alpha_0)$ belong to $E$, and
	$(0,\alpha_0)\in\cC\subset\Omega$. Thus
	$\partial\Omega\cap\cS^\sharp=\varnothing$,
	so $K_\Omega=\{\alpha_0\}$. Choose an isolating interval $[a,b]\subset O_\Omega\cap[a_0,b_0]$
	around $\alpha_0$. The omitted intervals are regular, so $\sigma(T,[a,b])=\sigma(T,[a_0,b_0])=-1$.
	Applying \eqref{eq:blockproduct} to the one-interval decomposition of $K_\Omega$ gives $\sigma(T,[a,b])=1$, a contradiction.
\end{proof}

When $\Sigma$ is discrete, the balance becomes a sum of index jumps at
individual bifurcation parameters. For the degree-theoretic background
to this formulation, see \cite{ize:76,Nussbaum1975}.

\begin{corollary}[Discrete Ize-type balance]
	\label{cor:closed-critical-discrete}
	Assume that $\Sigma$ is discrete in $A$. Let $\cC$ be a compact connected component of $\cS$
	contained in $\mathcal U\times\operatorname{int}A$. Then
	\[
	\mathcal B_{\cC}:=\cC\cap(\{0\}\times\Sigma)=\{(0,\alpha_1),\ldots,(0,\alpha_N)\}, \quad \alpha_1<\cdots<\alpha_N,
	\]
	is finite, with $N=0$ allowed. For disjoint isolating intervals $[a_i,b_i]$ around these parameters, with regular endpoints,
	\begin{align}
		\sum_{i=1}^N\bigl(e(b_i)-e(a_i)\bigr)&=0,\label{eq:closed-critical-discrete-balance}\\
		\prod_{i=1}^N\sigma(T,[a_i,b_i])&=1.\label{eq:closed-critical-discrete-product}
	\end{align}
	If one of these interval parities equals $-1$, an odd number of the other interval parities also equal $-1$
	\textup{(}see Figure~\ref{fig:discrete-balance}\textup{)}.
\end{corollary}

\begin{proof}
	Choose a compact interval $J\subset\operatorname{int}A$ whose interior contains the parameter projection of $\cC$.
	Relative closedness and discreteness imply that $\Sigma\cap J$ is finite. This proves finiteness of $\mathcal B_{\cC}$.
	Choose an open neighborhood $V$ of $\cC$ with closure in $\mathcal U\times\operatorname{int}J$, excluding every critical
	trivial point over $J$ that does not belong to $\cC$.
	Lemma~\ref{lem:general-separation}, with $\mathcal Z=\cS$, gives a separating $\Omega$
	with $\overline\Omega\subset V$ and $K_\Omega=\{\alpha_1,\ldots,\alpha_N\}.$
	Every selected critical trivial point is in $\cC\subset\Omega$,
	and every other such point over $J$ is excluded by the choice of $V$.
	Hence $\partial\Omega\cap\cS^\sharp=\varnothing$.
	For $N\geq1$, choose sufficiently small disjoint isolating intervals inside $O_\Omega$ and apply Theorem~\ref{thm:block} and
	Corollary~\ref{cor:negative-parity-compensation}. The endpoint signs and interval parities are unchanged when the
	endpoints move within their adjacent regular intervals. Thus the conclusions hold for any disjoint isolating intervals
	as in the statement. If $N=0$, use the empty sum and product.
\end{proof}

\begin{figure}[!htb]
    \centering
\begin{tikzpicture}[
  x=1.05cm,y=1.05cm,font=\small,inner sep=1.2pt,
  axis/.style={draw=black!65,line width=.5pt,-{Stealth[length=2mm]}},
  component/.style={draw=black,line width=1.2pt,line cap=round},
  other/.style={draw=black!45,line width=1pt,line cap=round},
  runs out/.style={other,-{Stealth[length=2mm,width=1.7mm]}},
  bif/.style={circle,fill=black,draw=white,line width=.55pt,inner sep=0pt,minimum size=5.2pt},
  nonbif/.style={circle,fill=white,draw=black,line width=.8pt,inner sep=0pt,minimum size=5pt},
  tick/.style={draw=black!75,line width=.5pt},
  ticklabel/.style={font=\scriptsize,inner sep=1pt,anchor=north},
  guide/.style={draw=black!30,line width=.35pt,dash pattern=on 1.5pt off 1.5pt}
]
  \draw[axis] (0,0)--(11.6,0) node[right] {$\alpha$};
  \draw[component] (2,0) .. controls (2.2,2.6) and (7.2,2.6) .. (7.4,0);
  \draw[component] (2,0) .. controls (2.2,-1.3) and (4.4,-1.3) .. (4.6,0);
  \draw[component] (4.6,0) .. controls (4.8,-1.1) and (7.2,-1.1) .. (7.4,0);
  \node[font=\normalsize] at (4.7,2.15) {$\mathcal C$};
  \draw[runs out] (10.2,0) .. controls (10.25,1.0) and (10.7,1.6) .. (11.2,2.1);
  \draw[runs out] (10.2,0) .. controls (10.25,-1.0) and (10.7,-1.5) .. (11.2,-1.9);
  \foreach \t in {2,4.6,7.4,10.2} \node[bif] at (\t,0) {};
  \node[nonbif] at (6.0,0) {};
  \foreach \t/\lab in {2/\alpha_1,4.6/\alpha_2,7.4/\alpha_3}
    \node[font=\scriptsize,anchor=south east] at (\t-.06,.08) {$\lab$};
  \node[font=\scriptsize,anchor=south] at (6.0,.12) {$\gamma$};
  \node[font=\scriptsize,anchor=south east] at (10.14,.08) {$\beta$};
  \foreach \t/\i in {2/1,4.6/2,7.4/3}{
    \draw[tick] (\t-.45,-.1)--(\t-.45,.1);
    \draw[tick] (\t+.45,-.1)--(\t+.45,.1);
    \node[ticklabel] at (\t-.45,-.14) {$a_\i$};
    \node[ticklabel] at (\t+.45,-.14) {$b_\i$};
    \draw[guide] (\t,-.15)--(\t,-1.75);
  }
  \foreach \t in {6.0,10.2} \draw[guide] (\t,-.15)--(\t,-1.75);
  \node[anchor=east,font=\scriptsize] at (-.05,-1.4) {$e$};
  \foreach \x/\v in {1.0/+1,3.3/-1,5.3/-1,6.7/-1,8.8/+1,11.0/-1}
    \node[font=\scriptsize] at (\x,-1.4) {$\v$};
  \foreach \t/\d/\s in {2/-2/-1,4.6/0/+1,7.4/+2/-1}{
    \node[font=\scriptsize] at (\t,-2.0) {$\Delta=\d$};
    \node[font=\scriptsize] at (\t,-2.4) {$\sigma=\s$};
  }
  \node[font=\scriptsize,align=center] at (6.0,-2.2) {$\gamma\notin\mathcal B$\\ $\sigma=+1$};
  \node[font=\scriptsize,align=center] at (10.2,-2.2) {$(0,\beta)\notin\mathcal C$\\ $\sigma=-1$};
  \node at (5.8,-3.15)
    {$\displaystyle\sum_{i=1}^{3}\bigl(e(b_i)-e(a_i)\bigr)=-2+0+2=0,
      \qquad\prod_{i=1}^{3}\sigma(T,[a_i,b_i])=(-1)(+1)(-1)=1$};
\end{tikzpicture}
    \caption[Discrete Ize-type balance]{%
    Corollary~\ref{cor:closed-critical-discrete} with $\alpha$ on the horizontal axis and $u$ on the
    vertical axis. The compact component $\mathcal C$ of $\cS$ meets the trivial branch in
    $\mathcal B_{\mathcal C}=\{(0,\alpha_1),(0,\alpha_2),(0,\alpha_3)\}$. The row $e$ gives the endpoint
    signs on the regular intervals, and $\Delta=e(b_i)-e(a_i)$. The parameter $\gamma$ is critical
    but is not a bifurcation point, and $\beta$ lies on another, unbounded component; neither enters
    the balance for $\mathcal C$. Only $\alpha_1$ and $\alpha_3$ have parity $-1$, and they compensate
    each other.}
    \label{fig:discrete-balance}
\end{figure}

\begin{remark}[The discrete case]
	\label{rem:discrete-solution-sets}
For discrete $\Sigma$, relative closedness of $\cS$ makes every
point of $\cS^\sharp\setminus\cS$ an isolated singleton component.
At interior parameters these singletons have parity $+1$ by
Corollary~\ref{cor:closed-critical-compact-obstruction}. Hence
Corollary~\ref{cor:closed-critical-discrete} extends to $\cS^\sharp$.
When $\Sigma$ contains intervals, augmentation can join components
as in Example~\ref{ex:augmentation-distinction}.
\end{remark}

Corollary~\ref{cor:closed-critical-discrete} also yields a criterion for unboundedness.
Suppose that $\Sigma$ is discrete in $A$ and let $\mathcal C$ be a connected component of $\mathcal S$.
\corr{If $\mathcal C$ contains a point over an endpoint of $A$, the boundary alternative below already holds.}
Put $\mathcal B_{\mathcal C}:=\mathcal C\cap(\{0\}\times\Sigma)$.
Suppose that either $\mathcal B_{\mathcal C}$ is infinite, or
\[
\mathcal B_{\mathcal C}
=\{(0,\alpha_1),\ldots,(0,\alpha_N)\},
\qquad \alpha_1<\cdots<\alpha_N,
\]
and, for disjoint isolating intervals
$[a_j,b_j]\subset\operatorname{int}A$ with regular endpoints,
\begin{equation}
	\label{eq:discrete-nonzero-balance}
	\sum_{j=1}^N\bigl(e(b_j)-e(a_j)\bigr)
	=\sum_{j=1}^N e(a_j)
	\bigl(\sigma(T,[a_j,b_j])-1\bigr)\neq0,
\end{equation}
where the same transported sign function $e$ is used for all intervals.
Then $\mathcal C$ is unbounded in $X\times\mathbb R$, or
\[
\overline{\mathcal C}^{\,X\times\mathbb R}
\cap\partial_{X\times\mathbb R}(\mathcal U\times A)
\neq\emptyset.
\]
In particular, if $\mathcal U=X$ and $A=\mathbb R$, either
hypothesis implies that $\mathcal C$ is unbounded.

To see this, suppose that $\mathcal C$ is bounded and that its ambient
closure avoids the boundary of the domain. Put
$B=\operatorname{pr}_X\mathcal C$ and
$Q=\operatorname{pr}_{\mathbb R}\mathcal C$.
The convex hull $J_0=\operatorname{conv}Q$ is a bounded interval
contained in $A$. Every point of $\mathcal C$ is a fixed point, so $\chi(B)\leq\chi(F(B\times J_0)) \leq k_{J_0}\chi(B)$.
Thus $\chi(B)=0$, and the ambient closure of $\mathcal C$ is
compact. Since this closure does not meet the boundary of the domain, it lies
inside $\mathcal U\times\operatorname{int}A$, and
relative closedness of the component then implies that
$\mathcal C$ itself is compact.
Corollary~\ref{cor:closed-critical-discrete} now makes
$\mathcal B_{\mathcal C}$ finite and forces the sum in
\eqref{eq:discrete-nonzero-balance} to vanish, contradicting
either hypothesis.

Theorem~\ref{thm:block} requires no prescribed decomposition of $\Sigma$.
We now express the balance in terms of its individual connected components.
The closed sets in the decomposition of L\'opez-G\'omez~\cite[Definition~5.1]{lopezgomez:16}
may be disconnected. Here we take $(K_i)_{i\in\mathfrak K}$ to be the
connected components of $\Sigma$ and put
\[
  \cT_i:=\{0\}\times K_i,\qquad
  I(\cC):=\{i\in\mathfrak K:\cC\cap\cT_i\ne\emptyset\}.
\]

\begin{corollary}[Balance for compact critical components]
    \label{thm:sum-J-parity-compact}
    Suppose that the family $(K_i)_{i\in\mathfrak K}$ is locally finite in $A$.
    Let $\cC$ be a compact connected component of $\cS^\sharp$ contained in
    $\mathcal U\times\operatorname{int}A$.
    Then $I(\cC)$ is finite and each $K_i$ with $i\in I(\cC)$ is compact.
    For these indices choose pairwise disjoint intervals $[a_i,b_i]\subset A$
    with regular endpoints such that $\Sigma\cap[a_i,b_i]=K_i$.
    With $e$ as in \eqref{eq:closed-critical-transport}, we have
    \begin{align}
		\sum_{i\in I(\cC)}\bigl(e(b_i)-e(a_i)\bigr)&=0,
		\label{eq:closed-critical-component-balance}\\
		\prod_{i\in I(\cC)}\sigma(T,[a_i,b_i])&=1.
		\label{eq:closed-critical-component-product}
	\end{align}
	If one interval has parity $-1$, an odd number of the remaining intervals also have parity $-1$. The empty-family conventions apply.
\end{corollary}

\begin{proof}
	Choose a compact interval $J\subset\operatorname{int}A$ whose interior contains the parameter projection of $\cC$.
	Only finitely many $K_i$ meet $J$ by local finiteness, so $I(\cC)$ is finite.
    If $I(\cC)$ is empty, the assertions follow from the empty-family conventions.
    For $i\in I(\cC)$, the connected set $\cT_i\subset\cS^\sharp$ meets
    $\cC$ and hence lies in $\cC$. Thus $K_i\subset\operatorname{int}J$.
    Since $K_i$ is relatively closed in $A$, it is compact.

    The set
    \[
      E:=\{0\}\times\left((\Sigma\cap J)\setminus\bigcup_{i\in I(\cC)}K_i\right)
    \]
    is disjoint from $\cC$ and compact, being a finite union of sets
    $\{0\}\times(K_i\cap J)$ with $i\notin I(\cC)$.
    Apply Lemma~\ref{lem:general-separation} to $\cS^\sharp$ with
    $V=(\mathcal U\times\operatorname{int}J)\setminus E$.
    The resulting neighborhood $\Omega$ contains all $\cT_i$ with
    $i\in I(\cC)$ and its closure misses $E$. Hence
    \begin{equation}
        \label{eq:prescribed-global-selected} K_\Omega=\bigcup_{i\in I(\cC)}K_i.
    \end{equation}
    The selected $K_i$ are finitely many disjoint compact intervals,
    possibly singletons, in the open set $O_\Omega$. By
    \eqref{eq:closed-critical-selected-set} and \eqref{eq:prescribed-global-selected},
    each can therefore be enclosed in a separate interval in $O_\Omega$
    with regular endpoints. These intervals form a finite interval
    decomposition of $K_\Omega$, so Theorem~\ref{thm:block} gives both identities.
    For any other choice of isolating intervals as in the statement, the
    corresponding left endpoints lie in the same component of $A\setminus\Sigma$,
    as do the right endpoints. Thus the endpoint signs and the parities
    are unchanged by \eqref{eq:closed-critical-compatibility}.
    The last assertion follows from the product identity.
\end{proof}

If $\Sigma=\bigcup_iK_i$ is a locally finite union of pairwise disjoint,
ordered, relatively closed blocks, only finitely many blocks meet $K_\Omega$. By
Remark~\ref{rem:closed-critical-refinement}, splitting at regular
parameters between these blocks preserves both balances and places
each $K_{\Omega,j}$ in one block. A disconnected block may have
internal regular gaps and may be selected only in part. In this case
$\cT_i\cap\cC\ne\emptyset$ need not imply $\cT_i\subset\cC$,
so whole-block contributions require the additional identification
in \eqref{eq:prescribed-global-selected}.

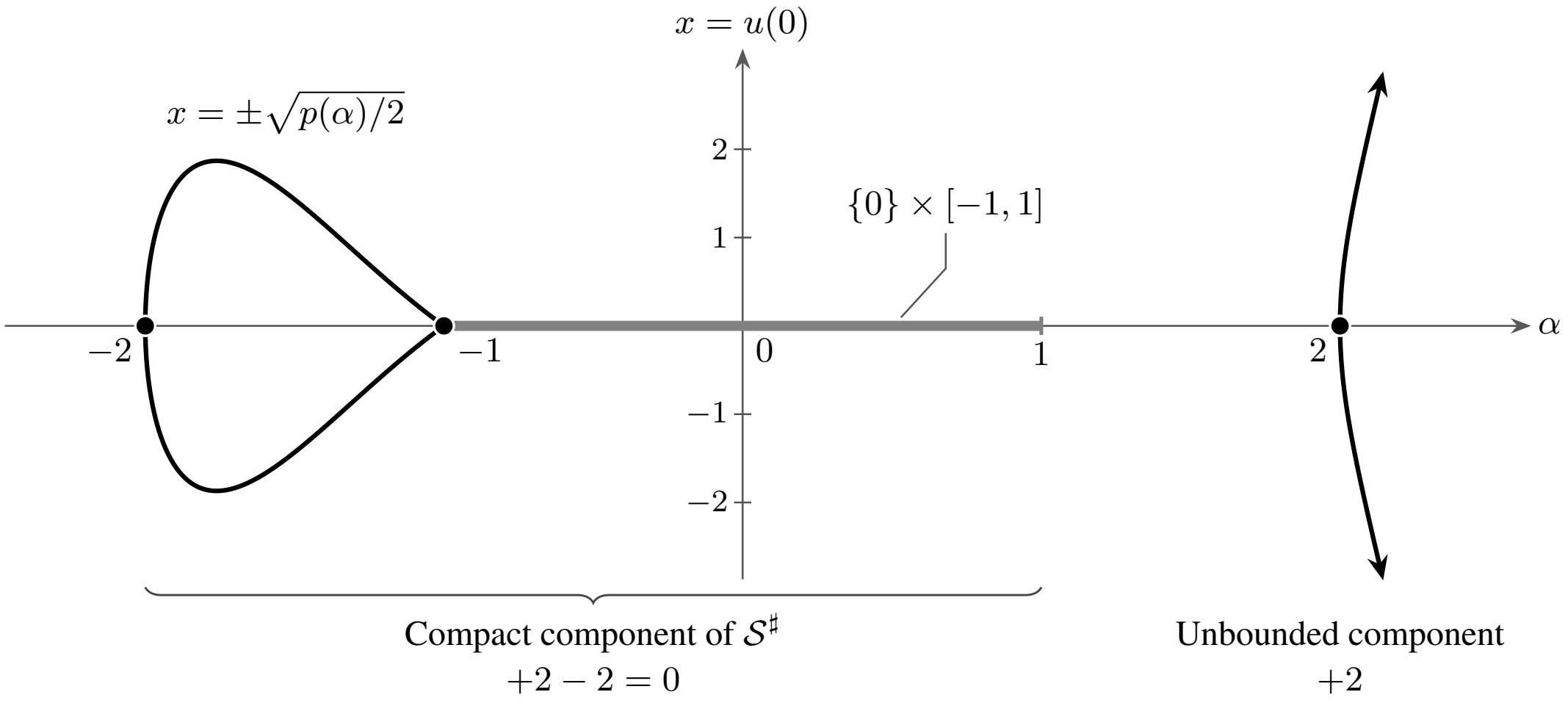
\begin{figure}[!htb]
    \centering
\begin{tikzpicture}[
  x=2.69cm,y=.795cm,font=\small,inner sep=1.5pt,
  axis/.style={draw=black!65,line width=.5pt,-{Stealth[length=1.85mm]}},
  curve/.style={draw=black,line width=1.18pt,line cap=round,line join=round},
  bif/.style={circle,fill=black,draw=white,line width=.65pt,
              inner sep=0pt,minimum size=5.1pt},
  tick/.style={draw=black!70,line width=.45pt},
  rule/.style={draw=black!67,line width=.48pt},
  abscissa/.style={font=\small,inner sep=1.1pt,fill=white},
  span/.style={draw=black!72,decorate,decoration={brace,amplitude=4pt,mirror},
               line width=.55pt}
]
  \draw[axis] (-2.47,0)--(2.64,0) node[right] {$\alpha$};
  \draw[axis] (0,-2.87)--(0,3.14) node[above] {$x=u(0)$};
  \foreach \h in {-2,-1,1,2}{
    \draw[tick] (-.029,\h)--(.029,\h);
    \node[font=\footnotesize,left=2pt] at (0,\h) {$\h$};
  }
  \draw[black!49,line width=2.6pt,line cap=butt] (-1,0)--(1,0);
  \draw[black!50,line width=.95pt] (1,-.104)--(1,.104);
  \node[abscissa,below=3pt] at (1,0) {$1$};
  \node[abscissa,below right=2pt] at (0,0) {$0$};
  \draw[curve] plot[variable=\s,domain=-1:1,samples=161]
    ({-2+\s*\s},{\s*((2-\s*\s)^2-1)*sqrt((2-\s*\s)*(4-\s*\s)/2)});
  \draw[curve,{Stealth[length=2.2mm,width=1.85mm]}-{Stealth[length=2.2mm,width=1.85mm]}]
    plot[variable=\s,domain=-.38:.38,samples=101]
    ({2+\s*\s},{\s*((2+\s*\s)^2-1)*sqrt((2+\s*\s)*(4+\s*\s)/2)});
  \foreach \a in {-2,-1,2}{\node[bif] at (\a,0) {};}
  \node[abscissa,below left=2pt] at (-2,0) {$-2$};
  \node[abscissa,below right=2pt] at (-1,0) {$-1$};
  \node[abscissa,below left=2pt] at (2,0) {$2$};
  \node[anchor=south] at (-1.53,2.1) {$x=\pm\sqrt{p(\alpha)/2}$};
  \node at (.68,1.36) {$\{0\}\times[-1,1]$};
  \draw[rule] (.68,1.05)--(.68,.65)--(.53,.095);
  \draw[span] (-2,-2.96)--(1,-2.96);
  \node[below=5pt] at (-.5,-2.96) {Compact component of $\mathcal S^\sharp$};
  \node[below=19pt] at (-.5,-2.96) {$+2-2=0$};
  \node[below=5pt] at (2,-2.96) {Unbounded component\vphantom{$\mathcal S^\sharp$}};
  \node[below=19pt] at (2,-2.96) {$+2$};
\end{tikzpicture}%
    \caption[Critical interval and unbounded component]{%
    Example~\ref{ex:fredholm-balance} in the coordinates $\alpha$ and $x=u(0)$.
    The black curves represent $\cS$, with dots at the bifurcation points.
    Adjoining the gray segment to $\cS$ gives $\cS^\sharp$. Only its left endpoint is a
    bifurcation point. The degree jumps cancel on the compact component,
    while the jump at $\alpha=2$ remains unbalanced.}
    \label{fig:critical-interval}
\end{figure}

\begin{example}[A nonsmooth set contraction with a critical interval]
\label{ex:fredholm-balance}
Let $\mathcal U=X=C([0,1],\R)$ with the supremum norm and let $A=\R$.
For $r_+:=\max\{r,0\}$, put
\[
 p(\alpha)=\alpha(\alpha^2-4)(\alpha^2-1)_+^2,\qquad
 F(u,\alpha)(t)=\frac{t}{2}u(t)
 +\left(1-p(\alpha)+\tfrac12\|u\|_\infty^2\right)u(0).
\]
Let $(Mu)(t)=tu(t)/2$, $\one(t)=1$ and $Qu=u(0)\one$.
Conditions \textup{(H0)} and \textup{(H1)} are immediate.
Since $\|M\|=1/2$ and $F(u,\alpha)-Mu$ maps bounded cylinders into bounded
sets of constant functions, \textup{(H2)} holds with $k_J=1/2$.
Each $F(\cdot,\alpha)$ is noncompact, as is seen by taking functions of norm one
with pairwise disjoint supports in $[1/2,1]$.

The family $S(\alpha)=M+(1-p(\alpha))Q$ is norm-continuous and satisfies
\[
 \|F(u,\alpha)-S(\alpha)u\|_\infty
 =\tfrac12\|u\|_\infty^2|u(0)|\leq\tfrac12\|u\|_\infty^3,
\]
so \textup{(H3$'$)} holds uniformly in $\alpha$.
For $c>0$, $h(t)=t$ and $|s|<c$ we have
$\|c\one+sh\|_\infty=c+s_+$. Hence the left and right derivatives of
$s\mapsto F(c\one+sh,\alpha)(0)$ at $s=0$ are $0$ and $c^2$, respectively.
By oddness in $u$, differentiability fails at every nonzero constant function.
Thus \textup{(H3)} fails, and the balance theorems
of L\'opez-G\'omez~\cite[Theorem~5.2]{lopezgomez:16} and
L\'opez-G\'omez and Sampedro~\cite[Section~5]{lopezgomez:sampedro:24}
do not apply directly to $G(u,\alpha)=u-F(u,\alpha)$.

Put $w(t)=(1-t/2)^{-1}$ and $E=\{v\in X:v(0)=0\}$. In the splittings
$X=\R w\oplus E$ and $X=\R\one\oplus E$ of the domain and codomain, respectively,
\[
 T(\alpha)(xw+v)=p(\alpha)x\one+(I_X-M)v,\qquad x\in\R,\quad v\in E.
\]
Since $I_X-M$ maps $E$ isomorphically onto itself, the Schur reduction of
Section~\ref{sec:bifurcation-function-parity} gives $\beta(\alpha)=p(\alpha)$
on all of $\R$. In particular,
$\Sigma=\{-2\}\cup[-1,1]\cup\{2\}$.
Since $QM=0$, we have
\[
 T(\alpha)=\bigl(I_X-(1-p(\alpha))Q\bigr)(I_X-M).
\]
At regular parameters the first factor has degree $\sgn p(\alpha)$ by
reduction to the constants, and the second has degree one since $\|M\|<1$.
Thus $d(\alpha)=\sgn p(\alpha)$ by \ref{d:classical}, \ref{d:composition}
and Theorem~\ref{thm:sc-linearization}. Taking $\varepsilon_\ast=d(\alpha_\ast)$ gives $e=d$.
Let $[a_i,b_i]$ be disjoint intervals with regular endpoints isolating the components $K_i$ of $\Sigma$.
Then $\sigma(T,[a_i,b_i])=\sgn(\beta(a_i)\beta(b_i))$, so
\[
\begin{array}{c|c|c|c}
 K_i & (d(a_i),d(b_i)) & d(b_i)-d(a_i) & \sigma(T,[a_i,b_i])\\ \hline
 \{-2\} & (-1,+1) & +2 & -1\\
 {[-1,1]} & (+1,-1) & -2 & -1\\
 \{2\}  & (-1,+1) & +2 & -1
\end{array}
\]

If all components of $\cS^\sharp$ meeting $\{0\}\times\Sigma$ were bounded,
they would be compact by \textup{(H2)}. Summing the balances in
Corollary~\ref{thm:sum-J-parity-compact} over these components would give
zero, whereas $2-2+2=2$. Likewise, the product of the three parities
is $-1$, whereas \eqref{eq:closed-critical-component-product} would give $+1$.

Every nontrivial solution has $u(0)\ne0$, since otherwise $u=Mu$.
Evaluating at $t=0$ gives $p(\alpha)=\tfrac12\|u\|_\infty^2>0$.
Hence $\cS^\sharp$ has no point over $(1,2)$, so its component through
$(0,2)$ meets the trivial branch only there. The jump $+2$ forces this
component to be unbounded by Corollary~\ref{thm:sum-J-parity-compact}.

For $x=u(0)\ne0$ the equation is equivalent to $u=xw$ and $p(\alpha)=2x^2$
since $\|w\|_\infty=2$. Thus the nontrivial solutions are
\[
 u=\pm\sqrt{p(\alpha)/2}\,w,\qquad
 \alpha\in(-2,-1)\cup(2,\infty).
\]
The two arcs over $(-2,-1)$ and their endpoints form a compact component of $\cS$.
Only $-1$ is a bifurcation parameter in $[-1,1]$. In $\cS^\sharp$ the segment
$\{0\}\times[-1,1]$ attaches at $(0,-1)$ and the two jumps on the enlarged
component cancel. The unbounded component through $(0,2)$ is unchanged
(see Figure~\ref{fig:critical-interval}).
\end{example}

\subsection{A Rabinowitz-type global alternative}
\label{subsec:global-rabinowitz}

The balance principle yields a global alternative at an isolated critical
parameter of negative parity. The key step is
Corollary~\ref{cor:closed-critical-compact-obstruction}, which applies
to a compact component of $\cS$ in the interior of the domain.

\begin{figure}[!htb]
    \centering
\begin{tikzpicture}[
  x=.44cm,y=.44cm,font=\small,inner sep=1.2pt,
  case title/.style={font=\small\bfseries,inner sep=0pt,anchor=base},
  axis/.style={draw=black!65,line width=.5pt,-{Stealth[length=1.8mm]}},
  dom shade/.style={fill=black!6,draw=none},
  domain edge/.style={draw=black!75,line width=.7pt,dash pattern=on 3pt off 2pt},
  component/.style={draw=black,line width=1.15pt,line cap=round},
  runs out/.style={component,-{Stealth[length=2mm,width=1.7mm]}},
  bif/.style={circle,fill=black,draw=white,line width=.55pt,
              inner sep=0pt,minimum size=5pt},
  limit/.style={circle,fill=white,draw=black,line width=.8pt,
                inner sep=0pt,minimum size=5pt},
  tick/.style={draw=black!75,line width=.5pt},
  ticklabel/.style={font=\scriptsize,inner sep=1pt,anchor=north}
]
  \foreach \hpos/\vpos/\kind in {0/0/1,11.8/0/2,23.6/0/3,5.9/-9.6/4,17.7/-9.6/5}{
    \begin{scope}[xshift=\hpos*.44cm,yshift=\vpos*.44cm]
      \ifodd\kind\relax\ifnum\kind>1\def\boxed{1}\else\def\boxed{0}\fi\else\def\boxed{0}\fi
      \ifnum\boxed=0
        \fill[dom shade] (0,-3.3) rectangle (10,3.3);
      \else
        \fill[dom shade] (1,-2.5) rectangle (9,2.5);
        \draw[domain edge] (1,-2.5) rectangle (9,2.5);
        \node[font=\scriptsize,anchor=north west] at (1.15,2.4) {$\mathcal U\times A$};
      \fi
      \draw[axis] (0,0)--(10.4,0) node[right] {$\alpha$};
      \ifcase\kind\relax
      \or
        \node[case title] at (5,4.1) {(a) $\mathcal C$ is unbounded};
        \draw[runs out] (4,0) .. controls (4.1,1.6) and (6.3,1.7) .. (8.8,3.2);
        \draw[runs out] (4,0) .. controls (3.9,-1.4) and (2.6,-2.1) .. (.8,-3.2);
        \def\azero{4}
        \node[font=\normalsize] at (7.2,1.35) {$\mathcal C$};
      \or
        \node[case title] at (5,4.1) {(b) $\mathcal C$ meets $\{0\}\times\mathcal B$ again};
        \draw[component] (3,0) .. controls (3.1,2.6) and (6.9,2.6) .. (7,0);
        \draw[component] (3,0) .. controls (3.1,-1.9) and (6.9,-1.9) .. (7,0);
        \node[bif] at (7,0) {};
        \draw[tick] (7,-.15)--(7,.15);
        \node[ticklabel,anchor=north west] at (7.05,-.1) {$\alpha_1$};
        \def\azero{3}
        \node[font=\normalsize] at (5,2.45) {$\mathcal C$};
      \or
        \node[case title] at (5,4.1) {(c) $\overline{\mathcal C}$ meets $\partial(\mathcal U\times A)$};
        \draw[component] (4,0) .. controls (4.1,1.3) and (5.6,1.6) .. (6.6,2.5);
        \draw[component] (4,0) .. controls (4.1,-1.3) and (7.2,-1.6) .. (9,-1.1);
        \node[limit] at (6.6,2.5) {};
        \node[limit] at (9,-1.1) {};
        \def\azero{4}
        \node[font=\normalsize] at (5.0,1.9) {$\mathcal C$};
      \or
        \node[case title] at (5,4.1) {(d) alternatives (a) and (b)};
        \draw[component] (3,0) .. controls (3.1,2.6) and (6.9,2.6) .. (7,0);
        \draw[component] (3,0) .. controls (3.1,-1.9) and (6.9,-1.9) .. (7,0);
        \draw[runs out] (7,0) .. controls (7.4,-1.2) and (8.2,-2.2) .. (9.6,-3.1);
        \node[bif] at (7,0) {};
        \node[ticklabel,anchor=south west] at (7.1,.12) {$\alpha_1$};
        \def\azero{3}
        \node[font=\normalsize] at (5,2.45) {$\mathcal C$};
      \or
        \node[case title] at (5,4.1) {(e) alternatives (b) and (c)};
        \draw[component] (3,0) .. controls (3.1,1.9) and (6.4,1.9) .. (6.5,0);
        \draw[component] (3,0) .. controls (3.1,-1.5) and (6.4,-1.5) .. (6.5,0);
        \draw[component] (6.5,0) .. controls (6.9,.9) and (7.9,1.3) .. (9,1.5);
        \node[limit] at (9,1.5) {};
        \node[bif] at (6.5,0) {};
        \node[ticklabel,anchor=north west] at (6.6,-.1) {$\alpha_1$};
        \def\azero{3}
        \node[font=\normalsize] at (4.75,1.95) {$\mathcal C$};
      \fi
      \node[bif] at (\azero,0) {};
      \node[ticklabel,anchor=south east] at (\azero-.1,.12) {$\alpha_0$};
      \foreach \t/\lab in {\azero-1.3/a_0,\azero+1.3/b_0}{
        \draw[tick] ({\t},-.15)--({\t},.15);
        \node[ticklabel] at ({\t},-.2) {$\lab$};
      }
    \end{scope}
  }
\end{tikzpicture}
    \caption[The Rabinowitz-type global alternative]{%
    The three alternatives of Corollary~\ref{thm:rabinowitz-global-alternative},
    with $\alpha$ on the horizontal axis and $u$ on the vertical axis. In each panel
    $\alpha_0$ is the only critical parameter in $[a_0,b_0]$ and
    $\sigma(T,[a_0,b_0])=-1$, and $\mathcal C$ is the component of $\cS$
    through $(0,\alpha_0)$. In (a), (b) and (d) the domain $\mathcal U\times A$ is
    the whole shaded strip. In (b), $\mathcal C$ is compact and contains a second
    bifurcation point $(0,\alpha_1)$. In (c), $\mathcal C$ stays bounded and
    meets no other bifurcation point, but its closure in $X\times\mathbb R$
    reaches the dashed boundary of $\mathcal U\times A$ at the open circles,
    which do not belong to $\mathcal C$.
    The alternatives are not mutually exclusive: panels (a)--(c) show each
    of them alone, with the other two failing, while in (d) the loop through $(0,\alpha_1)$ is
    joined to an unbounded branch, and in (e) a branch from $(0,\alpha_1)$
    reaches the boundary of the domain.}
    \label{fig:rabinowitz-alternatives}
\end{figure}
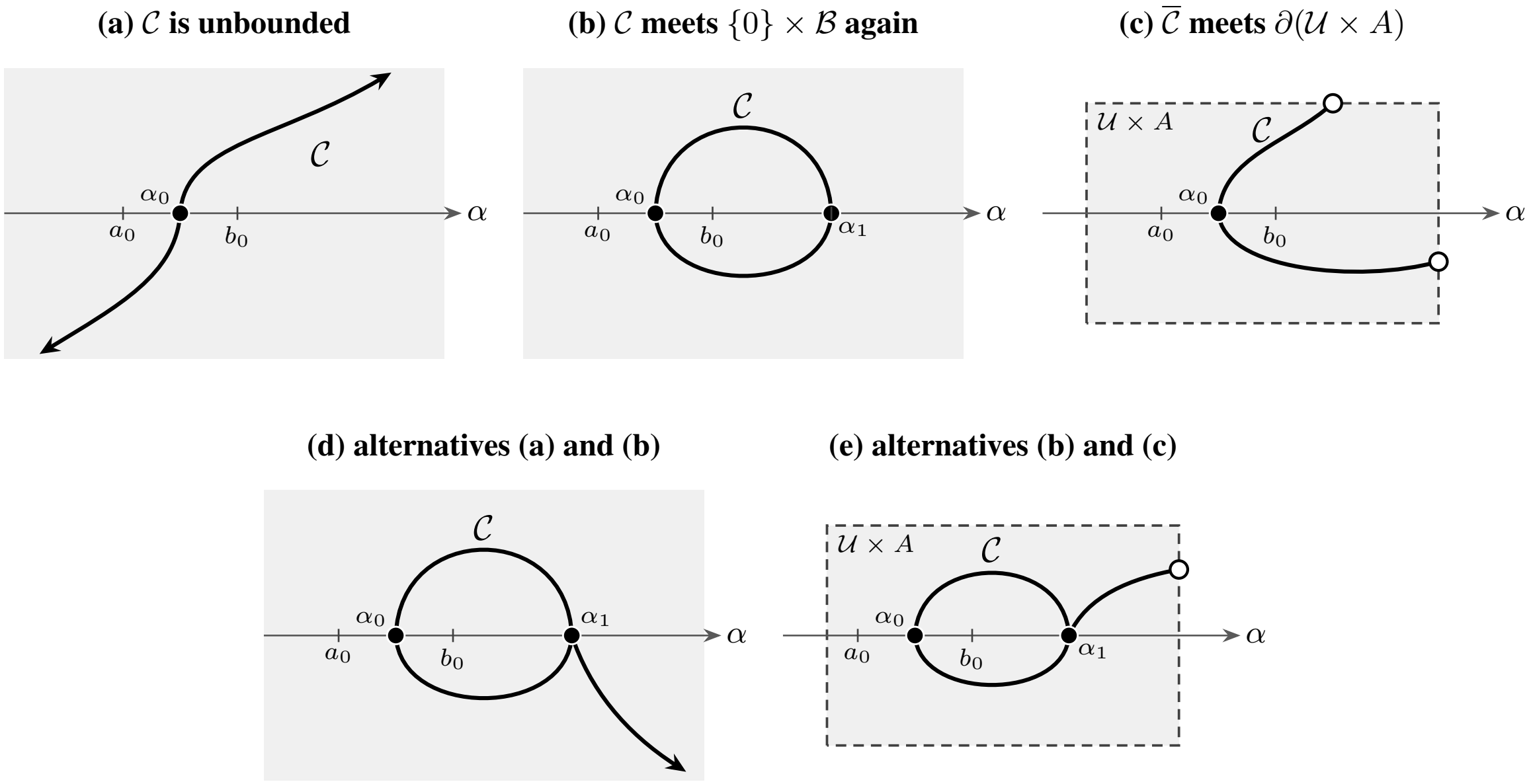

\begin{corollary}[Rabinowitz-type global alternative]
	\label{thm:rabinowitz-global-alternative} Let $F:\mathcal U\times A\to X$ satisfy {\rm(H0)--(H3)}\corr{, or {\rm(H0)--(H2)} and {\rm(H3$'$)}}.
	Suppose that $\alpha_0$ and $[a_0,b_0]$ satisfy
	\[
	[a_0,b_0]\subset\operatorname{int}A,
	\quad
	a_0<\alpha_0<b_0,
	\quad
	\Sigma\cap[a_0,b_0]=\{\alpha_0\},
	\]
	and suppose that $\sigma(T,[a_0,b_0])=-1$.
	Then $\alpha_0\in\cB$.
	Let $\cC$ be the connected component of $\cS$ containing $(0,\alpha_0)$.
	At least one of the following alternatives holds (see Figure~\ref{fig:rabinowitz-alternatives}).
	\begin{enumerate}
		\item[$(a)$] $\cC$ is unbounded in $X\times\R$;
		\item[$(b)$] \col{blue}{there exists $\alpha_1\in\cB\setminus\{\alpha_0\}$ such that $(0,\alpha_1)\in\cC$;}
		\item[$(c)$] \col{blue}{the ambient closure of $\cC$ meets the boundary of the domain:
		$\overline{\cC}^{\,X\times\R}\cap\partial_{X\times\R}(\mathcal U\times A)\neq\emptyset$.}
	\end{enumerate}
\end{corollary}

\begin{proof}
By Lemma~\ref{lem:weaker-branch-properties}, \textup{(H3)} implies
\textup{(H3$'$)}. Since $a_0$ and $b_0$ are regular,
Corollary~\ref{cor:closed-critical-compact-obstruction} gives $\alpha_0\in\cB$.

Suppose that neither \textup{(a)} nor \textup{(c)} holds.
The projections $B:=\operatorname{pr}_X\cC$ and
$J:=\operatorname{pr}_{\R}\cC$ are bounded, and $J\subset A$ is an
interval because $\cC$ is connected. Every point of $\cC$ solves
\eqref{eq:fixed}, so $B\subset F(B\times J)$. By \textup{(H2)},
\[
  \chi(B)\leq\chi\bigl(F(B\times J)\bigr)\leq k_J\chi(B),
  \qquad k_J<1.
\]
Thus $\chi(B)=0$, and the closure of $\cC$ in $X\times\R$ is a closed
subset of the compact set $\overline B^{\,X}\times\overline J^{\,\R}$.
Since \textup{(c)} fails, this closure lies in
$\mathcal U\times\operatorname{int}A$. It equals $\cC$ because $\cC$
is relatively closed in $\mathcal U\times A$.
Corollary~\ref{cor:closed-critical-compact-obstruction} now gives \textup{(b)}.
\end{proof}

By Proposition~\ref{prop:bf-parity} and Corollary~\ref{cor:bf-local-parity},
$\sigma(T,[a_0,b_0])=-1$ is equivalent to
$\beta_{\alpha_0}(a)\beta_{\alpha_0}(b)<0$ for regular $a<\alpha_0<b$
with $[a,b]\subset A_0\cap[a_0,b_0]$, where $A_0$ is the open interval of the local reduction.
The intervals $[a_0,a]$ and $[b,b_0]$ are regular and have parity one. No discreteness or local finiteness of the remaining
critical set is required. Since $\cC$ is a component of $\cS$, every return in \textup{(b)}
is a bifurcation point. The augmented set serves only to check the boundary condition for balance.

\subsection{Comparison with Stuart's global alternative}
\label{subsec:global-stuart-comparison}

Stuart's global alternative \cite[Theorem~1.6]{stuart:73} treats
$u=\alpha\Gamma(u)$ with $\Gamma(u)=Lu+H(u)$, where $L$ is bounded linear,
$H$ is continuous, $H(u)=o(\|u\|)$, and $\Gamma:X\to X$ is a $k$-set contraction
with $q_\chi(L)\leq k$. Stuart writes $G$ and $\gamma(L)$ for $\Gamma$ and
$q_\chi(L)$, respectively \cite[p.~532]{stuart:73}.
For $F(u,\alpha)=\alpha\Gamma(u)$, \textup{(H0)}, \textup{(H1)} and \textup{(H3$'$)}
follow directly. Indeed, $S(\alpha)=\alpha L$ is norm-continuous and, for every
bounded parameter interval $J$,
\[
\sup_{\alpha\in J}\frac{\|F(u,\alpha)-S(\alpha)u\|}{\|u\|}
\leq\left(\sup_{\alpha\in J}|\alpha|\right)\frac{\|H(u)\|}{\|u\|}
\longrightarrow0\qquad(u\to0).
\]

Let $A_k=\{\alpha:|\alpha|k<1\}$ and let $\mu\in A_k$ be a characteristic value.
Take an isolating interval $[a,b]\subset A_k$ about $\mu$ excluding zero.
As $\alpha$ runs from $a$ to $b$, only the eigenvalue $\alpha/\mu$ of $\alpha L$
crosses $1$. Thus $\nu(aL)$ and $\nu(bL)$ differ by the algebraic multiplicity
$m$ of $\mu^{-1}$ in $L$. Since $q_\chi(\alpha L)\leq|\alpha|k<1$,
\eqref{eq:sc-parity-spectral} gives $\sigma(T,[a,b])=(-1)^m$ for $T(\alpha)=I_X-\alpha L$.
Thus odd multiplicity gives negative parity.

For $k>0$, the bounds $|\alpha|k$ approach one at the ends of $A_k=(-1/k,1/k)$.
Stuart's assumptions therefore do not guarantee the uniform bound on the whole interval
as required by \textup{(H2)}. For $h>0$ with $hk<1$, a finite scalar net gives
\begin{equation}\label{eq:stuart-H3prime-substrip}
	\chi\bigl(F(B\times J)\bigr)\leq hk\,\chi(B),
	\qquad J\subset(-h,h).
\end{equation}
As $\Gamma$ maps bounded sets to bounded sets, \textup{(H2)} holds on $(-h,h)$.

For $k>0$, $\mathcal U=X$ and a solution component $\mathcal C\subset X\times A_k$,
Stuart's alternative \textup{(iii)} \cite[Theorem~1.6]{stuart:73} reads
\begin{equation}\label{eq:stuart-H3prime-threshold}
	\inf_{(u,\alpha)\in\mathcal C}
	\operatorname{dist}\bigl(\alpha,\{-1/k,1/k\}\bigr)=0.
\end{equation}
Thus some $(u_n,\alpha_n)\in\mathcal C$ satisfy $\alpha_n\to\alpha_\partial\in\{-1/k,1/k\}$.
Alternative \textup{(c)} of Corollary~\ref{thm:rabinowitz-global-alternative} also requires
$u_n\to u_\partial$ for some such sequence, giving
\begin{equation}\label{eq:stuart-H3prime-boundary-contact}
	(u_\partial,\alpha_\partial)\in
	\overline{\mathcal C}^{\,X\times\mathbb R}
	\cap\partial_{X\times\mathbb R}(X\times A_k).
\end{equation}
This implies \eqref{eq:stuart-H3prime-threshold} since the boundary is $X\times\{-1/k,1/k\}$.
Conversely, if $\mathcal C$ is bounded and \textup{(H2)} holds on $A_k$, then
$B=\operatorname{pr}_X\mathcal C\subset F(B\times A_k)$ gives
$\chi(B)\leq q\chi(B)$ for some $q<1$. Hence $(u_n)$ has a convergent subsequence,
proving equivalence in this case. Stuart's pointwise bounds alone do not justify this step.
For $\mathcal U\subsetneq X$, \textup{(c)} also allows contact with the state boundary.

To recover Stuart's alternative for $k>0$, suppose his component $\mathcal C^{\mathrm{St}}$ in
$X\times\mathbb R$ through $(0,\mu)$, with $m$ odd, is bounded, contains no other
characteristic trivial point and stays a positive distance from the thresholds.
Its parameter projection is connected and contains $\mu$, so we may choose
$\sup_{\mathcal C^{\mathrm{St}}}|\alpha|<h<1/k$. On $X\times(-h,h)$ all our hypotheses
hold by \eqref{eq:stuart-H3prime-substrip} and the uniform remainder above.
Here $I_X-\alpha L$ is Fredholm of index zero, so the characteristic parameters are precisely
$\Sigma$ in this strip. Stuart adjoins the corresponding trivial points \cite[p.~536]{stuart:73},
and \cite[Proposition~1.5]{stuart:73} excludes regular trivial points from the closure
of the nontrivial solutions. His augmented set thus agrees with $\cS^\sharp$ on the strip.

Negative parity gives $\mu\in\cB$. The component $\mathcal C$ of $\cS$ in the strip
through $(0,\mu)$ is connected in Stuart's augmented set, hence
$\mathcal C\subset\mathcal C^{\mathrm{St}}$. This contradicts
Corollary~\ref{thm:rabinowitz-global-alternative}, since $\mathcal C$ is bounded,
has no other critical trivial point and stays away from $X\times\{-h,h\}$.
For $k=0$ there are no finite thresholds, and we take any $h$
larger than the supremum of $|\alpha|$ on $\mathcal C^{\mathrm{St}}$.
Our global alternative also allows general families $F(u,\alpha)$, open state domains and
nondiscrete critical sets away from the initial isolated point.

	\section{Construction of a bifurcation function and its relation to parity}
	\label{sec:bifurcation-function-parity}

	A local bifurcation function represents loss of invertibility of the
	linearization by a continuous real-valued determinant. Its endpoint
	signs compute the parity of the operator path. \TBrev{We construct the determinant
	from the norm-continuous linearized path and a bounded duality pairing.
	The construction requires no differentiation with respect to the parameter.}

	We use \textup{(H0)--(H2)} and \textup{(H3$'$)} and put
	\[
	S(\alpha):=D_1F(0,\alpha),\qquad
	G(u,\alpha):=u-F(u,\alpha),\qquad
	T(\alpha):=I_X-S(\alpha)=D_1G(0,\alpha).
	\]
	The path $T$ is continuous in the operator norm. By
	Lemma~\ref{lem:joint-linearization}, each $S(\alpha)$ is a linear
	strict set contraction. Hence $T(\alpha)$ is Fredholm of index zero.
	The original assumption \textup{(H3)} implies \textup{(H3$'$)} and
	therefore also satisfies these requirements. As before, let $\Sigma:=\{\alpha\in A:T(\alpha)\text{ is not invertible}\}$.
	Fix $\alpha_0\in\Sigma\cap\operatorname{int}A$ and write
	\[
	T_0:=T(\alpha_0),\qquad
	N:=N(T_0),\qquad R:=R(T_0),\qquad
	n:=\dim N=\operatorname{codim}R.
	\]
The range $R$ is closed and $1\leq n<\infty$. Let $\iprod{\cdot,\cdot}:Y\tm X\to\R$ be a fixed bounded duality
pairing as in Section~\ref{sec:topological-tools}. Define $\mathcal V_0 :=\{y\in Y:\iprod{y,T_0x}=0\text{ for every }x\in X\}$.
To express all reduced equations through this pairing, assume that
	\begin{equation}\label{eq:bf-duality-completeness}
		\dim\mathcal V_0=n.
	\end{equation}
	Choose a basis $v_1,\ldots,v_n$ of $\mathcal V_0$ and define the
	bounded coordinate map
	\begin{equation}\label{eq:bf-duality-coordinate-map}
		\Lambda:X\to\R^n,\qquad
		\Lambda x:=
		\begin{pmatrix}
			\iprod{v_1,x}\\
			\vdots\\
			\iprod{v_n,x}
		\end{pmatrix}.
	\end{equation}
	Non-degeneracy of the pairing implies that these $n$ coordinate
	maps are linearly independent, so $\Lambda$ is surjective.
	Moreover, $R\subseteq N(\Lambda)$ and both spaces have codimension
	$n$. Consequently,
	\begin{equation}\label{eq:bf-duality-range}
		R=N(\Lambda)=\mathcal V_0^\perp.
	\end{equation}

	Choose a basis $u_1,\ldots,u_n$ of $N$. Since the pairing separates
	the points of the finite-dimensional space $N$, its restrictions
	to $N$ give every linear functional on $N$. We can therefore choose
	$r_1,\ldots,r_n\in Y$ such that
	$
	\iprod{r_i,u_j}=\delta_{ij}.
	$
	Surjectivity of $\Lambda$ also allows us to choose
	$z_1,\ldots,z_n\in X$ such that
	$
	\iprod{v_j,z_i}=\delta_{ji}.
	$
	Set
	\[
	Px:=\sum_{i=1}^n\iprod{r_i,x}u_i,
	\qquad
	Qx:=\sum_{j=1}^n\iprod{v_j,x}z_j,
	\]
	and define $X_0:=N(P)$ and $Z:=\operatorname{span}\{z_1,\ldots,z_n\}$.
	Then $P$ and $Q$ are bounded projections with ranges $N$ and $Z$,
	respectively, and $N(Q)=R$. Thus
	\begin{equation}\label{eq:bf-splittings}
		X=N\oplus X_0,\qquad X=Z\oplus R.
	\end{equation}
	In particular, $X_0=\{x\in X:\iprod{r_i,x}=0,\ i=1,\ldots,n\}$.
	Let
	\[
	U:\R^n\to N,\quad U\nu:=\sum_{i=1}^n\nu_i u_i,
	\qquad
	V:\R^n\to Z,\quad Vt:=\sum_{j=1}^n t_j z_j.
	\]
	The normalization of $v_j$ and $z_i$ gives
	\begin{equation}\label{eq:bf-duality-coordinates}
		\Lambda V=I_{\R^n},\qquad Q=V\Lambda,
		\qquad \Lambda=V^{-1}Q.
	\end{equation}
Thus $\Lambda x$ gives the coordinates of $Qx$ using only vectors in $Y$.
Condition~\eqref{eq:bf-duality-completeness} holds for $Y=X'$ with
the canonical pairing. Non-degeneracy alone does not guarantee it.
If $T_0'\in L(Y)$ satisfies $\iprod{y,T_0x}=\iprod{T_0'y,x}$,
then $\mathcal V_0=N(T_0')$, so it suffices to check $\dim N(T_0')=n$
at $\alpha_0$. No dual family is needed. Alternatively, finding $n$ vectors $v_j$ annihilating
$R$ and $z_i$ with $\iprod{v_j,z_i}=\delta_{ji}$ suffices, since
the $v_j$ are independent and $\operatorname{codim}R=n$.

	For $\alpha$ near $\alpha_0$, define $D(\alpha):=(I_X-Q)T(\alpha)|_{X_0}:X_0\to R$.
	The operator $D(\alpha_0)=T_0|_{X_0}$ is an isomorphism.
	By norm-continuity, $D(\alpha)$ remains an isomorphism on some open
	interval $A_0\subset\operatorname{int}A$ containing $\alpha_0$.
	For each $i=1,\ldots,n$, define $\omega_i(\alpha)\in X_0$ as the
	unique solution of
	\begin{equation}\label{eq:bf-omega}
		D(\alpha)\omega_i(\alpha)
		=-(I_X-Q)T(\alpha)u_i.
	\end{equation}
	Equivalently,
	\[
	\omega_i(\alpha)
	=-D(\alpha)^{-1}(I_X-Q)T(\alpha)u_i,
	\qquad \omega_i(\alpha_0)=0.
	\]
	The normalization $\omega_i(\alpha)\in X_0$ can be written as
	$\iprod{r_j,\omega_i(\alpha)}=0$, $j=1,\ldots,n$.
	\TBrev{Continuity of $T$ and of the inverse $D(\alpha)^{-1}$ in the operator norm
	implies that each $\omega_i$ is continuous on $A_0$.}

	Define the matrix $B(\alpha)$ by
	\begin{equation}\label{eq:bf-matrix}
		B_{ji}(\alpha)
		:=\iprod{v_j,T(\alpha)(u_i+\omega_i(\alpha))},
		\qquad 1\leq j,i\leq n.
	\end{equation}
	The row index refers to the target coordinate determined by $v_j$,
	and the column index to the critical direction $u_i$.

	\begin{definition}[Local bifurcation function]
		\label{def:bf-function}
		The determinant
		\begin{equation}\label{eq:bf-beta}
			\beta(\alpha):=\det B(\alpha),\qquad \alpha\in A_0,
		\end{equation}
		is called a local bifurcation function associated with $\alpha_0$
		and the chosen pairing, projections, and bases.
	\end{definition}

	For $\alpha\in A_0$, put
	\[
	\TBrev{\mathcal E_\alpha}:=T(\alpha)^{-1}(Z),\qquad
	W(\alpha)\nu:=\sum_{i=1}^n\nu_i
	(u_i+\omega_i(\alpha)).
	\]
	Here $\TBrev{\mathcal E_\alpha}$ is a preimage subspace, not the result of applying
	an inverse operator; $T(\alpha)$ may be singular.

	\begin{prop}\label{prop:bf-preimage}
		For every $\alpha\in A_0$, the map
		$W(\alpha):\R^n\to \TBrev{\mathcal E_\alpha}$ is an isomorphism.
		Moreover,
		\begin{equation}\label{eq:bf-restriction}
			T(\alpha)W(\alpha)=VB(\alpha),
		\end{equation}
		and
		\begin{equation}\label{eq:bf-critical}
			\beta(\alpha)=0\quad\Longleftrightarrow\quad\alpha\in\Sigma.
		\end{equation}
		In particular, $\beta$ is continuous and $B(\alpha_0)=0$.
	\end{prop}

\begin{proof}
Equation~\eqref{eq:bf-omega} shows that $(I_X-Q)T(\alpha)(u_i+\omega_i(\alpha))=0$.
Thus $W(\alpha)$ takes values in $\TBrev{\mathcal E_\alpha}$. Since $PW(\alpha)\nu=U\nu$, the map is injective.
Conversely, write $x=U\nu+y$, with $y\in X_0$, for $x\in \TBrev{\mathcal E_\alpha}$. Then $D(\alpha)y=-(I_X-Q)T(\alpha)U\nu$.
Uniqueness of the solution gives $y=\sum_i\nu_i\omega_i(\alpha)$, so $x=W(\alpha)\nu$.
This proves surjectivity. The inverse is the restriction of the bounded map $U^{-1}P$ to $\TBrev{\mathcal E_\alpha}$, so $W(\alpha)$ is an isomorphism
and $\dim \TBrev{\mathcal E_\alpha}=n$. By~\eqref{eq:bf-matrix}, $\Lambda T(\alpha)W(\alpha)=B(\alpha)$.
Since $T(\alpha)W(\alpha)$ takes values in $Z$ and $Q=V\Lambda$, we obtain~\eqref{eq:bf-restriction}.
If $B(\alpha)$ is singular, a nonzero vector $\nu$ in its kernel gives a nonzero vector $W(\alpha)\nu$ in $N(T(\alpha))$.
Conversely, every vector in $N(T(\alpha))$ belongs to $\TBrev{\mathcal E_\alpha}$ and hence has this representation. Therefore, $B(\alpha)$ is
invertible if and only if $T(\alpha)$ is injective. As $T(\alpha)$ is Fredholm of index zero, injectivity is equivalent
to invertibility. This proves~\eqref{eq:bf-critical}. Continuity follows from~\eqref{eq:bf-omega}, boundedness of the
pairing, and continuity of the determinant. Finally, $T_0u_i=0$ and $\omega_i(\alpha_0)=0$ imply $B(\alpha_0)=0$.
\end{proof}

\begin{figure}[!htb]
	\centering
	\begin{tikzpicture}[
	  x=1cm,y=1cm,font=\small,inner sep=1.2pt,
	  case title/.style={font=\small\bfseries,inner sep=0pt},
	  axis/.style={draw=black!60,line width=.5pt,-{Stealth[length=1.8mm]}},
	  vec/.style={draw=black,line width=1.1pt,-{Stealth[length=2.3mm,width=2mm]}},
	  corr/.style={draw=black!60,line width=1pt,-{Stealth[length=2mm]}},
	  comp/.style={draw=black!40,line width=.5pt,dash pattern=on 2pt off 1.5pt},
	  map/.style={draw=black!80,line width=.8pt,-{Stealth[length=2.4mm]}},
	  lab/.style={font=\scriptsize,inner sep=1pt}
	]
	  \node[case title] at (5.0,3.0) {(a) The correction $\omega_i(\alpha)$, from \eqref{eq:bf-omega}};
	  \begin{scope}
	    \draw[axis] (-1.2,0)--(2.4,0) node[right] {$X_0$};
	    \draw[axis] (0,-1.0)--(0,2.3) node[above] {$N$};
	    \draw[vec] (0,0)--(0,1.5);
	    \node[anchor=east] at (-.05,.8) {$u_i$};
	    \draw[corr] (0,0)--(1.3,0);
	    \node[lab,anchor=north] at (.75,-.05) {$\omega_i(\alpha)$};
	    \draw[comp] (1.3,0)--(1.3,1.5) (0,1.5)--(1.3,1.5);
	    \draw[vec] (0,0)--(1.3,1.5);
	    \node[lab,anchor=west] at (1.35,1.6) {$u_i+\omega_i(\alpha)$};
	    \node[lab] at (.6,-1.35) {domain: $X=N\oplus X_0$};
	  \end{scope}
	  \draw[map] (3.0,1.9) .. controls (3.7,2.3) and (5.2,2.3) .. (5.9,1.9);
	  \node[anchor=south] at (4.45,2.2) {$T(\alpha)$};
	  \draw[map] (6.4,-.55) .. controls (5.6,-.95) and (4.0,-.95) .. (3.2,-.55);
	  \node[lab,anchor=north,align=center] at (4.8,-.9)
	    {$\omega_i(\alpha)=-D(\alpha)^{-1}(I_X-Q)T(\alpha)u_i$};
	  \node[lab,align=center] at (4.8,.55) {$D(\alpha)=(I_X-Q)T(\alpha)|_{X_0}$\\ $X_0\to R$ invertible};
	  \begin{scope}[xshift=8.3cm]
	    \draw[axis] (-1.9,0)--(2.2,0) node[right] {$R$};
	    \draw[axis] (0,-1.0)--(0,2.3) node[above] {$Z$};
	    \draw[vec] (0,0)--(1.4,.9);
	    \node[lab,anchor=west] at (1.45,.85) {$T(\alpha)u_i$};
	    \draw[comp] (1.4,.9)--(1.4,0);
	    \node[lab,anchor=north] at (1.4,-.05) {$(I_X-Q)T(\alpha)u_i$};
	    \draw[corr] (1.4,.9)--(0,1.35);
	    \node[lab,anchor=south west] at (.55,1.2) {$T(\alpha)\omega_i(\alpha)$};
	    \draw[vec] (0,0)--(0,1.35);
	    \node[lab,anchor=east,align=right] at (-.08,1.2) {$T(\alpha)(u_i+\omega_i(\alpha))$\\ $\in Z$};
	    \node[lab] at (0,-1.35) {target: $X=Z\oplus R$};
	  \end{scope}

	  \begin{scope}[yshift=-4.6cm]
	    \node[case title] at (5.0,1.5) {(b) The matrix $B(\alpha)$, from \eqref{eq:bf-matrix}};
	    \node (Rn1) at (0,0) {$\mathbb R^n$};
	    \node (E) at (2.4,0) {$\mathcal E_\alpha$};
	    \node (Z) at (4.6,0) {$Z$};
	    \node (Rn2) at (6.8,0) {$\mathbb R^n$};
	    \draw[map] (Rn1)--(E) node[midway,above,lab] {$W(\alpha)$};
	    \draw[map] (E)--(Z) node[midway,above,lab] {$T(\alpha)$};
	    \draw[map] (Z)--(Rn2) node[midway,above,lab] {$\Lambda$};
	    \draw[map] (Rn1.south) .. controls (.6,-1.7) and (6.2,-1.7) .. (Rn2.south);
	    \node[lab,anchor=north] at (3.4,-1.35) {$B(\alpha)=\Lambda T(\alpha)W(\alpha)$,\quad $T(\alpha)W(\alpha)=VB(\alpha)$};
	    \node[lab,anchor=north] at (1.2,-.15) {$e_i\mapsto u_i+\omega_i(\alpha)$};
	    \node[lab,anchor=north] at (5.7,-.15) {$x\mapsto(\langle v_j,x\rangle)_j$};
	    \begin{scope}[xshift=8.3cm,yshift=-.95cm,x=.62cm,y=.5cm]
	      \draw[black!70,line width=.5pt] (0,0) rectangle (3,3);
	      \foreach \k in {1,2} {\draw[black!25,line width=.3pt] (\k,0)--(\k,3) (0,\k)--(3,\k);}
	      \fill[black!15] (1,1) rectangle (2,2);
	      \node[lab] at (1.5,1.5) {$B_{ji}$};
	      \node[lab,anchor=east] at (-.05,2.5) {$v_1$};
	      \node[lab,anchor=east] at (-.05,1.5) {$v_j$};
	      \node[lab,anchor=east] at (-.05,.5) {$v_n$};
	      \node[lab,anchor=south] at (.5,3.05) {$1$};
	      \node[lab,anchor=south] at (1.5,3.05) {$i$};
	      \node[lab,anchor=south] at (2.5,3.05) {$n$};
	      \node[lab,anchor=west,align=left] at (3.3,1.8)
	        {$B_{ji}(\alpha)=\langle v_j,T(\alpha)(u_i+\omega_i(\alpha))\rangle$};
	      \node[lab,anchor=west] at (3.3,.9) {$\beta(\alpha)=\det B(\alpha)$};
	    \end{scope}
	  \end{scope}
	\end{tikzpicture}
	\caption[Construction of the correctors and of the matrix]{%
	The construction for general $n$. (a) For each kernel vector $u_i$, the image $T(\alpha)u_i$ has a component
	$(I_X-Q)T(\alpha)u_i$ in $R$. The corrector $\omega_i(\alpha)\in X_0$ is the unique vector whose image cancels it,
	which is possible because $D(\alpha)\colon X_0\to R$ is invertible; then $T(\alpha)(u_i+\omega_i(\alpha))\in Z$, and
	$\omega_i(\alpha_0)=0$. (b) The vectors $u_i+\omega_i(\alpha)$ span $\mathcal E_\alpha=T(\alpha)^{-1}(Z)$
	(Proposition~\ref{prop:bf-preimage}); $B(\alpha)$ records their images in the coordinates $\Lambda$ given by
	$v_1,\ldots,v_n$. Column $i$ corresponds to the direction $u_i$ and row $j$ to the functional $v_j$, and
	$B(\alpha)$ is the Schur complement \eqref{eq:bf-duality-schur}.}
	\label{fig:bf-omega-matrix}
	\end{figure}
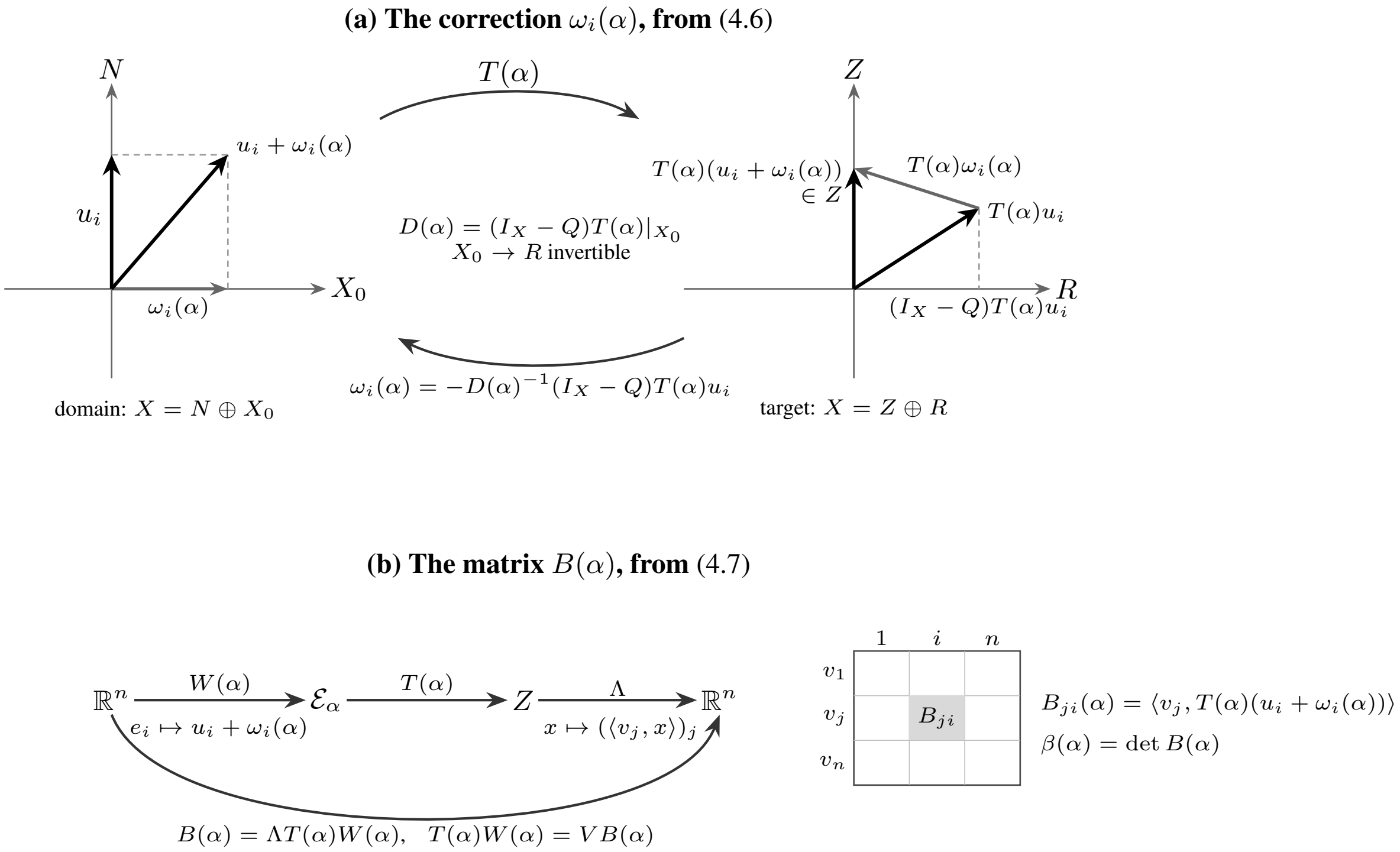

In the coordinates of \eqref{eq:bf-splittings}, the operator
$T(\alpha)$ has the block representation
\[
  \begin{pmatrix}
    \Lambda T(\alpha)U & \Lambda T(\alpha)|_{X_0}\\
    (I_X-Q)T(\alpha)U & D(\alpha)
  \end{pmatrix}.
\]
For $\alpha\in A_0$ and $u=U\nu+\omega$ with $\omega\in X_0$,
the lower row of $T(\alpha)u=0$ gives
$\omega=-D(\alpha)^{-1}(I_X-Q)T(\alpha)U\nu$.
Substitution in the upper row yields $B(\alpha)\nu=0$, where
$B(\alpha)$ is the Schur complement of $D(\alpha)$,
\begin{equation}\label{eq:bf-duality-schur}
B(\alpha)={}\Lambda T(\alpha)U
-\Lambda T(\alpha)|_{X_0}D(\alpha)^{-1}
(I_X-Q)T(\alpha)U.
\end{equation}
Its $i$th column is $\Lambda T(\alpha)(u_i+\omega_i(\alpha))$
by \eqref{eq:bf-omega}. The second term in \eqref{eq:bf-duality-schur}
thus accounts for the complementary correction; see Figure~\ref{fig:bf-omega-matrix}.

	For $n=1$, write $u_0=u_1$, $v=v_1$ and $\omega=\omega_1$.
	Since $v$ annihilates $R(T_0)$, the scalar Schur complement
	in \eqref{eq:bf-duality-schur} satisfies
	\begin{equation}\label{eq:bf-practical-scalar}
		\beta(\alpha)=\iprod{v,T(\alpha)[u_0+\omega(\alpha)]}
		\TBrev{=\iprod{v,[T(\alpha)-T_0][u_0+\omega(\alpha)]}.}
	\end{equation}
	\TBrev{If $\alpha_0$ is isolated in $\Sigma$, opposite signs of this expression
	at the endpoints of an isolating interval in $A_0$ imply bifurcation
	by Corollary~\ref{cor:bf-bifurcation} below.}
	Figure~\ref{fig:bf-construction} illustrates the construction in this case.

	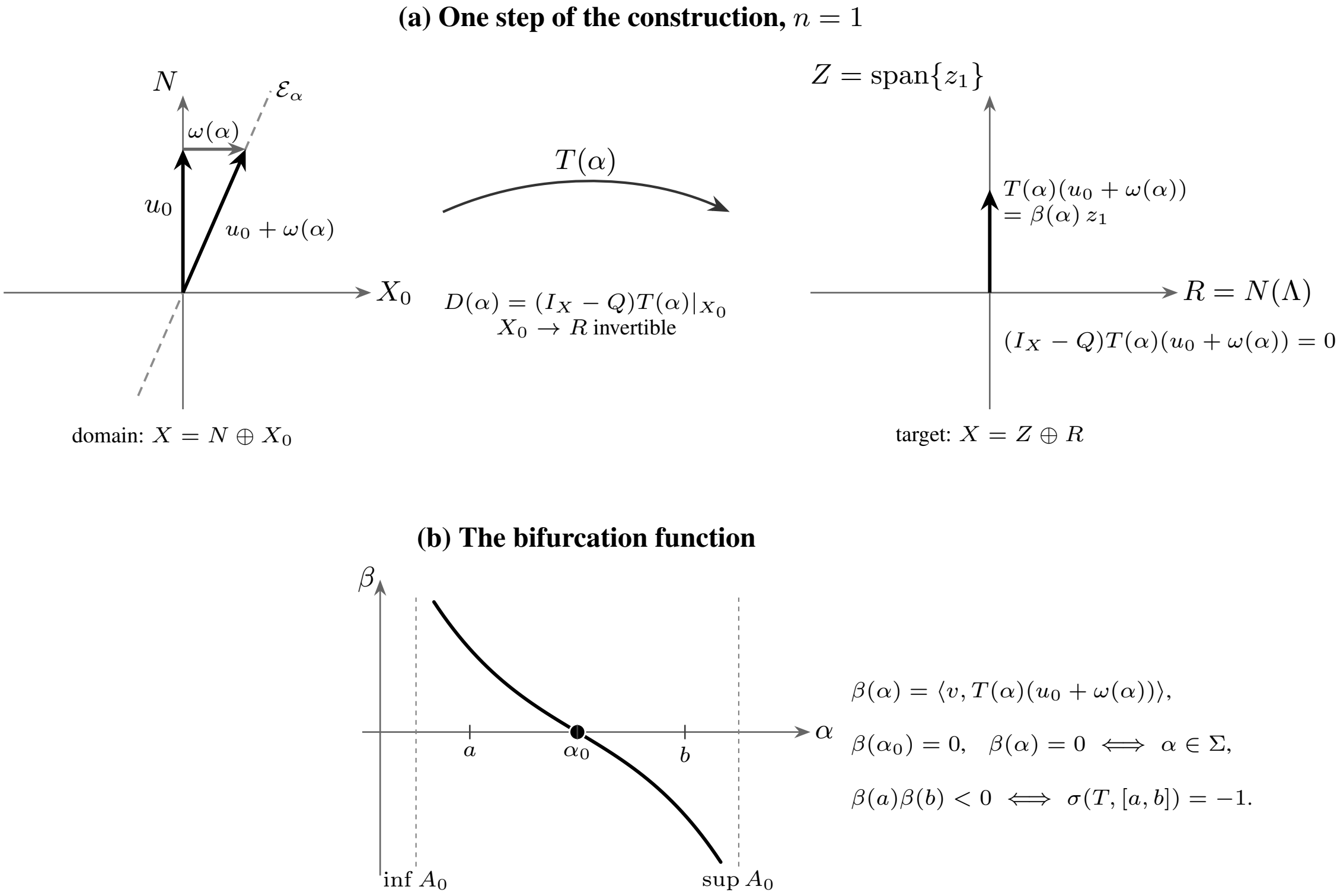
\begin{figure}[!htb]
	\centering
	\begin{tikzpicture}[
	  x=1cm,y=1cm,font=\small,inner sep=1.2pt,
	  case title/.style={font=\small\bfseries,inner sep=0pt},
	  axis/.style={draw=black!60,line width=.5pt,-{Stealth[length=1.8mm]}},
	  vec/.style={draw=black,line width=1.1pt,-{Stealth[length=2.3mm,width=2mm]}},
	  corr/.style={draw=black!60,line width=1pt,-{Stealth[length=2mm]}},
	  subsp/.style={draw=black!45,line width=.7pt,dash pattern=on 3pt off 2pt},
	  map/.style={draw=black!80,line width=.8pt,-{Stealth[length=2.4mm]}},
	  graph/.style={draw=black,line width=1.1pt,line cap=round},
	  bif/.style={circle,fill=black,draw=white,line width=.55pt,inner sep=0pt,minimum size=5pt},
	  tick/.style={draw=black!75,line width=.5pt},
	  ticklabel/.style={font=\scriptsize,inner sep=1pt,anchor=north}
	]
	  \node[case title] at (5.0,3.05) {(a) One step of the construction, $n=1$};
	  \begin{scope}
	    \node[font=\scriptsize] at (0,-1.6) {domain: $X=N\oplus X_0$};
	    \draw[axis] (-2,0)--(2.1,0) node[right] {$X_0$};
	    \draw[axis] (0,-1.3)--(0,2.2) node[above left] {$N$};
	    \draw[subsp] (-.5,-1.15)--(.98,2.25) node[right,font=\scriptsize] {$\mathcal E_\alpha$};
	    \draw[vec] (0,0)--(0,1.6);
	    \node[anchor=east] at (-.05,.95) {$u_0$};
	    \draw[corr] (0,1.6)--(.7,1.6);
	    \node[anchor=south,font=\scriptsize] at (.35,1.62) {$\omega(\alpha)$};
	    \draw[vec] (0,0)--(.7,1.6);
	    \node[anchor=west,font=\scriptsize] at (.42,.7) {$u_0+\omega(\alpha)$};
	  \end{scope}
	  \draw[map] (2.9,.9) .. controls (3.9,1.35) and (5.1,1.35) .. (6.1,.9);
	  \node[anchor=south] at (4.5,1.25) {$T(\alpha)$};
	  \node[font=\scriptsize,align=center] at (4.5,-.25)
	    {$D(\alpha)=(I_X-Q)T(\alpha)|_{X_0}$\\ $X_0\to R$ invertible};
	  \begin{scope}[xshift=9cm]
	    \node[font=\scriptsize] at (0,-1.6) {target: $X=Z\oplus R$};
	    \draw[axis] (-2,0)--(2.1,0) node[right] {$R=N(\Lambda)$};
	    \draw[axis] (0,-1.3)--(0,2.2) node[above left] {$Z=\operatorname{span}\{z_1\}$};
	    \draw[vec] (0,0)--(0,1.15);
	    \node[anchor=west,font=\scriptsize,align=left] at (.1,1.0)
	      {$T(\alpha)(u_0+\omega(\alpha))$\\ $=\beta(\alpha)\,z_1$};
	    \node[anchor=west,font=\scriptsize] at (.1,-.55) {$(I_X-Q)T(\alpha)(u_0+\omega(\alpha))=0$};
	  \end{scope}

	  \begin{scope}[yshift=-4.9cm,xshift=2.0cm]
	    \node[case title] at (2.5,2.15) {(b) The bifurcation function};
	    \draw[axis] (0,0)--(5.0,0) node[right] {$\alpha$};
	    \draw[axis] (.2,-1.6)--(.2,1.7) node[left] {$\beta$};
	    \draw[graph] plot[domain=.8:4.0,samples=60] (\x,{-.6*(\x-2.4)-.12*(\x-2.4)^3});
	    \node[bif] at (2.4,0) {};
	    \foreach \t/\lab in {1.2/a,2.4/\alpha_0,3.6/b}{
	      \draw[tick] (\t,-.08)--(\t,.08);
	      \node[ticklabel] at (\t,-.12) {$\lab$};
	    }
	    \draw[black!50,line width=.4pt,dash pattern=on 1.5pt off 1.5pt] (.6,-1.5)--(.6,1.5) (4.2,-1.5)--(4.2,1.5);
	    \node[font=\scriptsize,anchor=north] at (4.2,-1.5) {$\sup A_0$};
	    \node[font=\scriptsize,anchor=north] at (.6,-1.5) {$\inf A_0$};
	    \node[anchor=west,font=\scriptsize,align=left] at (5.4,.45)
	      {$\beta(\alpha)=\langle v,T(\alpha)(u_0+\omega(\alpha))\rangle$,};
	    \node[anchor=west,font=\scriptsize,align=left] at (5.4,-.15)
	      {$\beta(\alpha_0)=0$,\quad $\beta(\alpha)=0\iff\alpha\in\Sigma$,};
	    \node[anchor=west,font=\scriptsize,align=left] at (5.4,-.75)
	      {$\beta(a)\beta(b)<0\iff\sigma(T,[a,b])=-1$.};
	  \end{scope}
	\end{tikzpicture}
	\caption[Construction of the local bifurcation function]{%
	The construction of Section~\ref{sec:bifurcation-function-parity} for $n=1$.
	(a) The kernel direction $u_0$ of $T_0$ is corrected by $\omega(\alpha)\in X_0$, the solution of
	\eqref{eq:bf-omega}, so that $T(\alpha)$ maps $u_0+\omega(\alpha)$ into the complement $Z$ of the range
	$R=R(T_0)$. The dashed line is the preimage $\mathcal E_\alpha=T(\alpha)^{-1}(Z)$ of
	Proposition~\ref{prop:bf-preimage}; at $\alpha=\alpha_0$ it is $N$. The image is $\beta(\alpha)z_1$: its coordinate with respect to $z_1$,
	read off with $v=v_1$, is the number $\beta(\alpha)$, by \eqref{eq:bf-matrix} and \eqref{eq:bf-restriction}.
	(b) The resulting continuous function $\beta$ on $A_0$ vanishes exactly on $A_0\cap\Sigma$, and by
	Proposition~\ref{prop:bf-parity} a sign change across $\alpha_0$ means negative parity.}
	\label{fig:bf-construction}
	\end{figure}

	In a real Hilbert space $X=Y$ with the inner-product pairing, let $(u_i)$
	and $(v_i)$ be orthonormal bases of $N(T_0)$ and $N(T_0')$, respectively,
	where $T_0'$ is the Hilbert adjoint. With $r_i=u_i$ and $z_i=v_i$,
	$P$ and $Q$ are the orthogonal projections onto these kernels
	and $X_0=N(T_0)^\perp$.

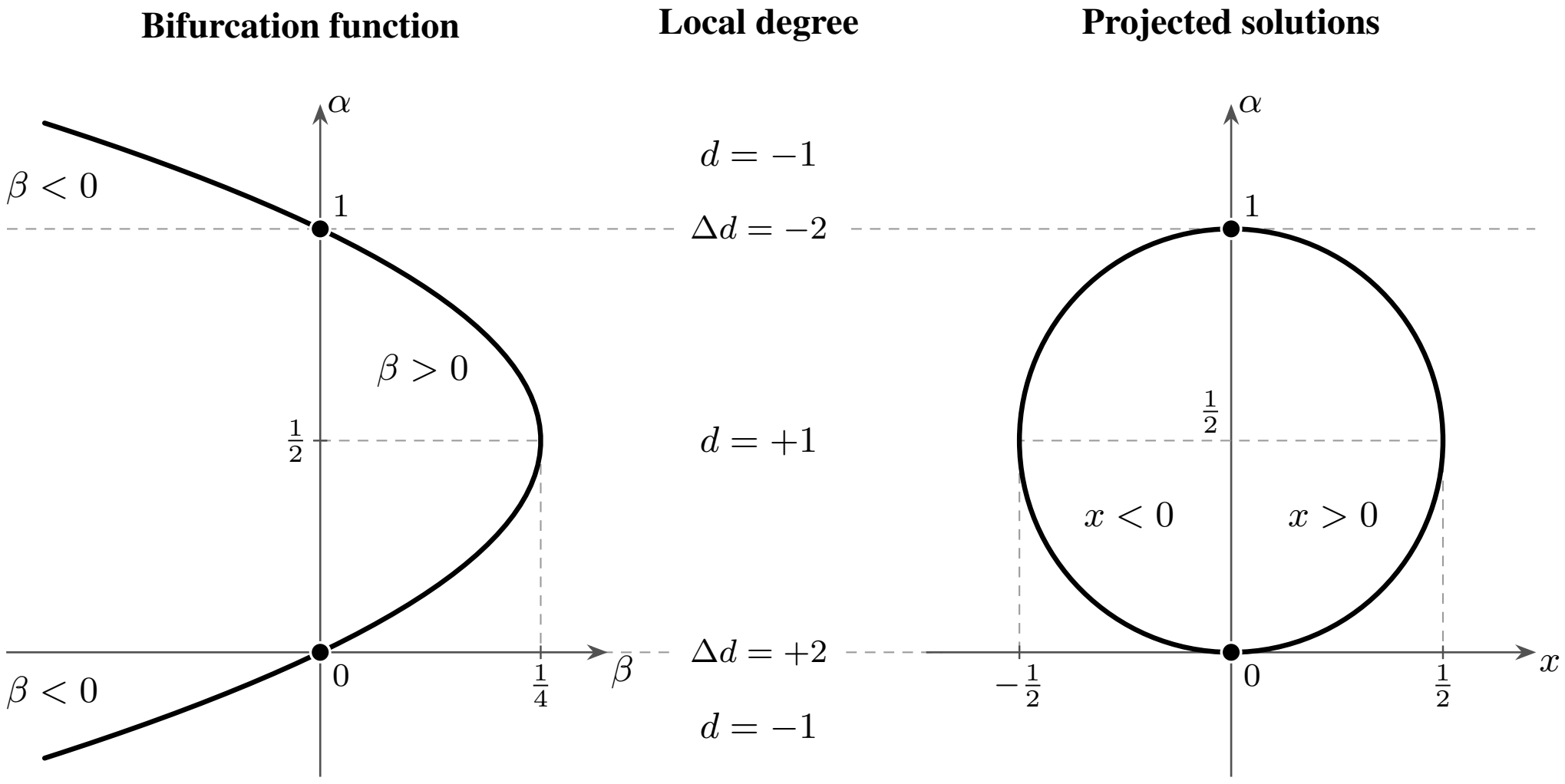
\begin{figure}[!htb]
    \centering
\begin{tikzpicture}[
  x=1cm,y=3.65cm,font=\small,inner sep=1.5pt,
  axis/.style={draw=black!68,line width=.5pt,-{Stealth[length=1.8mm]}},
  guide/.style={draw=black!39,line width=.4pt,dash pattern=on 2.6pt off 2pt},
  curve/.style={draw=black,line width=1.22pt,line cap=round},
  meet/.style={circle,fill=black,draw=white,line width=.65pt,inner sep=0pt,minimum size=4.8pt},
  tick/.style={draw=black!70,line width=.45pt},
  smalltick/.style={font=\footnotesize,fill=white,inner sep=.8pt},
  jump/.style={font=\footnotesize,inner xsep=4pt,inner ysep=1.6pt,fill=white},
  heading/.style={font=\small\bfseries,inner sep=0pt}
]
  \node[heading] at (-.17,1.482) {Bifurcation function};
  \node[heading] at (3.78,1.482) {Local degree};
  \node[heading] at (7.85,1.482) {Projected solutions};
  \draw[guide] (-2.70,1)--(10.47,1);
  \draw[guide] (2.43,0)--(5.36,0);
  \begin{scope}[x=7.6cm]
    \draw[axis] (-.356,0)--(.326,0) node[below right=-1pt] {$\beta$};
    \draw[axis] (0,-.294)--(0,1.295) node[right] {$\alpha$};
    \draw[guide] (0,.5)--(.25,.5)--(.25,0);
    \draw[tick] (-.008,.5)--(.008,.5);
    \draw[tick] (.25,-.016)--(.25,.016);
    \node[smalltick,left=2pt] at (0,.5) {$\tfrac12$};
    \node[smalltick,below=2pt] at (.25,0) {$\tfrac14$};
    \draw[curve] (-.3125,-.25) .. controls (.4375,.25) and (.4375,.75) .. (-.3125,1.25);
    \foreach \a in {0,1}{\node[meet] at (0,\a) {};}
    \node[smalltick,below right=2pt] at (0,0) {$0$};
    \node[smalltick,above right=2pt] at (0,1) {$1$};
    \node at (-.304,1.096) {$\beta<0$};
    \node at (-.304,-.096) {$\beta<0$};
    \node at (.116,.665) {$\beta>0$};
  \end{scope}
  \foreach \a/\dval in {1.176/-1,.5/+1,-.176/-1}{
    \node at (3.78,\a) {$d=\dval$};
  }
  \node[jump] at (3.78,1) {$\Delta d=-2$};
  \node[jump] at (3.78,0) {$\Delta d=+2$};
  \begin{scope}[xshift=7.85cm,x=3.65cm]
    \draw[axis] (-.72,0)--(.72,0) node[below right=-1pt] {$x$};
    \draw[axis] (0,-.294)--(0,1.295) node[right] {$\alpha$};
    \draw[guide] (-.5,0)--(-.5,.5)--(.5,.5)--(.5,0);
    \foreach \v in {-.5,.5}{\draw[tick] (\v,-.016)--(\v,.016);}
    \node[smalltick,below=2pt] at (-.5,0) {$-\tfrac12$};
    \node[smalltick,below=2pt] at (.5,0) {$\tfrac12$};
    \draw[curve] (0,.5) circle[radius=1.825cm];
    \foreach \a in {0,1}{\node[meet] at (0,\a) {};}
    \node[smalltick,below right=2pt] at (0,0) {$0$};
    \node[smalltick,above right=2pt] at (0,1) {$1$};
    \node[smalltick,above left=1pt] at (0,.5) {$\tfrac12$};
    \node at (-.241,.323) {$x<0$};
    \node at (.241,.323) {$x>0$};
  \end{scope}
\end{tikzpicture}%
    \caption[Sign changes and the return to the trivial branch]{%
    In Example~\ref{ex:bf-local-global-return}, the zeros of
    $\beta(\alpha)=\alpha(1-\alpha)$ correspond to the two points where
    the projected component meets the trivial branch $x=0$.
    The two arcs $x=\pm\sqrt{\beta(\alpha)}$ lift to solutions via
    $y=-\alpha x$. The local degree $d(\alpha)=\operatorname{sgn}\beta(\alpha)$
    has opposite jumps at $0$ and $1$. Both crossings have parity $-1$
    by Proposition~\ref{prop:bf-parity}.}
    \label{fig:bf-local-global-return}
\end{figure}

	\begin{example}[A two-dimensional example]
		\label{ex:bf-local-global-return}
		Let $X=Y=\R^2$ with the Euclidean pairing
		$\iprod{\eta,u}=\eta^{\mathsf T}u$, and consider
		\[
		G((x,y),\alpha)=
		\begin{pmatrix}
			\alpha x+\alpha y-x^3\\
			\alpha x+y
		\end{pmatrix},
		\qquad
		T(\alpha)=
		\begin{pmatrix}
			\alpha&\alpha\\
			\alpha&1
		\end{pmatrix}.
		\]
		The map $F=u-G$ is polynomial and bounded on bounded cylinders,
		and the Darbo condition is automatic in finite dimensions.
		At $\alpha_0=0$,
		\[
		N(T_0)=N(T_0')=\operatorname{span}\{(1,0)\},
		\qquad
		R(T_0)=\operatorname{span}\{(0,1)\},
		\]
		where $T_0'=T_0^{\mathsf T}$.
		Choose
		\[
		u_0=r=v=z=(1,0),\qquad
		X_0=\operatorname{span}\{(0,1)\},\qquad
		P(x,y)=Q(x,y)=(x,0).
		\]
		\TBrev{Writing $\omega(\alpha)=(0,\eta)$, we obtain $\alpha+\eta=0$ from
		\eqref{eq:bf-omega}. Hence $\omega(\alpha)=(0,-\alpha)$ and}
		\[
		\TBrev{\beta(\alpha)=\iprod{v,T(\alpha)[u_0+\omega(\alpha)]}=\alpha(1-\alpha).}
		\]
		The correction $\omega(\alpha)$ contributes the term $-\alpha^2$ to $\beta(\alpha)$.
		Since the complementary block is $D(\alpha)=1$ for every $\alpha$,
		$\beta(\alpha)=\det T(\alpha)$ on $\R$. The determinant changes sign
		at both critical parameters $0$ and $1$, so each has local parity $-1$
		by Proposition~\ref{prop:bf-parity} applied on a small interval around each point.

		The second equation of $G((x,y),\alpha)=0$ gives $y=-\alpha x$,
		so the first reduces to $x[\beta(\alpha)-x^2]=0$.
		Thus the nontrivial solutions form two arcs given by
		$x=\pm\sqrt{\alpha(1-\alpha)}$, $y=-\alpha x$, $0<\alpha<1$.
		Their closure is
		\[
			\cS=\cS^\sharp
			=\bigl\{((x,-\alpha x),\alpha):x^2+(\alpha-\tfrac12)^2=\tfrac14\bigr\}.
		\]
		Projection onto the $(x,\alpha)$-plane maps this set homeomorphically
		onto a circle. Thus the compact component issuing from $((0,0),0)$
		returns to the trivial branch at $((0,0),1)$ (see Figure~\ref{fig:bf-local-global-return}).
	\end{example}

	\subsection{A direct proof of the local degree formula}
	This subsection proves the orientation formula directly from a linear factorization, without invoking degree--parity compatibility. We use Nussbaum's degree, its homotopy and finite-dimensional reduction properties, and its composition property for the admissible linear maps below.

\begin{theorem}[Local degree formula for the bifurcation function]
		\label{lem:local-degree-beta} Assume the standing hypotheses and fix $\alpha_0\in\Sigma\cap\operatorname{int}A$.
		Let $\beta$ be defined by \eqref{eq:bf-beta} on $A_0$. Then the following assertions hold.
		\begin{enumerate}
			\item[(a)] For each $\alpha\in A_0$, $\beta(\alpha)\neq0$ if and only if $T(\alpha)\in\operatorname{GL}(X)$.
			\item[(b)] There exists a sign $\varepsilon_{\alpha_0}\in\{-1,1\}$, independent of $\alpha$, such that
			for every $\alpha\in A_0$ with $\beta(\alpha)\neq0$,
			\[
			\deg(G_\alpha,B_r(0),0)
			=
			\varepsilon_{\alpha_0}
			\operatorname{sgn}\beta(\alpha)
			\]
			for all sufficiently small $r>0$.
		\end{enumerate}
	\end{theorem}

	\begin{proof}
		Recall the fixed decompositions
		$X=N(T(\alpha_0))\oplus X_0$ and $X=Z\oplus R(T(\alpha_0))$.
		Define $J:\mathbb R^n\to N(T(\alpha_0))$ by $J\nu:=\sum_{i=1}^n\nu_i u_i$.
		Every $u\in X$ has a unique representation $u=J\nu+w$ with
		$\nu\in\mathbb R^n$ and $w\in X_0$. The coordinate map $p:X\to\mathbb R^n$,
		given by $p(J\nu+w)=\nu$, satisfies $pJ=I_{\mathbb R^n}$ and $p|_{X_0}=0$.
		\corr{Using the correction vectors $\omega_i(\alpha)$ from \eqref{eq:bf-omega}, define
			\[
			S_\alpha\in\mathcal L(\mathbb R^n,X_0),
			\quad
			S_\alpha\nu
			:=
			\sum_{i=1}^n\nu_i\omega_i(\alpha).
			\]
			\TBrev{Applying \eqref{eq:bf-omega} to each column gives}}
		\begin{equation}
			\label{eq:degree-range-equation}
			(I_X-Q)T(\alpha)(J+S_\alpha)=0.
		\end{equation}
		In other words, $S_\alpha\nu$ is chosen so that the $\operatorname{ran}T(\alpha_0)$-components of $T(\alpha)J\nu$
		and $T(\alpha)S_\alpha\nu$ cancel. Consequently, $T(\alpha)(J\nu+S_\alpha\nu)\in Z.$
		\TBrev{In the coordinates of $Z$ determined by $V$, the remaining component is represented by
		$M_\alpha:=V^{-1}QT(\alpha)(J+S_\alpha)$.}
		By \eqref{eq:bf-matrix} and \eqref{eq:bf-beta}, the matrix of $M_\alpha$ is $B(\alpha)$. Consequently,
		\begin{equation}
			\label{eq:degree-det-M}
			\det M_\alpha=\beta(\alpha).
		\end{equation}
		Combining the definition of $M_\alpha$ with \eqref{eq:degree-range-equation}, we obtain
		\begin{equation}
			\label{eq:degree-corrected-directions}
			T(\alpha)(J+S_\alpha)=V M_\alpha.
		\end{equation}
		After a change of variables, we factor $T(\alpha)$ into an invertible operator
		and an operator whose degree at regular parameters is determined by $M_\alpha$. Define
		\begin{align*}
			E_\alpha(J\nu+w)
			:=J\nu+S_\alpha\nu+w,\quad
			D_\alpha(J\nu+w)
			:=JM_\alpha\nu+w,\quad
			L_\alpha(J\nu+w)
			:=V\nu+T(\alpha)w.
		\end{align*}
		The operator $E_\alpha$ incorporates the correction from the range equation. The operator $D_\alpha$ acts as $M_\alpha$ on the finite-dimensional coordinates
		and as the identity on $X_0$. Since $S_\alpha(\mathbb R^n)\subseteq X_0$ and $p|_{X_0}=0$, we have $p\circ S_\alpha=0$. Hence $E_\alpha=I_X+S_\alpha\circ p, \quad E_\alpha^{-1}=I_X-S_\alpha\circ p$.
		To see that $L_\alpha$ is invertible, put $A_\alpha:=(I_X-Q)T(\alpha)|_{X_0}.$
		\corr{By the choice of $A_0$, the operators $A_\alpha=D(\alpha):X_0\rightarrow \operatorname{ran}T(\alpha_0)$
			are isomorphisms for every $\alpha\in A_0$.} Given $y\in X$, the equation $L_\alpha(J\nu+w)=y$ therefore has the unique solution $w=A_\alpha^{-1}(I_X-Q)y, \quad \nu=V^{-1}Q\bigl(y-T(\alpha)w\bigr)$.
		Thus $L_\alpha\in\operatorname{GL}(X)$ for every $\alpha\in\corr{A_0}$. Let $\nu\in\mathbb R^n$ and $w\in X_0$. By the definition of
		$E_\alpha$, the linearity of $T(\alpha)$, and \eqref{eq:degree-corrected-directions}, we have
		\begin{align*}
			(T(\alpha)\circ E_\alpha)(J\nu+w)
			=T(\alpha)(J\nu+S_\alpha\nu+w)
			=T(\alpha)(J+S_\alpha)\nu+T(\alpha)w
			=V M_\alpha\nu+T(\alpha)w.
		\end{align*}
		On the other hand, the definition of $D_\alpha$ gives $D_\alpha(J\nu+w)=JM_\alpha\nu+w.$ Applying $L_\alpha$ and using its defining identity
		$L_\alpha(J\mu+w)=V\mu+T(\alpha)w$ with $\mu=M_\alpha\nu$, we obtain
		\begin{align*}
			(L_\alpha\circ D_\alpha)(J\nu+w)
			=L_\alpha(JM_\alpha\nu+w)
			=V M_\alpha\nu+T(\alpha)w.
		\end{align*}
		Since every $u\in X$ can be written as $u=J\nu+w$, the two operators agree on all of $X$. Thus
		\begin{equation}
			\label{eq:degree-factorization}
			T(\alpha)\circ E_\alpha=L_\alpha\circ D_\alpha.
		\end{equation}
		Figure~\ref{fig:degree-factorization} summarizes this factorization and the degrees computed below.
		Since $E_\alpha$ and $L_\alpha$ are invertible,
		$
		T(\alpha)\in\operatorname{GL}(X)
		\Longleftrightarrow
		D_\alpha\in\operatorname{GL}(X)
		\Longleftrightarrow
		M_\alpha\in\operatorname{GL}(\mathbb R^n).
		$
Together with \eqref{eq:degree-det-M}, this proves assertion~(a). Fix $\alpha\in A_0$ such that $\beta(\alpha)\neq0$.
Recall that $T(\alpha)$ is invertible. Differentiability gives $G(u,\alpha)=T(\alpha)u+\rho_\alpha(u),\quad \|\rho_\alpha(u)\|=o(\|u\|)$.
		Set $c_\alpha:=\|T(\alpha)^{-1}\|^{-1}>0.$ Choose $r_\alpha>0$ sufficiently small that
		$\|\rho_\alpha(u)\|\leq (c_\alpha/2)\|u\|$ whenever $\|u\|\leq r_\alpha.$ For $0<r\leq r_\alpha$, $u\in\partial B_r(0)$, and $s\in[0,1]$,
		we then have $\|T(\alpha)u+s\rho_\alpha(u)\| \geq \frac{c_\alpha}{2}\|u\|>0$.
		Thus the straight-line homotopy from $T(\alpha)$ to $G_\alpha$ has no zeros on $\partial B_r(0)$.
		\corr{For $B\subset\overline B_r(0)$, the joint image of $B$ under the corresponding fixed point maps
		lies in the convex hull of $S(\alpha)B\cup F(B\times\{\alpha\})$. By \textup{(H2)} and
		Lemma~\ref{lem:joint-linearization}, this gives the joint Darbo bound.} Homotopy invariance yields
		\begin{equation}
			\label{eq:degree-linearization}
			\deg(G_\alpha,B_r(0),0)
			=
			\deg(T(\alpha),B_r(0),0).
		\end{equation}
		It remains to compute the degree of $T(\alpha)$.

		The factor $L_\alpha$ remains invertible even when $\beta(\alpha)=0$. Its degree will provide the constant sign in the desired formula.
		For every $u=J\nu+w\in X$, with $\nu\in\mathbb R^n$ and $w\in X_0$, the definition of $L_\alpha$ gives
		\begin{align*}
			(L_\alpha-T(\alpha))u
			=V\nu+T(\alpha)w
			-T(\alpha)(J\nu+w)
			=V\nu-T(\alpha)J\nu
			=\left(V-T(\alpha)J\right)\nu.
		\end{align*}
		Since $\nu=pu$, it follows that $L_\alpha-T(\alpha)=\left(V-T(\alpha)J\right)p.$ In particular,
		$
		\operatorname{ran}(L_\alpha-T(\alpha))
		\subseteq
		\left(V-T(\alpha)J\right)(\mathbb R^n).
		$
		Thus $L_\alpha-T(\alpha)$ has finite rank. Consequently, $L_\alpha$ is admissible for
		the degree: the corresponding fixed point map differs from $I_X-T(\alpha)$ by a finite-rank operator, which does not
		increase its set-contraction constant. Define
		\begin{equation}
			\label{eq:degree-epsilon}
			\varepsilon_{\alpha_0}
			:=
			\deg(L_{\alpha_0},B_1(0),0).
		\end{equation}
		By the standard degree formula for invertible linear perturbations of the identity by strict set contractions\corr{
			(Theorem~\ref{thm:sc-spectral})},
		$
		\varepsilon_{\alpha_0}\in\{-1,1\}.
		$
		For any $\alpha\in A_0$, put $\gamma(s)=(1-s)\alpha_0+s\alpha$, $0\leq s\leq1$.
		The path $s\mapsto L_{\gamma(s)}$ is norm-continuous and consists of invertible operators,
		even when $\gamma(s)$ is critical for $T$. Since $L_{\gamma(s)}-T(\gamma(s))$ has finite rank,
		$q_\chi(I_X-L_{\gamma(s)})=q_\chi(S(\gamma(s)))<1$.
		Lemma~\ref{lem:sc-linear-family} gives the joint estimate on $[0,1]$.
		Homotopy invariance and excision therefore give
		\begin{equation}
			\label{eq:degree-L-constant}
			\deg(L_\alpha,B_r(0),0)
			=
			\varepsilon_{\alpha_0}
			\qquad\text{for every }r>0.
		\end{equation}

		Fix $\alpha\in A_0$ with $\beta(\alpha)\neq0$. Then $T(\alpha)$, $L_\alpha$, and $D_\alpha$ are invertible.
		We first show that the change of variables $E_\alpha$ does not affect the degree of $T(\alpha)$. Since $pS_\alpha=0$,
		the operators $E_{\alpha,s}:=I_X+sS_\alpha p,\quad s\in[0,1]$,
		are invertible, with inverses $I_X-sS_\alpha p$. Consequently, $T(\alpha)\circ E_{\alpha,s}$ is invertible for every $s\in[0,1]$.
		This path is an admissible homotopy: its members differ from $T(\alpha)$ by operators whose ranges lie in the fixed finite-dimensional
		space $T(\alpha)S_\alpha(\mathbb R^n)$. Homotopy invariance therefore gives
		\begin{equation}
			\label{eq:degree-E}
			\deg(T(\alpha),B_r(0),0)
			=
			\deg(T(\alpha)\circ E_\alpha,B_r(0),0).
		\end{equation}
		Next, $D_\alpha-I_X$ has range contained in $N(T(\alpha_0))$, and the restriction of $D_\alpha$
		to this subspace is represented by $M_\alpha$ in the coordinates supplied by $J$. The finite-dimensional
		reduction property of the Leray--Schauder degree yields
		\begin{equation}
			\label{eq:degree-D}
			\deg_{\rm LS}(D_\alpha,B_r(0),0)
			=
			\operatorname{sgn}\det M_\alpha
			=
			\operatorname{sgn}\beta(\alpha).
		\end{equation}
		Here the degree for set contractions agrees with the Leray--Schauder degree because $D_\alpha-I_X$ has finite rank.
		We now verify the applicability of the composition formula to $L_\alpha\circ D_\alpha$. Write
		$L_\alpha=I_X-\Phi_\alpha,$ $D_\alpha=I_X+K_\alpha,$ where $\Phi_\alpha:=I_X-L_\alpha,$ $K_\alpha:=J(M_\alpha-I_{\mathbb R^n})p.$
		The operator $K_\alpha$ has finite rank. Moreover,
		\[
		\Phi_\alpha
		=
		I_X-T(\alpha)
		-
		\left(V-T(\alpha)J\right)p.
		\]
		Since $I_X-T(\alpha)$ is a strict set contraction and the last term has finite rank, there exists $k_\alpha<1$
		such that
		$
		\chi(\Phi_\alpha(B)) \leq k_\alpha\chi(B)
		$
		for every bounded set $B\subset X$. From the linearity of $L_\alpha$ it follows that
		$
		I_X-L_\alpha\circ D_\alpha= \Phi_\alpha-L_\alpha K_\alpha.
		$
		As $L_\alpha K_\alpha$ has finite rank, we obtain
		\begin{align*}
			\chi\left((I_X-L_\alpha\circ D_\alpha)(B)\right)
			\leq
			\chi(\Phi_\alpha(B))
			+
			\chi(L_\alpha K_\alpha(B))
			\leq k_\alpha\chi(B)
		\end{align*}
		for every bounded set $B\subset X$. Thus both factors and their composition are admissible
		perturbations of the identity by strict set contractions. Their invertibility ensures that their only zero is the origin.
		\corr{Property~\ref{d:composition}, applied with $F=\Phi_\alpha$, $G=-K_\alpha$ and $U=B_r(0)$, consequently gives}
		\begin{equation}
			\label{eq:degree-composition}
			\deg(L_\alpha\circ D_\alpha,B_r(0),0)
			=
			\corr{\deg(L_\alpha,B_r(0),0)}\,
			\deg_{\rm LS}(D_\alpha,B_r(0),0).
		\end{equation}
		\corr{By \eqref{eq:degree-L-constant}, $\deg(L_\alpha,B_r(0),0)=\varepsilon_{\alpha_0}$.}
		Finally, combining \eqref{eq:degree-linearization}, \eqref{eq:degree-E}, the factorization
		\eqref{eq:degree-factorization}, \eqref{eq:degree-composition}, and \eqref{eq:degree-D}, we obtain
		\begin{align*}
			\deg(G_\alpha,B_r(0),0)
			&=\deg(T(\alpha),B_r(0),0)
			=\deg(T(\alpha)\circ E_\alpha,B_r(0),0)\\
			&=\deg(L_\alpha\circ D_\alpha,B_r(0),0)
			=\varepsilon_{\alpha_0}\,
			\deg_{\rm LS}(D_\alpha,B_r(0),0)
			=\varepsilon_{\alpha_0}\,
			\operatorname{sgn}\beta(\alpha).
		\end{align*}
		This holds for every $0<r\leq r_\alpha$ and proves assertion~(b).
	\end{proof}

	\begin{figure}[!htb]
	\centering
	\begin{tikzpicture}[
	  font=\small,inner sep=1.5pt,
	  case title/.style={font=\small\bfseries,inner sep=0pt},
	  map/.style={draw=black!80,line width=.7pt,-{Stealth[length=2.2mm]}},
	  axis/.style={draw=black!50,line width=.45pt,-{Stealth[length=1.5mm]}},
	  cell/.style={fill=black!12,draw=black,line width=.8pt,line join=round},
	  orient/.style={draw=black,line width=.9pt,-{Stealth[length=1.9mm,width=1.7mm]}},
	  lab/.style={font=\scriptsize,inner sep=1pt},
	  note/.style={font=\scriptsize,anchor=west,align=left}
	]
	  \node[case title] at (6.0,1.05) {(a) The factorization \eqref{eq:degree-factorization}};
	  \node (X1) at (1.2,0) {$X$};
	  \node (X2) at (4.0,0) {$X$};
	  \node (X3) at (1.2,-2.0) {$X$};
	  \node (X4) at (4.0,-2.0) {$X$};
	  \draw[map] (X1)--(X2) node[midway,above,lab] {$E_\alpha$};
	  \draw[map] (X2)--(X4) node[midway,right,lab] {$T(\alpha)$};
	  \draw[map] (X1)--(X3) node[midway,left,lab] {$D_\alpha$};
	  \draw[map] (X3)--(X4) node[midway,below,lab] {$L_\alpha$};
	  	  \node[note] at (5.2,.05)
	    {$E_\alpha(J\nu+w)=J\nu+S_\alpha\nu+w$ is an invertible shear preserving the degree by \eqref{eq:degree-E}.};
	  \node[note] at (5.2,-.65)
	    {$D_\alpha(J\nu+w)=JM_\alpha\nu+w$ acts as $M_\alpha$ on the coordinates of $N$ and fixes $X_0$.};
	  \node[note] at (5.55,-1.1)
	    {$\deg_{\rm LS}(D_\alpha,B_r(0),0)=\operatorname{sgn}\beta(\alpha)$ for $\beta(\alpha)\neq0$ by \eqref{eq:degree-D}.};
	  \node[note] at (5.2,-1.8)
	    {$L_\alpha(J\nu+w)=V\nu+T(\alpha)w$ is invertible for every $\alpha\in A_0$, even at $\alpha_0$.};
	  \node[note] at (5.55,-2.25)
	    {$\deg(L_\alpha,B_r(0),0)=\varepsilon_{\alpha_0}$, constant in $\alpha$, \eqref{eq:degree-L-constant}.};

	  \node[case title] at (6.0,-3.05) {(b) $E_\alpha$ and $D_\alpha$ for $n=1$, in the plane of $N$ and $X_0$};
	  \foreach \px/\kind in {0/1,3.8/2,7.6/3,11.4/4}{
	    \begin{scope}[xshift=\px cm,yshift=-5.0cm,x=1.15cm,y=1.15cm]
	      \draw[axis] (-.3,0)--(1.9,0) node[right,lab] {$X_0$};
	      \draw[axis] (0,-.9)--(0,1.3) node[above,lab] {$N$};
	      \ifcase\kind\relax
	      \or
	        \draw[cell] (0,0)--(1,0)--(1,1)--(0,1)--cycle;
	        \draw[orient] (.35,0)--(.65,0);
	        \draw[orient] (1,.35)--(1,.65);
	        \node[lab] at (.8,-1.05) {$u=J\nu+w$};
	      \or
	        \draw[cell] (0,0)--(1,0)--(1.5,1)--(.5,1)--cycle;
	        \draw[orient] (.35,0)--(.65,0);
	        \draw[orient] (1.175,.35)--(1.325,.65);
	        \node[lab] at (.8,-1.05) {$E_\alpha u$: shear by $S_\alpha$};
	      \or
	        \draw[cell] (0,0)--(1,0)--(1,.6)--(0,.6)--cycle;
	        \draw[orient] (.35,0)--(.65,0);
	        \draw[orient] (1,.18)--(1,.42);
	        \node[lab] at (.8,-1.05) {$D_\alpha u$, $\beta(\alpha)>0$};
	      \or
	        \draw[cell] (0,0)--(1,0)--(1,-.6)--(0,-.6)--cycle;
	        \draw[orient] (.35,0)--(.65,0);
	        \draw[orient] (1,-.18)--(1,-.42);
	        \node[lab,align=center] at (.8,-1.15) {$D_\alpha u$, $\beta(\alpha)<0$:\\ orientation reversed};
	      \fi
	    \end{scope}
	  }

	  \node[case title] at (6.0,-6.95) {(c) The local degree on both sides of $\alpha_0$};
	  \begin{scope}[yshift=-7.7cm]
	    \draw[axis] (3.2,0)--(10.8,0) node[right] {$\alpha$};
	    \draw[black!75,line width=.5pt] (7,-.1)--(7,.1);
	    \node[lab,anchor=south] at (7,.1) {$\alpha_0$};
	    \foreach \y/\name/\l/\m/\r in {
	        -.6/{\deg(L_\alpha,B_r(0),0)}/{\varepsilon_{\alpha_0}}/{\varepsilon_{\alpha_0}}/{\varepsilon_{\alpha_0}},
	        -1.15/{\operatorname{sgn}\beta(\alpha)}/{+1}/{0}/{-1},
	        -1.7/{\deg(G_\alpha,B_r(0),0)}/{\varepsilon_{\alpha_0}}/{\text{---}}/{-\varepsilon_{\alpha_0}}}{
	      \node[lab,anchor=east] at (3.0,\y) {$\name$};
	      \node[lab] at (5.0,\y) {$\l$};
	      \node[lab] at (7.0,\y) {$\m$};
	      \node[lab] at (9.0,\y) {$\r$};
	    }
	    \draw[black!35,line width=.4pt] (3.2,-1.42)--(10.4,-1.42);
	  \end{scope}
	\end{tikzpicture}
	\caption[The proof of the local degree formula]{%
	The proof of Theorem~\ref{lem:local-degree-beta}. (a) After the change of variables $E_\alpha$, the
	operator $T(\alpha)$ factors through $D_\alpha$, which carries the finite-dimensional information $M_\alpha$
	with $\det M_\alpha=\beta(\alpha)$, and $L_\alpha$, which stays invertible across $\alpha_0$.
	(b) For $n=1$, the shear $E_\alpha$ preserves orientation, while $D_\alpha$ multiplies the $N$-coordinate
	by $\beta(\alpha)$ and reverses orientation exactly when $\beta(\alpha)<0$.
	(c) At each regular $\alpha$ on either side of $\alpha_0$, the local degree equals
	$\varepsilon_{\alpha_0}\operatorname{sgn}\beta(\alpha)$ for sufficiently small $r$.
	The dash at $\alpha_0$ indicates that this formula does not apply there.
	The nonlinear local degree still exists if zero is an isolated zero of $G_{\alpha_0}$.}
	\label{fig:degree-factorization}
	\end{figure}

	\begin{localcorollary}[Local version of the degree formula]
		Assume \textup{(H0)}, \textup{(H1)}, and \textup{(H3$'$)}, and fix
		$\alpha_0\in\Sigma\cap\operatorname{int}A$.
		Suppose that, instead of the global assumption \textup{(H2)}, there exist a compact interval
		$J^\ast\subset\operatorname{int}A$, with $\alpha_0\in\operatorname{int}J^\ast$, and a constant
		$k^\ast\in[0,1)$ such that $F$ is bounded on every bounded cylinder $B\times J^\ast$ and
		\begin{equation}
			\label{eq:local-Darbo-beta}
			\chi\bigl(F(B\times J^\ast)\bigr)\leq k^\ast\chi(B)
			\qquad\text{for every bounded }B\subset\mathcal U.
		\end{equation}
		Let $A^\ast\subset A_0\cap\operatorname{int}J^\ast$ be a sufficiently small open interval containing
		$\alpha_0$, and let $\beta$ be defined by \eqref{eq:bf-beta}. Then conclusions \textup{(a)} and \textup{(b)}
		of Theorem~\ref{lem:local-degree-beta} hold on $A^\ast$.
	\end{localcorollary}
	\begin{proof}
		The proof of Theorem~\ref{lem:local-degree-beta} is local in the parameter once the strict
		set-contraction estimates needed for the degree and its homotopies are available. By the same scaling argument
		as in Lemma~\ref{lem:joint-linearization}, \eqref{eq:local-Darbo-beta} together with \textup{(H3$'$)} yields
		\begin{equation}
			\label{eq:local-joint-linearization-beta}
			\chi\bigl(\{S(\alpha)x:\alpha\in J^\ast,\ x\in B\}\bigr)
			\leq k^\ast\chi(B)
			\qquad\text{for every bounded }B\subset X.
		\end{equation}
		Indeed, replacing $B$ by $tB$ and letting $t\downarrow0$ in the uniform remainder estimate of
		\textup{(H3$'$)} gives the proof of Lemma~\ref{lem:joint-linearization} with $J=J^\ast$ and
		$k_J=k^\ast$. Hence every $S(\alpha)$, $\alpha\in J^\ast$, is a linear strict set contraction, and the
		joint estimate \eqref{eq:local-joint-linearization-beta} holds throughout $J^\ast$.
		Restricting the parameter to $A^\ast$, we have \textup{(H2)} by \eqref{eq:local-Darbo-beta},
		so Theorem~\ref{lem:local-degree-beta} applies on this interval.
	\end{proof}

	\subsection{Endpoint parity}
	\begin{prop}[Bifurcation function and parity]
		\label{prop:bf-parity} For every compact interval $[a,b]\subset A_0$ with regular endpoints,
		\begin{equation}\label{eq:bf-parity}
			\sigma(T,[a,b])=\operatorname{sgn}\beta(a)\operatorname{sgn}\beta(b)
			=\operatorname{sgn}\bigl(\beta(a)\beta(b)\bigr).
		\end{equation}
		Consequently, $\sigma(T,[a,b])=-1 \quad\Longleftrightarrow\quad \beta(a)\beta(b)<0$.
		The interior critical set need not be discrete.
	\end{prop}
	\begin{proof}
		By Theorem~\ref{thm:sc-linearization}, the local degree at a regular
		parameter is $d(\alpha)=\varepsilon(T(\alpha))$.
		The direct local degree formula in Theorem~\ref{lem:local-degree-beta}
		therefore gives, with the same sign at both endpoints,
		\[
		\sigma(T,[a,b])
		=d(a)d(b)
		=\varepsilon_{\alpha_0}^{\,2}
		\operatorname{sgn}\beta(a)\operatorname{sgn}\beta(b)
		=\operatorname{sgn}\bigl(\beta(a)\beta(b)\bigr).
		\]
		This argument places no restriction on the critical set in $(a,b)$.
	\end{proof}
	\TBrev{\begin{corollary}[Orientation-independent balance for local bifurcation functions]
		\label{cor:bf-product-balance}
		Under the hypotheses of Theorem~\ref{thm:block}, let
		$\{[a_j,b_j]\}_{j=1}^m$ be a finite interval decomposition of $K_\Omega$.
		For each $j$, let $\beta_j$ be a local bifurcation function as in
		Definition~\ref{def:bf-function}, with $[a_j,b_j]$ contained in its
		construction interval. Then
		\begin{equation}\label{eq:bf-product-balance}
			\prod_{j=1}^{m}\operatorname{sgn}\bigl(\beta_j(a_j)\beta_j(b_j)\bigr)=1.
		\end{equation}
		Each factor is independent of the choice and orientation of the Schur reduction
		on that interval. Hence $\beta_j(a_j)$ and $\beta_j(b_j)$ have opposite signs
		for an even number of indices $j$.

		In particular, suppose that $\Sigma$ is discrete in $A$ and $\cC$ is a compact
		connected component of $\cS$ contained in $\mathcal U\times\operatorname{int}A$.
		Let $(0,\alpha_i)$, $1\leq i\leq N$, be the points of $\cC\cap(\{0\}\times\Sigma)$.
		For any local bifurcation functions $\beta_i$ at $\alpha_i$ and sufficiently close
		regular parameters $\alpha_i^-<\alpha_i<\alpha_i^+$, we have
		\[
			\prod_{i=1}^{N}
			\bigl[\operatorname{sgn}\beta_i(\alpha_i^-)\,
			\operatorname{sgn}\beta_i(\alpha_i^+)\bigr]=1.
		\]
		Consequently, the number of indices $i$ for which $\beta_i$ changes sign at
		$\alpha_i$ is even. The empty product is understood to be one.
	\end{corollary}
	\begin{proof}
		By Proposition~\ref{prop:bf-parity}, each factor satisfies
		\[
			p_j:=\operatorname{sgn}\bigl(\beta_j(a_j)\beta_j(b_j)\bigr)
			=\sigma(T,[a_j,b_j]).
		\]
		Indeed, the same orientation factor $\varepsilon_j\in\{-1,1\}$ occurs at both
		endpoints in the local degree formula of Theorem~\ref{lem:local-degree-beta}.
		Its square is one, so it cancels separately on each interval.
		Any other admissible reduction on that interval gives the same parity.
		Multiplication and \eqref{eq:blockproduct} yield \eqref{eq:bf-product-balance}.

		In the discrete case, Corollary~\ref{cor:closed-critical-discrete} shows that
		$\cC\cap(\{0\}\times\Sigma)$ is finite. A local reduction exists at each $\alpha_i$,
		since the canonical pairing satisfies \eqref{eq:bf-duality-completeness}.
		We can choose the isolating intervals $[\alpha_i^-,\alpha_i^+]$ pairwise disjoint
		and small enough for the respective reductions.
		Applying \eqref{eq:bf-parity} to each factor in \eqref{eq:closed-critical-discrete-product}
		gives the second identity. Each negative factor now corresponds to a sign change
		at exactly one isolated critical parameter.
	\end{proof}

	The stronger signed balance \eqref{eq:blockbalance} takes the form
	\[
		\sum_{j=1}^{m} e(a_j)(p_j-1)=0,
		\qquad p_j=\operatorname{sgn}\bigl(\beta_j(a_j)\beta_j(b_j)\bigr),
	\]
	since $e(b_j)=e(a_j)p_j$ by \eqref{eq:closed-critical-compatibility}.
	Here the signs $e(a_j)$ are transported from one reference parameter.
	The product in \eqref{eq:bf-product-balance} requires no such transport.}

	\begin{remark}[Independent choices of orientation]
		\label{rem:bf-independent-orientations}
		In Example~\ref{ex:bf-local-global-return}, $d(\alpha)=\sgn\det T(\alpha)=\sgn\beta(\alpha)$
		at regular parameters. The degree jumps at $0$ and $1$ are therefore $+2$ and $-2$, respectively.
		At $\alpha_0=1$, taking $u_0=v=(1,-1)$ and $r=z=(1,0)$ gives
		$u_0+\omega(\alpha)=(1,-\alpha)$ and again $\beta(\alpha)=\alpha(1-\alpha)$.
		Reversing both $u_0$ and $r$ in this reduction gives $-\beta$.
		With $\beta$ near $0$ and $-\beta$ near $1$, both local signs change from $-1$ to $+1$.
		The product in Corollary~\ref{cor:bf-product-balance} remains $(-1)(-1)=1$.
		The two local sign differences now sum to $2+2=4$, whereas the degree jumps
		still sum to $2-2=0$.
	\end{remark}

	If $\alpha_0$ is isolated in $\Sigma$, shrink $A_0$ so that
	$\Sigma\cap A_0=\{\alpha_0\}$. Then $\beta$ is nonzero on each
	side of $\alpha_0$ and has a constant sign on each such interval.
	We say that $\beta$ changes sign at $\alpha_0$ when these signs
	are opposite. Define the local parity by
	\[
	\sigma(T,\alpha_0):=\sigma(T,[a,b]),
	\qquad a<\alpha_0<b,\quad [a,b]\subset A_0.
	\]
	This is independent of the sufficiently close regular endpoints,
	because the intervening regular paths have parity one.

	\begin{corollary}\label{cor:bf-local-parity}
		At an isolated critical parameter $\alpha_0\in\operatorname{int}A$, the local bifurcation function changes sign if and only if $\sigma(T,\alpha_0)=-1$.
	\end{corollary}
	\begin{proof}
		Apply \eqref{eq:bf-parity} to an isolating interval.
	\end{proof}

	\TBrev{A continuous change of bases multiplies the determinant by a continuous
	nowhere-zero factor. Its sign is constant on the construction interval,
	so the zero set and all endpoint-sign products are preserved.}

	\subsection{Local bifurcation and global continuation}
For regular $\alpha,\alpha_*\in A_0$, write
$d(\alpha)=\deg(G_\alpha,B_r(0),0)$ for sufficiently small $r$.
By \eqref{eq:bf-parity}, the parity between $\alpha_*$ and $\alpha$
equals both $d(\alpha_*)d(\alpha)$ and
$\operatorname{sgn}(\beta(\alpha_*)\beta(\alpha))$. Hence
	\begin{equation}\label{eq:bf-degree}
		d(\alpha)=\vartheta\operatorname{sgn}\beta(\alpha),
		\qquad
		\vartheta=d(\alpha_*)\operatorname{sgn}\beta(\alpha_*)\in\{-1,1\}.
	\end{equation}
	The same sign $\vartheta$ works for all regular parameters in $A_0$.
	One must not identify $d(\alpha)$ with
	$\operatorname{sgn}\beta(\alpha)$ without fixing this orientation factor.

	\begin{corollary}[Local bifurcation]\label{cor:bf-bifurcation}
		If $\alpha_0$ is isolated in $\Sigma$ and $\beta$ changes sign
		at $\alpha_0$, then $(0,\alpha_0)$ is a bifurcation point of
		$u=F(u,\alpha)$.
	\end{corollary}
	\begin{proof}
		Suppose it is not a bifurcation point. \TBrev{There are $r>0$ and a compact interval $[a,b]\subset A_0$, with $a<\alpha_0<b$ and $\Sigma\cap[a,b]=\{\alpha_0\}$, such that}
		$\overline B_r(0)\times[a,b]\subset\mathcal U\times A$ and the
		only zeros on this cylinder are the trivial ones. The homotopy is
		admissible by (H2), so $\deg(G_a,B_r(0),0)=\deg(G_b,B_r(0),0)$.
		Excision identifies these endpoint degrees with $d(a)$ and $d(b)$.
		But \eqref{eq:bf-degree} and the opposite signs of $\beta(a)$ and
		$\beta(b)$ give $d(b)=-d(a)$, contradicting $d(a)\in\{-1,1\}$.
	\end{proof}

	The scope of this criterion should be kept in mind. The determinant vanishes exactly at critical parameters, but this alone
	does not assert bifurcation, and a sign change is a sufficient condition,
	not a necessary one. For example, in $X=\mathbb R$, let $F(u,\alpha)=(1-\alpha^2)u+u^3$.
	On bounded parameter intervals this map satisfies (H2), since all
	bounded subsets of $\mathbb R$ have zero measure of noncompactness.
	Here $G(u,\alpha)=\alpha^2u-u^3$ and the scalar bifurcation function
	is $\beta(\alpha)=\alpha^2$, which does not change sign at zero,
	although the nontrivial solutions $u=\pm|\alpha|$ approach $(0,0)$.

	The same approach applies to bifurcation from a nonzero distinguished branch.
	For a continuous solution branch $u^*$, replace $G$ locally by
	\[
	\widetilde G(v,\alpha)
	=v+u^*(\alpha)-F(v+u^*(\alpha),\alpha),
	\qquad
	T(\alpha)=I_X-D_1F(u^*(\alpha),\alpha).
	\]
	\corr{Here we assume that the shifted map $(v,\alpha)\mapsto F(v+u^*(\alpha),\alpha)-u^*(\alpha)$ satisfies \textup{(H3$'$)}
		with $S(\alpha)=D_1F(u^*(\alpha),\alpha)$.}
	Its domain is $\{(v,\alpha):v+u^*(\alpha)\in\mathcal U\}$, and,
	by continuity of $u^*$ and openness of $\mathcal U$, this domain contains a product neighborhood of $(0,\alpha_0)$.
	The joint Darbo condition is also preserved locally by this
change of variables. Indeed, on a compact parameter interval $J$
in the product neighborhood, $K:=u^*(J)$ is compact. For bounded
$B$ in its state neighborhood, $B+K\subset\mathcal U$, and
\[
\chi\bigl(\{F(v+u^*(\alpha),\alpha)-u^*(\alpha):
                 v\in B,\ \alpha\in J\}\bigr)
\leq k_J\chi(B+K)=k_J\chi(B).
\]
Thus all the local constructions and parity formulas apply on
this product neighborhood; the entire shifted domain need not
be a product. In this setting, bifurcation means the
	existence of solutions outside the distinguished branch converging
	to $(u^*(\alpha_0),\alpha_0)$.

\begin{figure}[!htb]
	\centering
	\begin{tikzpicture}[
	  x=.85cm,y=.85cm,font=\small,inner sep=1.2pt,
	  case title/.style={font=\small\bfseries,inner sep=0pt},
	  axis/.style={draw=black!65,line width=.5pt,-{Stealth[length=1.8mm]}},
	  graph/.style={draw=black,line width=1.1pt,line cap=round},
	  component/.style={draw=black,line width=1.2pt,line cap=round},
	  outside/.style={draw=black!45,line width=1.1pt,line cap=round},
	  box/.style={fill=black!7,draw=black!80,line width=.7pt,dash pattern=on 3pt off 2pt},
	  band/.style={draw=black!45,line width=.5pt,dash pattern=on .8pt off 1.6pt},
	  bif/.style={circle,fill=black,draw=white,line width=.55pt,inner sep=0pt,minimum size=5pt},
	  hit/.style={circle,fill=black,inner sep=0pt,minimum size=3.6pt},
	  tick/.style={draw=black!75,line width=.5pt},
	  ticklabel/.style={font=\scriptsize,inner sep=1pt,anchor=north}
	]
	  \begin{scope}
	    \node[case title] at (2.0,3.0) {(a) Sign change of $\beta_{\alpha_0}$};
	    \draw[axis] (0,0)--(4.1,0) node[right] {$\alpha$};
	    \draw[axis] (.2,-1.7)--(.2,2.1) node[above] {$\beta_{\alpha_0}$};
	    \draw[graph] plot[domain=.6:3.6,samples=60] (\x,{-.75*(\x-2.1)-.25*(\x-2.1)^3});
	    \node[bif] at (2.1,0) {};
	    \foreach \t/\lab in {.9/a,2.1/\alpha_0,3.3/b}{
	      \draw[tick] (\t,-.08)--(\t,.08);
	      \node[ticklabel] at (\t,-.12) {$\lab$};
	    }
	  \end{scope}
	  \begin{scope}[xshift=5.6*.85cm]
	    \node[case title] at (4.0,3.0) {(b) $\mathcal C$ reaches $\|u\|=\rho$};
	    \foreach \h in {-2.2,2.2} \draw[band] (.4,\h)--(7.6,\h);
	    \node[font=\scriptsize,anchor=south west] at (7.6,2.2) {$\|u\|=r_0$};
	    \fill[black!7] (1,-1.4) rectangle (7,1.4);
	    \draw[box] (1,-1.4) rectangle (7,1.4);
	    \node[font=\scriptsize,anchor=south west] at (7,1.4) {$\|u\|=\rho$};
	    \node[font=\scriptsize] at (5.6,-.75) {$B_\rho(0)\times(a,b)$};
	    \draw[axis] (0,0)--(8.2,0) node[right] {$\alpha$};
	    \draw[outside] plot[domain=1.4:2.6,samples=30] ({3.6+.3*\x*\x},\x);
	    \draw[outside] plot[domain=-2.6:-1.4,samples=30] ({3.6-.22*\x*\x},\x);
	    \draw[component] plot[domain=-1.4:1.4,samples=60]
	      ({3.6+(\x>=0)*.3*\x*\x-(\x<0)*.22*\x*\x},\x);
	    \node[font=\normalsize] at (4.6,.85) {$\mathcal C$};
	    \node[hit] at ({3.6+.3*1.96},1.4) {};
	    \node[hit] at ({3.6-.22*1.96},-1.4) {};
	    \node[bif] at (3.6,0) {};
	    \node[ticklabel,anchor=north east] at (.88,-.08) {$a$};
	    \node[ticklabel,anchor=north west] at (7.12,-.08) {$b$};
	    \node[ticklabel,anchor=south east] at (3.5,.08) {$\alpha_0$};
	    \foreach \t in {1,7}
	      \draw[black!75,line width=1.8pt,line cap=butt] (\t,-2.2)--(\t,-.12) (\t,.12)--(\t,2.2);
	  \end{scope}
	\end{tikzpicture}
	\caption[A component issuing from a sign change]{%
	Corollary~\ref{cor:local-continuum}, with $\alpha$ on the horizontal axis and $u$ on the vertical axis.
	(a) A local bifurcation function changes sign at $\alpha_0$, so $\sigma(T,[a,b])=-1$.
	(b) Over the regular endpoints $a$ and $b$ there are no nonzero solutions with $\|u\|\le r_0$
	(thick vertical segments). Corollary~\ref{thm:rabinowitz-global-alternative}, applied in the restricted domain
	$B_\rho(0)\times(a,b)$ (shaded) with $0<\rho<r_0$, forces the closure of the issuing component
	to meet the boundary of this domain, which can only happen where $\|u\|=\rho$ (dots).
	The gray continuation lies outside the restricted domain; since the argument works for every small $\rho$,
	$\mathcal C$ meets every such level.}
	\label{fig:local-continuum}
	\end{figure}
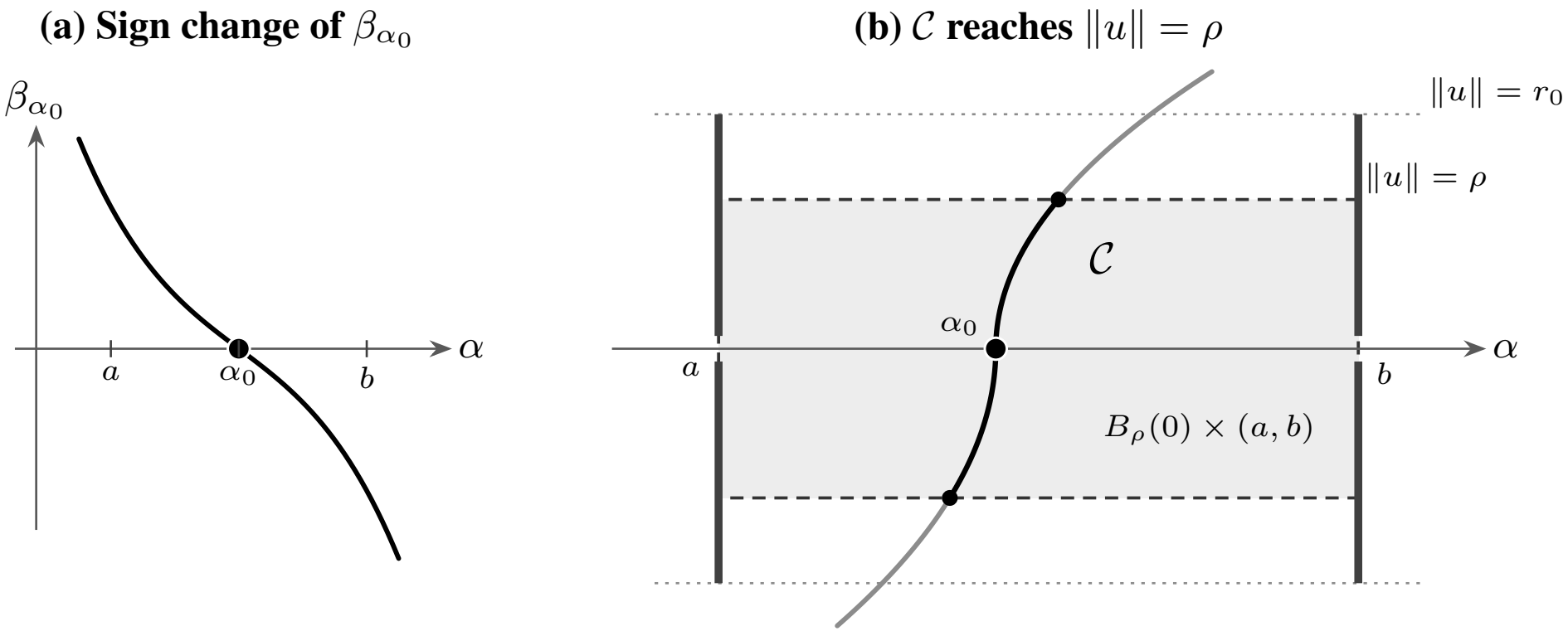

	\begin{corollary}[A connected component issuing from a sign change]
		\label{cor:local-continuum}
		Let $\alpha_0\in\operatorname{int}A$ be isolated in $\Sigma$ and
		suppose that a local bifurcation function changes sign at $\alpha_0$.
		Then the connected component $\cC$ of $\cS$ containing
		$(0,\alpha_0)$ meets $\{(u,\alpha)\in\mathcal U\times A:\|u\|=\rho\}$
		for every sufficiently small $\rho>0$ \textup{(}see Figure~\ref{fig:local-continuum}\textup{)}.
	\end{corollary}
	\begin{proof}
		Choose regular $a<\alpha_0<b$ inside the determinant construction
		interval, with $\Sigma\cap[a,b]=\{\alpha_0\}$.
		Uniform local isolation at the regular endpoints gives $r_0>0$
		such that $\overline B_{r_0}(0)\subset\mathcal U$ and neither
		endpoint equation has a nonzero solution in this closed ball.
		Fix $0<\rho<r_0$ and restrict the equation to
		$B_\rho(0)\times(a,b)$. Proposition~\ref{prop:bf-parity} gives
		negative local parity at $\alpha_0$.
		Choose an isolating interval $[a_0,b_0]\subset(a,b)$ about $\alpha_0$.
		By \textup{(P1)} and \textup{(P2)}, $\sigma(T,[a_0,b_0])=\sigma(T,[a,b])=-1$.
		Apply Corollary~\ref{thm:rabinowitz-global-alternative} in the restricted domain.
		The issuing component is bounded and there is no other critical parameter there,
		so its ambient closure meets the boundary of the product.
		Since $\overline B_\rho(0)\times[a,b]\subset\mathcal U\times A$, this closure
		lies in the original relatively closed set $\cS$ and is compact by
		Section~\ref{subsec:global-setting}. At $a$ and $b$, nonzero solutions in the
		closed ball are excluded by construction, and trivial points of $\cS$ are
		excluded by Lemma~\ref{lem:weaker-branch-properties}\textup{(b)}.
		Thus a boundary point has $\|u\|=\rho$. The closure is connected and contains
		$(0,\alpha_0)$, so it lies in $\cC$. This proves the claim.
	\end{proof}

	\begin{corollary}[Rabinowitz alternative through a bifurcation function]
		\label{cor:rabinowitz-beta}
		Assume \textup{(H0)--(H2)} and \textup{(H3$'$)}. Let
		$\alpha_0\in\operatorname{int}A$ be isolated in $\Sigma$, and let
		$\beta_{\alpha_0}$ be a local bifurcation function on a neighborhood
		of an isolating interval
		$I_{\alpha_0}=[\alpha_0^-,\alpha_0^+]$.
		If $\beta_{\alpha_0}(\alpha_0^-)\, \beta_{\alpha_0}(\alpha_0^+)<0$,
		then $(0,\alpha_0)$ is a bifurcation point. For the connected
		component $\cC$ of $\cS$ containing this point, at least
		one of the following holds:
		\begin{enumerate}[label=\textup{(\alph*)}]
			\item $\cC$ is unbounded in $X\times\R$;
			\item \col{blue}{$\cC$ contains $(0,\alpha_1)$ for some
			$\alpha_1\in\cB\setminus\{\alpha_0\}$;}
			\item \col{blue}{$\overline\cC^{\,X\times\R}$ meets
			$\partial_{X\times\R}(\mathcal U\times A)$.}
		\end{enumerate}
		No discreteness or local finiteness is assumed for the remaining
		critical parameters. If $\mathcal U=X$ and $A=\R$, only
		\textup{(a)} and \col{blue}{\textup{(b)}} remain.
	\end{corollary}
	\begin{proof}
		Proposition~\ref{prop:bf-parity} turns the sign change into
		$\sigma(T,\alpha_0)=-1$. Local bifurcation follows from
		Corollary~\ref{cor:bf-bifurcation}; the alternatives follow from
		Corollary~\ref{thm:rabinowitz-global-alternative}.
	\end{proof}

\TBrev{We now apply the sign criterion to the transversality condition of Crandall and Rabinowitz
\cite[Theorem~1.7]{crandall:rabinowitz:71}. For the classical local theory see
\cite[Sections~I.2 and I.5--I.6]{Kielhoefer2012}, and for a global result in the Fredholm setting see
\cite[Theorem~6.2]{lopezgomez:16}. Here $\dot T(\alpha_0)$ denotes the parameter derivative in the operator norm.}

\begin{corollary}[A global Crandall--Rabinowitz theorem]
	\label{thm:global-cr-balance}
	Assume \textup{(H0)--(H2)} and \textup{(H3$'$)}. Let $\alpha_0\in\operatorname{int}A$ satisfy
\begin{enumerate}
\item[$(cr1)$] $N(T(\alpha_0))=\operatorname{span}\{u_0\}$ for some $u_0\neq0$;
\item[$(cr2)$] $T$ is differentiable at $\alpha_0$ in the operator norm and $\dot T(\alpha_0)u_0\notin R(T(\alpha_0))$.
\end{enumerate}
	Then $\alpha_0$ is isolated in $\Sigma$ and $\sigma(T,\alpha_0)=-1$, so the conclusions of
	Corollaries~\ref{cor:local-continuum} and~\ref{cor:rabinowitz-beta} hold at $\alpha_0$. Suppose, in addition, that
    the connected components $(K_i)_{i\in\mathfrak K}$ of $\Sigma$ form a locally
    finite family in $A$ and that the connected component $\cC$ of $\cS^\sharp$
    containing $(0,\alpha_0)$ is compact and contained in
    $\mathcal U\times\operatorname{int}A$. Write $K_{i_0}=\{\alpha_0\}$.
    \col{blue}{Let} $[a_i,b_i]$, $i\in I(\cC)$, be isolating intervals as in
	Corollary~\ref{thm:sum-J-parity-compact}. Then
	\begin{equation}
		\label{eq:gcr-balance}
		\col{blue}{\sum_{i\in I(\cC)}\bigl(e(b_i)-e(a_i)\bigr)=0,}
	\end{equation}
	and $\cC$ contains an odd number of sets $\cT_i$, $i\neq i_0$, with \col{blue}{$\sigma(T,[a_i,b_i])=-1$. If such a $K_i$ is a singleton $\{\alpha_i\}$ and $[a_i,b_i]$ lies in the construction interval of a local bifurcation function $\beta_i$ at $\alpha_i$, the last condition means $\beta_i(a_i)\beta_i(b_i)<0$.}
\end{corollary}

\begin{proof}
	By Lemma~\ref{lem:weaker-branch-properties}\textup{(a)}, $T(\alpha_0)$ is Fredholm of index zero, so \textup{(cr1)} gives
	$\operatorname{codim}R(T(\alpha_0))=\dim N(T(\alpha_0))=1$. Hence, for the canonical pairing, there is $v\neq0$ with
	$R(T(\alpha_0))=\{x\in X:\iprod{v,x}=0\}$.
	\TBrev{By \eqref{eq:bf-omega}, $\omega(\alpha)\to0$ as $\alpha\to\alpha_0$.
	Since $v$ annihilates $R(T(\alpha_0))$, \eqref{eq:bf-practical-scalar} and \textup{(cr2)} give}
	\[
	\TBrev{\frac{\beta(\alpha)}{\alpha-\alpha_0}
	=\iprod{v,\frac{T(\alpha)-T(\alpha_0)}{\alpha-\alpha_0}
		[u_0+\omega(\alpha)]}
	\ \longrightarrow\ \iprod{v,\dot T(\alpha_0)u_0}\neq0.}
	\]
	\TBrev{Thus $\beta$ has opposite signs on the two sides of $\alpha_0$ and no other zero nearby.
	By Theorem~\ref{lem:local-degree-beta}\textup{(a)}, $\alpha_0$ is isolated in $\Sigma$.
	Corollary~\ref{cor:bf-local-parity} gives $\sigma(T,\alpha_0)=-1$, so
	Corollaries~\ref{cor:local-continuum} and~\ref{cor:rabinowitz-beta} apply.}

	\TBrev{Under the additional assumptions, Corollary~\ref{thm:sum-J-parity-compact}
	gives \eqref{eq:gcr-balance} and an even number of intervals of negative parity.
	Since $[a_{i_0},b_{i_0}]$ isolates $\alpha_0$, its parity is $\sigma(T,\alpha_0)=-1$
	by \textup{(P1)} and \textup{(P2)}. Thus an odd number of the other intervals have negative parity.
	The last assertion follows from Proposition~\ref{prop:bf-parity}.}
\end{proof}

\begin{remark}[Comparison with the Fredholm setting]
	\label{rem:global-cr-comparison}
	In \cite[Theorem~6.2]{lopezgomez:16}, the linearization is a $C^1$ path of Fredholm operators of index zero, and the contributions of
	the critical sets are measured by the degree for Fredholm maps.
	\TBrev{Here \textup{(cr2)} requires differentiability of $T$ only at $\alpha_0$.
	Its sole role is to ensure that $\alpha_0$ is an isolated zero of $\beta$ at which
	the sign changes. Under \textup{(H0)--(H2)} and \textup{(H3$'$)}, the same
	bifurcation and continuation conclusions hold at any isolated sign change,
	for example when $\beta(\alpha)=(\alpha-\alpha_0)^3$.
	The balance conclusion still requires the additional hypotheses of
	Corollary~\ref{thm:global-cr-balance}.}
\end{remark}

\section{Bifurcation of periodic orbits}
\label{sec:periodic-orbits}

A periodic orbit is determined by its initial value, which is a fixed
point of the period map. We use this correspondence to study bifurcation
from a prescribed family of periodic orbits. For global continuation we
impose a joint Darbo estimate on the period map. For local bifurcation
we replace this estimate by a bound on the essential spectral radius
of the linearized period map at the critical parameter.

\begingroup
\subsection{The period map and periodic orbits}
\label{subsec:periodic-solutions}

Let $\theta\in\N$. For $t\in\Z$, let $X_t$ be real Banach spaces and let $U_t\subset X_t$ be open sets
with $X_{t+\theta}=X_t$ and $U_{t+\theta}=U_t$. As before, $A\subset\R$ is an interval with nonempty
interior. We consider a $\theta$-periodic family $(F_t)_{t\in\Z}$ of parameter-dependent maps.
For fixed $\alpha\in A$, an \emph{orbit} of this family is a sequence $(u_t)_{t\in\Z}$ with $u_t\in U_t$ and
\begin{equation}
	\label{eq:periodic-deq}
	u_{t+1}=F_t(u_t,\alpha),\qquad t\in\Z.
\end{equation}
We impose the following assumption.
\begin{enumerate}[leftmargin=3.8em,labelsep=0.6em]
	\item[(PO1)] $F_t:U_t\times A\to X_{t+1}$ is continuous, $F_{t+\theta}=F_t$, and
	$F_t(U_t\times A)\subset U_{t+1}$ for every $t\in\Z$.
\end{enumerate}
For $u\in U_0$ and $\alpha\in A$, put $\varphi_\alpha(0;u):=u$ and
$\varphi_\alpha(t+1;u):=F_t(\varphi_\alpha(t;u),\alpha)$ for $0\leq t<\theta$. By \textup{(PO1)}, the
\emph{period map} $\pi(u,\alpha):=\varphi_\alpha(\theta;u)$ is a continuous map
$U_0\times A\to U_0$. Let $\ell_\theta:=X_0\times\cdots\times X_{\theta-1}$ carry the maximum norm
$\|\psi\|_\theta:=\max_{0\leq t<\theta}\|\psi_t\|$, and let
$\ell_\theta(U):=U_0\times\cdots\times U_{\theta-1}$, an open subset of $\ell_\theta$. A
$\theta$-periodic orbit, that is, an orbit with $u_{t+\theta}=u_t$ for all $t\in\Z$, is identified with its
values on one period. Thus $(\psi,\alpha)\in\ell_\theta(U)\times A$ is called a \emph{$\theta$-periodic orbit} if
$\psi_{t+1}=F_t(\psi_t,\alpha)$ for $0\leq t\leq\theta-2$ and $\psi_0=F_{\theta-1}(\psi_{\theta-1},\alpha)$.
Define
\[
R(u,\alpha):=\bigl((\varphi_\alpha(t;u))_{t=0}^{\theta-1},\alpha\bigr)\quad((u,\alpha)\in U_0\times A),
\qquad
P(\psi,\alpha):=(\psi_0,\alpha).
\]
We also use the following assumptions.
\begin{enumerate}[leftmargin=3.8em,labelsep=0.6em]
	\item[(PO2)] $\phi:A\to\ell_\theta(U)$ is continuous, and $(\phi(\alpha),\alpha)$ is a
	$\theta$-periodic orbit for every $\alpha\in A$.
	\item[(PO3)] For every bounded interval $J\subset A$, the period map $\pi$ is bounded on every
	bounded cylinder $B\times J$ with $B\subset U_0$, and there is $k_J\in[0,1)$ such that
	$\chi(\pi(B\times J))\leq k_J\chi(B)$ for every bounded $B\subset U_0$.
	\item[(PO4)] For every $t$, the map $F_t$ is continuously Fr\'echet differentiable with respect to
	$u$ in a neighborhood of $\{(\phi(\alpha)_t,\alpha):\alpha\in A\}$ in $U_t\times A$, and $D_1F_t$
	is continuous in $(u,\alpha)$ in the operator norm.
	\item[(PO5)] For every bounded interval $J\subset A$, every $0\leq t\leq\theta-2$ and every set
	$K\subset U_t$ that is relatively compact in $X_t$, the set $F_t(K\times J)$ is relatively compact
	in $X_{t+1}$.
\end{enumerate}
Under \textup{(PO2)} and \textup{(PO4)}, put
\[
\Xi(\alpha):=D_1F_{\theta-1}(\phi(\alpha)_{\theta-1},\alpha)\cdots D_1F_0(\phi(\alpha)_0,\alpha),
\qquad
T(\alpha):=I_{X_0}-\Xi(\alpha),
\]
let $\Sigma:=\{\alpha\in A:T(\alpha)\text{ is not invertible}\}$, and define
\[
\cS_\theta:=\overline{\{(\psi,\alpha):(\psi,\alpha)\text{ is a $\theta$-periodic orbit},\
\psi\neq\phi(\alpha)\}}^{\,\ell_\theta(U)\times A},
\qquad
\cB_\theta:=\{\alpha\in A:(\phi(\alpha),\alpha)\in\cS_\theta\}.
\]
Finally, put $u^\ast(\alpha):=\phi(\alpha)_0$, let $\mathrm{Fix}:=\{(u,\alpha)\in U_0\times A:\pi(u,\alpha)=u\}$,
let $\mathrm{Per}$ denote the set of $\theta$-periodic orbits, and let $\cS'$ be the closure in
$U_0\times A$ of $\{(u,\alpha)\in\mathrm{Fix}:u\neq u^\ast(\alpha)\}$.

\begin{lemma}[Fixed points and periodic orbits]
	\label{lem:periodic-correspondence}
	Assume \textup{(PO1)} and \textup{(PO2)}.
	\begin{enumerate}
		\item[(a)] The map $R$ is continuous on $U_0\times A$ and restricts to a homeomorphism from
		$\mathrm{Fix}$ onto $\mathrm{Per}$, with inverse $P$. Both sets are relatively closed in
		$U_0\times A$ and in $\ell_\theta(U)\times A$, respectively. The map $u^\ast$ is a continuous
		branch of fixed points of $\pi$, $R(u^\ast(\alpha),\alpha)=(\phi(\alpha),\alpha)$, and
		$R(\cS')=\cS_\theta$. Consequently, $R$ maps the connected components of $\cS'$ onto those of
		$\cS_\theta$, and $\{\alpha:(u^\ast(\alpha),\alpha)\in\cS'\}=\cB_\theta$.
		\item[(b)] Assume, in addition, \textup{(PO5)}. Let $(u_n,\alpha_n)\in U_0\times A$, let the
		parameters $\alpha_n$ lie in a bounded interval $J\subset A$, and let $u_n\to v$ in $X_0$. Then a
		subsequence of $(R(u_n,\alpha_n))$ converges in $\ell_\theta\times\R$ to a point
		$(\psi,\bar\alpha)$ with $\psi_0=v$.
	\end{enumerate}
\end{lemma}

\begin{proof}
	(a) By \textup{(PO1)}, $R$ is a composition of continuous maps with values in
	$\ell_\theta(U)\times A$. Let $(u,\alpha)\in\mathrm{Fix}$ and $\psi_t:=\varphi_\alpha(t;u)$ for
	$0\leq t<\theta$. Then $\psi_{t+1}=F_t(\psi_t,\alpha)$ \TBrev{for $0\leq t\leq\theta-2$, and}
	$F_{\theta-1}(\psi_{\theta-1},\alpha)=\pi(u,\alpha)=u=\psi_0$. Hence $R(\mathrm{Fix})\subset\mathrm{Per}$.
	Conversely, if $(\psi,\alpha)\in\mathrm{Per}$, induction gives $\psi_t=\varphi_\alpha(t;\psi_0)$ for
	$0\leq t<\theta$, and $\pi(\psi_0,\alpha)=F_{\theta-1}(\psi_{\theta-1},\alpha)=\psi_0$. Thus
	$P(\mathrm{Per})\subset\mathrm{Fix}$ and $R\circ P$ is the identity on $\mathrm{Per}$. Since
	$P\circ R$ is the identity on $U_0\times A$, the restriction $R:\mathrm{Fix}\to\mathrm{Per}$ is a
	bijection with continuous inverse $P$. Both sets are zero sets of continuous maps on
	$U_0\times A$ and $\ell_\theta(U)\times A$, respectively, and hence relatively closed. By
	\textup{(PO2)}, $u^\ast$ is continuous, $(u^\ast(\alpha),\alpha)\in\mathrm{Fix}$ and
	$R(u^\ast(\alpha),\alpha)=(\phi(\alpha),\alpha)$. Since $R$ is injective on $\mathrm{Fix}$, a point
	$(u,\alpha)\in\mathrm{Fix}$ satisfies $u\neq u^\ast(\alpha)$ if and only if
	$R(u,\alpha)\neq(\phi(\alpha),\alpha)$. Thus $R$ maps the nontrivial fixed points onto the
	nontrivial periodic orbits. As $\mathrm{Fix}$ and $\mathrm{Per}$ are relatively closed, the
	closures defining $\cS'$ and $\cS_\theta$ are formed inside $\mathrm{Fix}$ and $\mathrm{Per}$,
	where $R$ is a homeomorphism. Hence $R(\cS')=\cS_\theta$. The remaining assertions follow, because
	homeomorphisms preserve connected components.

	(b) The set $K_0:=\{u_n:n\in\N\}\subset U_0$ is relatively compact in $X_0$. Suppose that, for some
	$t\leq\theta-2$, the set $K_t:=\{\varphi_{\alpha_n}(t;u_n):n\in\N\}$ is contained in $U_t$ and
	relatively compact in $X_t$. Then $K_{t+1}\subset F_t(K_t\times J)$ is relatively compact by
	\textup{(PO5)}, and $K_{t+1}\subset U_{t+1}$ by \textup{(PO1)}. Hence all $\theta$ coordinate
	sequences of $R(u_n,\alpha_n)$ are relatively compact, and $(\alpha_n)$ is bounded. Extracting
	subsequences successively, we obtain convergence of all coordinates and of the parameters. The first
	coordinate converges to $v$.
\end{proof}

The initial values $u^\ast(\alpha)=\phi(\alpha)_0$ need not vanish.
We therefore record how the balance principle and its consequences
extend to a nonzero branch of fixed points.

\begin{remark}[A nonzero distinguished branch]
	\label{rem:nonzero-branch}
	Replace \textup{(H0)} by a continuous $u^\ast:A\to\mathcal U$ with
	$F(u^\ast(\alpha),\alpha)=u^\ast(\alpha)$, and \textup{(H3$'$)} by the existence
	of a norm-continuous $S:A\to L(X)$ satisfying, for every compact interval $J\subset A$,
	\[
	\omega_J(r):=\sup_{\substack{\alpha\in J\\0<\|v\|\leq r}}
	\frac{\|F(u^\ast(\alpha)+v,\alpha)-u^\ast(\alpha)-S(\alpha)v\|}{\|v\|}
	\longrightarrow0\qquad(r\downarrow0),
	\]
	where $\overline B_r(u^\ast(\alpha))\subset\mathcal U$ for $\alpha\in J$ and small $r$
	by compactness of $u^\ast(J)$. As in Lemma~\ref{lem:weaker-branch-properties},
	\textup{(H3)} near the graph suffices with $S(\alpha)=D_1F(u^\ast(\alpha),\alpha)$.
	Define $T=I_X-S$ and $\Sigma$ as before, and put
	\begin{align*}
		\cS&:=\overline{\{(u,\alpha)\in\mathcal U\times A:u\neq u^\ast(\alpha),\ G(u,\alpha)=0\}}^{\,\mathcal U\times A},\\
		\cB&:=\{\alpha\in A:(u^\ast(\alpha),\alpha)\in\cS\},\qquad
		\cS^\sharp:=\cS\cup\{(u^\ast(\alpha),\alpha):\alpha\in\Sigma\}.
	\end{align*}
	Then Lemmas~\ref{lem:joint-linearization}--\ref{lem:general-separation},
	Theorem~\ref{thm:block} and Corollaries~\ref{cor:negative-parity-compensation}--\ref{thm:rabinowitz-global-alternative}
    remain valid with $(u^\ast(\alpha),\alpha)$ in place of $(0,\alpha)$.
    For regular $\alpha$ the nonlinear local degree is
    $d(\alpha):=\deg(G_\alpha,B_r(u^\ast(\alpha)),0)$ for small $r>0$.
    The balls used for the linearization in the increment variable remain centered at zero.

	Indeed, the graph of $u^\ast$ is relatively closed in $\mathcal U\times A$, and for every compact
	interval $J\subset A$ the set $u^\ast(J)$ is compact and has positive distance from
	$X\setminus\mathcal U$. In the proof of Lemma~\ref{lem:joint-linearization}, the set
	$\{t^{-1}(F(u^\ast(\alpha)+tx,\alpha)-u^\ast(\alpha)):\alpha\in J,\ x\in B\}$ is contained in
	$t^{-1}\bigl(F((u^\ast(J)+tB)\times J)-u^\ast(J)\bigr)$, whose measure of noncompactness is at most
	$t^{-1}k_J\chi(u^\ast(J)+tB)=k_J\chi(B)$, because $u^\ast(J)$ is compact. In
	Lemma~\ref{lem:weaker-branch-properties}, one argues with $v\mapsto G(u^\ast(\alpha)+v,\alpha)$ for
	fixed $\alpha$. \TBrev{For fixed $p=u^\ast(\alpha)$, the homotopy $H(v,s)=F(v+sp,\alpha)-sp$ on the moving balls $B_r((1-s)p)$ translates the zeros of $G_\alpha$ by $-sp$. Its joint Darbo bound follows from compactness of $[0,1]p$ and \textup{(H2)}, applied to $(B+[0,1]p)\cap\mathcal U$ for bounded $B\subset X$. Thus Property~\ref{d:varying-domains} gives equality of the two local degrees at regular parameters.} In the continuation
	arguments of Corollary~\ref{cor:closed-critical-compact-obstruction} and Theorem~\ref{thm:block},
	the balls about the branch move with $\alpha$. Property~\ref{d:varying-domains} applies to the
	bounded relatively open sets $\{(u,\alpha):\alpha\in[a,b],\ \|u-u^\ast(\alpha)\|<r\}$ and
	$\{(u,\alpha)\in\Omega:\alpha\in J_j,\ \|u-u^\ast(\alpha)\|>\rho\}$. By continuity of $u^\ast$,
	their relative boundaries lie in $\{\|u-u^\ast(\alpha)\|=r\}$ and in
	$\partial\Omega\cup\{\|u-u^\ast(\alpha)\|=\rho\}$, respectively.
	If $Z_{\mathcal J}\neq\varnothing$, use the positive minimum of
	$(u,\alpha)\mapsto\|u-u^\ast(\alpha)\|$ on this compact set to choose $\rho$.
	The compactness argument of Section~\ref{subsec:global-setting} is unchanged.
	The separation argument in Lemma~\ref{lem:general-separation} applies because
	the graph and the augmented solution set are relatively closed.
\end{remark}

\subsection{Global bifurcation of periodic orbits}
\label{subsec:periodic-global}

Lemma~\ref{lem:periodic-correspondence}\textup{(a)} transfers alternatives
\textup{(a)} and \textup{(b)} of Corollary~\ref{thm:rabinowitz-global-alternative}
to periodic orbits. For the boundary alternative we distinguish between
convergence of initial values and convergence of entire orbits.
Condition \textup{(PO5)} allows us to pass from the former to the latter,
as in Lemma~\ref{lem:periodic-correspondence}\textup{(b)}.
Example~\ref{ex:periodic-boundary} shows why this distinction matters.

\begin{theorem}[Rabinowitz-type alternative for periodic orbits]
	\label{thm:periodic-rabinowitz}
	Assume \textup{(PO1)--(PO4)}. Let $[a_0,b_0]\subset\operatorname{int}A$ and $\alpha_0$ satisfy $a_0<\alpha_0<b_0$ and
	$\Sigma\cap[a_0,b_0]=\{\alpha_0\}$. Suppose that $\sigma(T,[a_0,b_0])=-1$. Then
	$\alpha_0\in\cB_\theta$. Let $\cC$ be the connected component of $\cS_\theta$ containing
	$(\phi(\alpha_0),\alpha_0)$, and put $\cC_0:=\{(\psi_0,\alpha):(\psi,\alpha)\in\cC\}$. Then at
	least one of the following alternatives holds:
	\begin{enumerate}
		\item[$(a)$] $\cC$ is unbounded in $\ell_\theta\times\R$;
		\item[$(b)$] there exists $\alpha_1\in\cB_\theta\setminus\{\alpha_0\}$ such that
		$(\phi(\alpha_1),\alpha_1)\in\cC$;
		\item[$(c_0)$] the initial values approach the boundary:
		$\overline{\cC_0}^{\,X_0\times\R}\cap\partial_{X_0\times\R}(U_0\times A)\neq\emptyset$.
	\end{enumerate}
	If, in addition, \textup{(PO5)} holds, then $(c_0)$ may be replaced by
	\begin{enumerate}
		\item[$(c)$] $\overline{\cC}^{\,\ell_\theta\times\R}\cap\partial_{\ell_\theta\times\R}(\ell_\theta(U)\times A)\neq\emptyset$;
		equivalently, $\overline{\cC}^{\,\ell_\theta\times\R}$ contains a point $(\psi,\bar\alpha)$ with
		$(\psi_0,\bar\alpha)\in\partial_{X_0\times\R}(U_0\times A)$.
	\end{enumerate}
	Alternative $(c)$ always implies $(c_0)$. If $U_t=X_t$ for all $t$ and $A=\R$, only $(a)$ and
	$(b)$ remain.
\end{theorem}

\begin{proof}
	We apply Corollary~\ref{thm:rabinowitz-global-alternative}, in the form of
	Remark~\ref{rem:nonzero-branch}, to $F:=\pi$, $X:=X_0$, $\mathcal U:=U_0$ and the branch $u^\ast$.
	\TBrev{We first obtain the alternative for the initial values. We then examine
	which limits of initial values arise from limits of entire periodic orbits.}

	\medskip
	\noindent\TBrev{\emph{Step 1. Verification of the hypotheses for the period map.}}
	By Lemma~\ref{lem:periodic-correspondence}(a), $u^\ast$ is a continuous branch of fixed points.
	\TBrev{Indeed, by \textup{(PO2)}, the orbit starting at $u^\ast(\alpha)=\phi(\alpha)_0$
	satisfies}
	\TBrev{\[
	\varphi_\alpha(s;u^\ast(\alpha))=\phi(\alpha)_s\quad(0\leq s<\theta),
	\qquad \pi(u^\ast(\alpha),\alpha)=u^\ast(\alpha).
	\]}%
	\TBrev{The last identity is the version of \textup{(H0)} in
	Remark~\ref{rem:nonzero-branch}.}
	Condition \textup{(H1)} holds by \textup{(PO1)}, and \textup{(H2)} is \textup{(PO3)}.

	\TBrev{For each $0\leq s<\theta$, let $\mathcal N_s$ be a relatively open
	neighborhood of the graph of $\alpha\mapsto\phi(\alpha)_s$ in $U_s\times A$
	on which \textup{(PO4)} holds for $F_s$. Put}
	\TBrev{\[
	\mathcal N:=\bigcap_{s=0}^{\theta-1}
	\bigl\{(u,\alpha)\in U_0\times A:
	(\varphi_\alpha(s;u),\alpha)\in\mathcal N_s\bigr\}.
	\]}%
	\TBrev{Each partial orbit depends continuously on $(u,\alpha)$ by \textup{(PO1)}.
	Thus $\mathcal N$ is relatively open in $U_0\times A$ and, by the identities above,
	contains the graph of $u^\ast$.}
	On $\mathcal N$, the chain rule shows that $\pi$ is continuously differentiable
	with respect to $u$, with
	\[
	D_1\pi(u,\alpha)=D_1F_{\theta-1}(\varphi_\alpha(\theta-1;u),\alpha)\cdots D_1F_0(u,\alpha).
	\]
	\TBrev{Each factor is continuous in $(u,\alpha)$ in the operator norm by
	\textup{(PO4)}, and so is the finite product.}
	Thus \textup{(H3)} holds in a neighborhood of the graph of $u^\ast$, and
	Remark~\ref{rem:nonzero-branch} applies with
	\[
	S(\alpha)=D_1\pi(u^\ast(\alpha),\alpha)=\Xi(\alpha).
	\]
	\TBrev{In particular, the state derivative of $u\mapsto u-\pi(u,\alpha)$
	at $u^\ast(\alpha)$ is precisely $T(\alpha)=I_{X_0}-\Xi(\alpha)$.
	Hence the critical set $\Sigma$, the isolating interval $[a_0,b_0]$ and
	the parity $\sigma(T,[a_0,b_0])=-1$ are the same for the fixed-point
	problem and the periodic-orbit problem.}

	\medskip
	\noindent\TBrev{\emph{Step 2. Bifurcation and the three alternatives for initial values.}}
	\TBrev{Corollary~\ref{thm:rabinowitz-global-alternative} first gives
	$(u^\ast(\alpha_0),\alpha_0)\in\cS'$. By Lemma~\ref{lem:periodic-correspondence}(a),}
	\TBrev{\[
	(\phi(\alpha_0),\alpha_0)=R(u^\ast(\alpha_0),\alpha_0)
	\in R(\cS')=\cS_\theta.
	\]}%
	\TBrev{This proves $\alpha_0\in\cB_\theta$.}
	Let $\cC'$ be the connected component of $\cS'$ containing $(u^\ast(\alpha_0),\alpha_0)$.
	\TBrev{The restriction of $R$ to $\cS'$ is a homeomorphism onto $\cS_\theta$
	with inverse $P$. It sends $\cC'$ onto the component containing
	$(\phi(\alpha_0),\alpha_0)$, so}
	\[
	R(\cC')=\cC,\qquad \cC'=P(\cC)=\cC_0.
	\]
	\TBrev{We consider the three possibilities for $\cC'$ given by
	Corollary~\ref{thm:rabinowitz-global-alternative}.}

	\begin{enumerate}[leftmargin=3em]
		\item[$(a')$] $\cC'$ is unbounded in $X_0\times\R$.
		\TBrev{For every $(\psi,\alpha)\in\cC$ we have}
		\TBrev{\[
		\max\{\|\psi_0\|,|\alpha|\}\leq\max\{\|\psi\|_\theta,|\alpha|\}.
		\]}%
		\TBrev{If $\cC$ were bounded, then $P(\cC)=\cC'$ would be bounded as well.
		Thus \textup{(a)} holds.}

		\item[$(b')$] $(u^\ast(\alpha_1),\alpha_1)\in\cC'$ for some $\alpha_1\neq\alpha_0$.
		\TBrev{Since $\cC'\subset\cS'$, Lemma~\ref{lem:periodic-correspondence}(a)
		gives $\alpha_1\in\cB_\theta$. Moreover,}
		\TBrev{\[
		(\phi(\alpha_1),\alpha_1)=R(u^\ast(\alpha_1),\alpha_1)\in R(\cC')=\cC.
		\]}%
		\TBrev{This proves \textup{(b)}.}

		\item[$(c')$] $\overline{\cC'}^{\,X_0\times\R}
		\cap\partial_{X_0\times\R}(U_0\times A)\neq\emptyset$.
		\TBrev{Since $\cC'=\cC_0$, this is exactly $(c_0)$.}
	\end{enumerate}
	\TBrev{This proves the first assertion under \textup{(PO1)--(PO4)}.}

	\medskip
	\noindent\TBrev{\emph{Step 3. The two formulations of \textup{(c)} and the implication
	$(c)\Rightarrow(c_0)$.}}
	\TBrev{Write $D_0:=U_0\times A$ and $D_\theta:=\ell_\theta(U)\times A$.
	In the remainder of the proof, closures and boundaries for initial values
	are taken in $X_0\times\R$ and those for orbits in $\ell_\theta\times\R$.
	The projection $P(\psi,\alpha)=(\psi_0,\alpha)$ is continuous on the
	whole ambient space. Hence}
	\TBrev{\[
	P(\overline{\cC})\subseteq\overline{P(\cC)}=\overline{\cC_0}.
	\]}%
	\TBrev{We claim that for every $(\psi,\bar\alpha)\in\overline{\cC}$,}
	\TBrev{\[
	(\psi,\bar\alpha)\in\partial D_\theta
	\quad\Longleftrightarrow\quad
	(\psi_0,\bar\alpha)\in\partial D_0.
	\]}%

	\TBrev{Indeed, if $(\psi_0,\bar\alpha)\in\partial D_0$, then
	$(\psi_0,\bar\alpha)\notin U_0\times\operatorname{int}A$.
	Consequently $(\psi,\bar\alpha)$ cannot belong to
	$\operatorname{int}D_\theta=\ell_\theta(U)\times\operatorname{int}A$.
	Since it belongs to $\overline{\cC}\subseteq\overline{D_\theta}$,
	it lies on $\partial D_\theta$.}

	\TBrev{Conversely, suppose that $(\psi,\bar\alpha)\in\overline{\cC}\cap\partial D_\theta$.
	There is a sequence $(\psi^n,\alpha_n)\in\cC$ converging to $(\psi,\bar\alpha)$.}
	Then $(\psi^n_0,\alpha_n)\in\cC_0$ converges to $(\psi_0,\bar\alpha)$.
	If $(\psi_0,\bar\alpha)$ belonged to $U_0\times\operatorname{int}A$, then,
	since $R\circ P$ is the identity on $\mathrm{Per}\supset\cC$, continuity of $R$ would give
	\[
	(\psi^n,\alpha_n)=R(\psi^n_0,\alpha_n)\longrightarrow
	R(\psi_0,\bar\alpha)\in\ell_\theta(U)\times\operatorname{int}A.
	\]
	\TBrev{Uniqueness of the limit would place $(\psi,\bar\alpha)$ in
	$\operatorname{int}D_\theta$, a contradiction. Thus $(\psi_0,\bar\alpha)$
	belongs to $\overline{D_0}$ but lies outside $\operatorname{int}D_0$,
	proving the claim. In particular,}
	\TBrev{\[
	P(\overline{\cC}\cap\partial D_\theta)
	\subseteq\overline{\cC_0}\cap\partial D_0.
	\]}%
	\TBrev{This proves $(c)\Rightarrow(c_0)$ without using \textup{(PO5)}.}

	\medskip
	\noindent\TBrev{\emph{Step 4. Passage from $(c_0)$ to \textup{(c)} under \textup{(PO5)}.}}
	\TBrev{We now show that \textup{(PO5)} gives the reverse inclusion
	$\overline{\cC_0}\subseteq P(\overline{\cC})$.
	Let $(v,\bar\alpha)\in\overline{\cC_0}$ and choose a sequence}
	\TBrev{\[
	(u_n,\alpha_n)\in\cC_0,\qquad (u_n,\alpha_n)\longrightarrow(v,\bar\alpha)
	\quad\text{in }X_0\times\R.
	\]}%
	\TBrev{We cannot in general evaluate $R$ at $(v,\bar\alpha)$, since the limit
	may lie outside $D_0$. However, the convergence of $(\alpha_n)$ ensures
	that $J:=\operatorname{conv}\{\alpha_n:n\in\N\}$ is a bounded interval
	contained in $A$, even if $\bar\alpha\notin A$.}

	\TBrev{Since $u_n\to v$ and $\alpha_n\to\bar\alpha$, Lemma~\ref{lem:periodic-correspondence}\textup{(b)}
	now gives a subsequence such that}
	\TBrev{\[
	R(u_{n_k},\alpha_{n_k})\longrightarrow(\psi,\bar\alpha)
	\quad\text{in }\ell_\theta\times\R,\qquad \psi_0=v.
	\]}%
	\TBrev{Here the parameter limit is $\bar\alpha$ because the original sequence
	of parameters already converges. Since $R(\cC_0)=\cC$, the limit belongs to
	$\overline{\cC}$ and projects onto $(v,\bar\alpha)$. This proves}
	\TBrev{\[
	P(\overline{\cC})=\overline{\cC_0}.
	\]}%
	\TBrev{In particular, if $(c_0)$ holds, we may take
	$(v,\bar\alpha)\in\overline{\cC_0}\cap\partial D_0$.
	The corresponding limit $(\psi,\bar\alpha)\in\overline{\cC}$
	then lies on $\partial D_\theta$ by Step~3. This proves \textup{(c)}.}

	If $U_t=X_t$ for all $t$ and $A=\R$, both boundaries are empty.
	\TBrev{Hence only \textup{(a)} and \textup{(b)} remain.}
\end{proof}

\begin{remark}[On the hypotheses]
	\label{rem:periodic-hypotheses}
	(i) By Proposition~\ref{prop:bf-parity} and Corollary~\ref{cor:bf-local-parity}, applied to $\pi$
	along $u^\ast$ as in the paragraph on a nonzero distinguished branch after
	Corollary~\ref{cor:bf-bifurcation}, the hypothesis $\sigma(T,[a_0,b_0])=-1$ holds if and only if a
	local bifurcation function of the period map changes sign at $\alpha_0$.

	(ii) Condition \textup{(PO5)} holds if, for $0\leq t\leq\theta-2$, every bounded $B\subset U_t$ and
	every bounded interval $J\subset A$, the map $F_t$ is uniformly continuous on $B\times J$, since
	uniformly continuous maps send totally bounded sets to totally bounded sets. It also holds if
	$\chi(F_t(B\times J))\leq L_{t,J}\chi(B)$ for all bounded $B\subset U_t$, with constants
	$L_{t,J}<\infty$ that need not be smaller than one.

	(iii) Only the period map enters \textup{(PO3)}. The individual maps $F_t$ need not be set
	contractions. See Figure~\ref{fig:periodic-hypotheses}.
\end{remark}

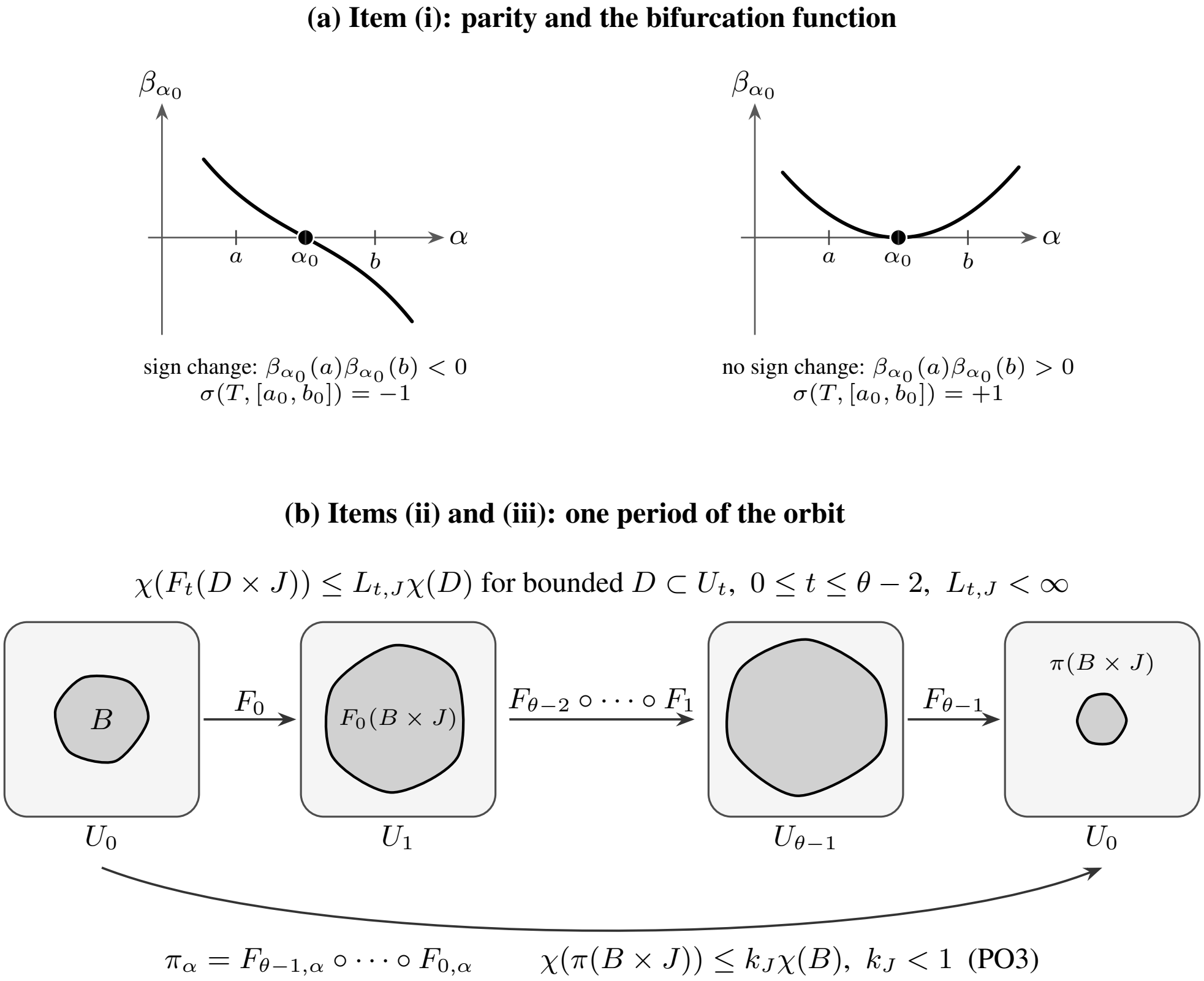
\begin{figure}[!htb]
    \centering
\begin{tikzpicture}[
  font=\small,inner sep=1.2pt,
  case title/.style={font=\small\bfseries,inner sep=0pt},
  axis/.style={draw=black!65,line width=.5pt,-{Stealth[length=1.8mm]}},
  graph/.style={draw=black,line width=1.1pt,line cap=round},
  tick/.style={draw=black!75,line width=.5pt},
  ticklabel/.style={font=\scriptsize,inner sep=1pt,anchor=north},
  bif/.style={circle,fill=black,draw=white,line width=.55pt,inner sep=0pt,minimum size=5pt},
  space/.style={draw=black!70,line width=.6pt,rounded corners=7pt,fill=black!4},
  blob/.style={draw=black,line width=.8pt,fill=black!18},
  map/.style={draw=black!80,line width=.7pt,-{Stealth[length=2mm]}}
]
  \begin{scope}[x=1cm,y=1cm]
    \node[case title] at (6.6,2.35) {(a) Item (i): parity and the bifurcation function};
    \foreach \hpos/\kind in {1.7/1,8.1/2}{
      \begin{scope}[xshift=\hpos cm]
        \draw[axis] (0,0)--(3.2,0) node[right] {$\alpha$};
        \draw[axis] (.15,-1.05)--(.15,1.45) node[above] {$\beta_{\alpha_0}$};
        \ifnum\kind=1
          \draw[graph] plot[domain=.6:2.85,samples=60] (\x,{-.55*(\x-1.7)-.18*(\x-1.7)^3});
          \node[font=\scriptsize,align=center] at (1.7,-1.55)
            {sign change: $\beta_{\alpha_0}(a)\beta_{\alpha_0}(b)<0$\\ $\sigma(T,[a_0,b_0])=-1$};
        \else
          \draw[graph] plot[domain=.45:3.0,samples=60] (\x,{.45*(\x-1.7)^2});
          \node[font=\scriptsize,align=center] at (1.7,-1.55)
            {no sign change: $\beta_{\alpha_0}(a)\beta_{\alpha_0}(b)>0$\\ $\sigma(T,[a_0,b_0])=+1$};
        \fi
        \node[bif] at (1.7,0) {};
        \foreach \t/\lab in {.95/a,1.7/\alpha_0,2.45/b}{
          \draw[tick] (\t,-.08)--(\t,.08);
          \node[ticklabel] at (\t,-.12) {$\lab$};
        }
      \end{scope}
    }
  \end{scope}

  \begin{scope}[yshift=-5.2cm]
    \node[case title] at (6.2,2.2) {(b) Items (ii) and (iii): one period of the orbit};
    \foreach \cx/\lab in {1.2/U_0,4.4/U_1,8.8/U_{\theta-1},12.0/U_0}{
      \draw[space] (\cx-1.05,-1.05) rectangle (\cx+1.05,1.05);
      \node[anchor=north] at (\cx,-1.1) {$\lab$};
    }
    \def\blobshape{(.5,0) (.3,.4) (-.2,.45) (-.5,.1) (-.35,-.35) (.15,-.45)}
    \draw[blob,shift={(1.2,0)},scale=1.0] plot[smooth cycle] coordinates {\blobshape};
    \node at (1.2,0) {$B$};
    \draw[blob,shift={(4.4,0)},scale=1.6,rotate=40] plot[smooth cycle] coordinates {\blobshape};
    \draw[blob,shift={(8.8,0)},scale=1.75,rotate=-25] plot[smooth cycle] coordinates {\blobshape};
    \draw[blob,shift={(12.0,0)},scale=.55,rotate=70] plot[smooth cycle] coordinates {\blobshape};
    \node[font=\scriptsize,align=center] at (4.4,0) {$F_0(B\times J)$};
    \node[font=\scriptsize] at (12.0,.6) {$\pi(B\times J)$};
    \draw[map] (2.3,0)--(3.3,0) node[midway,above] {$F_0$};
    \draw[map] (5.6,0)--(7.6,0) node[midway,above] {$F_{\theta-2}\circ\cdots\circ F_1$};
    \draw[map] (9.9,0)--(10.9,0) node[midway,above] {$F_{\theta-1}$};
    \draw[map] (1.2,-1.6) .. controls (3.5,-2.5) and (9.7,-2.5) .. (12.0,-1.6);
    \node[anchor=north] at (6.6,-2.4)
      {$\pi_\alpha=F_{\theta-1,\alpha}\circ\cdots\circ F_{0,\alpha}$ \qquad $\chi(\pi(B\times J))\le k_J\chi(B)$,\ \ $k_J<1$ \ \textup{(PO3)}};
    \node[anchor=south] at (6.6,1.25)
      {$\chi(F_t(D\times J))\le L_{t,J}\chi(D)$ for bounded $D\subset U_t$, \ $0\le t\le\theta-2$, \ $L_{t,J}<\infty$};
  \end{scope}
\end{tikzpicture}
    \caption[The hypotheses on the period map]{%
    Remark~\ref{rem:periodic-hypotheses}. (a) Item (i): negative parity on $[a_0,b_0]$
    means that a local bifurcation function $\beta_{\alpha_0}$ of the period map changes sign at
    $\alpha_0$ (left); without a sign change the parity is $+1$ (right).
    (b) For each $\alpha\in J$, the same parameter is used at every step,
    with $F_{t,\alpha}=F_t(\cdot,\alpha)$ and $\pi_\alpha=\pi(\cdot,\alpha)$.
    The shaded sets represent the images of $B$ as $\alpha$ ranges over $J$.
    The bound above the diagram suffices for \textup{(PO5)} even when $L_{t,J}>1$.
    The joint contraction estimate in \textup{(PO3)} concerns the period map alone.}
    \label{fig:periodic-hypotheses}
\end{figure}

\begin{example}[Condition \textup{(PO5)} cannot be omitted]
	\label{ex:periodic-boundary}
	Let $X_t:=\R\times\ell^2$ with the norm $\|(x,y)\|:=\max\{|x|,\|y\|_2\}$, let $U_t:=X_t$,
	$\theta:=2$ and $A:=(0,1)$, and let $(e_n)$ denote the standard unit vectors of $\ell^2$. Define a
	continuous map $g:(0,1)\to\ell^2$ by $g(\alpha):=e_2$ for $\alpha\leq\frac12$ and
	\[
	g(\alpha):=(1-s)e_n+se_{n+1}\quad\text{for}\quad
	\alpha=(1-s)\Bigl(1-\frac1n\Bigr)+s\Bigl(1-\frac1{n+1}\Bigr),\ s\in[0,1],\ n\geq2.
	\]
	Then $1/\sqrt2\leq\|g(\alpha)\|_2\leq1$, and $(g(\alpha_k))$ has no convergent subsequence whenever
	$\alpha_k\to1$: every coordinate of $g(\alpha_k)$ eventually vanishes, so a norm limit would be zero, which is impossible.
	Put
	\[
	F_0((x,y),\alpha):=(x,\,x\,g(\alpha)),\qquad
	F_1((x,y),\alpha):=\bigl((\tfrac12+\alpha)x-x^3,\,0\bigr),
	\]
	and extend these maps $2$-periodically. Conditions \textup{(PO1)}, \textup{(PO2)} with $\phi\equiv0$,
	and \textup{(PO4)} hold, and $\pi((x,y),\alpha)=\bigl((\tfrac12+\alpha)x-x^3,\,0\bigr)$.
	Since $\pi$ takes values in $\R\times\{0\}$ and is bounded on bounded sets, \textup{(PO3)} holds with
	$k_J=0$. The period operator is $\Xi(\alpha)(\xi,\eta)=((\frac12+\alpha)\xi,0)$. Hence
	$\Sigma=\{\frac12\}$, and \eqref{eq:sc-parity-spectral} gives $\sigma(T,[a_0,b_0])=-1$ whenever
	$0<a_0<\frac12<b_0<1$. The nontrivial $2$-periodic orbits are
	\[
	\psi=\bigl((x,0),\,(x,xg(\alpha))\bigr),\qquad x^2=\alpha-\tfrac12,\quad \tfrac12<\alpha<1.
	\]
	The component $\cC$ through $(0,\frac12)$ satisfies $\|\psi\|_\theta<1/\sqrt2$ and contains no
	other point of the trivial branch. Its closure in $\ell_\theta\times\R$ contains no point with
	$\alpha\in\{0,1\}$, since \TBrev{along $\cC$ we have $\alpha\geq\frac12$}, and as $\alpha\to1$ we have
	$|x|\to1/\sqrt2$ while $(xg(\alpha))$ has no convergent subsequence. Thus $(a)$, $(b)$ and $(c)$
	fail. Alternative $(c_0)$ holds, because $\overline{\cC_0}$ contains $((\pm1/\sqrt2,0),1)$.
	Condition \textup{(PO5)} fails, since $F_0(\{(1,0)\}\times[\frac12,1))=\{(1,g(\alpha)):\frac12\leq\alpha<1\}$
	is not relatively compact.
\end{example}
\endgroup

\begingroup
\subsection{Local bifurcation of periodic orbits}
\label{subsec:periodic-local}

For local bifurcation under \textup{(PO2)}, \textup{(PO4)} and continuity,
$r_{\mathrm{ess}}(\Xi(\alpha_0))<1$ at the isolated critical point of negative parity
yields a local strict set contraction estimate in an equivalent norm.
Neither \textup{(PO3)} nor the inclusions $F_t(U_t\times A)\subset U_{t+1}$
of Theorem~\ref{thm:periodic-rabinowitz} are needed.
Equivalent norms preserve the spectrum and essential spectral radius (computed on the
complexification), Fredholm properties and Fitzpatrick--Pejsachowicz parity $\sigma_{\mathrm{FP}}$.
For $r_{\mathrm{ess}}(S)<1$, the finitely many eigenvalues of $S\in L(X)$ in $(1,\infty)$
are isolated with finite algebraic multiplicities whose sum is denoted by $\nu(S)$
as in Theorem~\ref{thm:sc-spectral}. We use $\chi_\ast$ and $q_{\chi_\ast}$ for the
quantities associated with $\|\cdot\|_\ast$.

\begin{lemma}[Local renorming]
	\label{lem:local-renorming}
	\begin{enumerate}
		\item[(a)] If $L\in L(X)$ satisfies $r_{\mathrm{ess}}(L)<1$, then there is an equivalent norm $\|\cdot\|_\ast$
		on $X$ such that $q_{\chi_\ast}(L)<1$.
		\item[(b)] Let $\Lambda$ be a topological space, let $\lambda\mapsto S(\lambda)\in L(X)$ be continuous in the
		operator norm, and let $r_{\mathrm{ess}}(S(\lambda_0))<1$ for some $\lambda_0\in\Lambda$. Then there are an open
		neighborhood $\Lambda_0$ of $\lambda_0$, an equivalent norm $\|\cdot\|_\ast$ on $X$ and $k\in[0,1)$ such that
		$q_{\chi_\ast}(S(\lambda))\leq k$ for every $\lambda\in\Lambda_0$. If, in addition, $K\subset\Lambda_0$ is
		compact, then
		\begin{equation}
			\label{eq:local-renorming-joint}
			\chi_\ast\bigl(\{S(\lambda)x:\lambda\in K,\ x\in M\}\bigr)\leq k\,\chi_\ast(M)
			\qquad\text{for every bounded }M\subset X.
		\end{equation}
	\end{enumerate}
\end{lemma}

\begin{proof}
	(a) By Nussbaum's formula $r_{\mathrm{ess}}(L)=\lim_{n\to\infty}q_\chi(L^n)^{1/n}$ \cite{Nussbaum1970}, there are
	$N\in\N$ and $q\in(0,1)$ with $q_\chi(L^N)<q$. Put $\gamma:=q^{-1/N}>1$ and
	\[
	\|x\|_\ast:=\max_{0\leq i\leq N-1}\gamma^i\|L^ix\|\qquad(x\in X).
	\]
	Then $\|x\|\leq\|x\|_\ast\leq c\|x\|$ with $c:=\max_{0\leq i\leq N-1}\gamma^i\|L^i\|$, so the two norms are
	equivalent. We claim that
	\begin{equation}
		\label{eq:local-renorming-max}
		\chi_\ast(M)=\max_{0\leq i\leq N-1}\gamma^i\chi(L^iM)\qquad\text{for every bounded }M\subset X.
	\end{equation}
	Each map $\gamma^iL^i$ is $1$-Lipschitz from $(X,\|\cdot\|_\ast)$ to $(X,\|\cdot\|)$, which gives the inequality
	$\geq$. Conversely, let $d$ exceed the right-hand side. Cover each set $\gamma^iL^iM$ by finitely many sets of
	diameter at most $d$, pull these covers back to $M$ and take their common refinement. Every member of this finite
	cover of $M$ has $\|\cdot\|_\ast$-diameter at most $d$, which proves \eqref{eq:local-renorming-max}. Applying
	\eqref{eq:local-renorming-max} to $LM$ and using $\gamma^N\chi(L^NM)\leq\gamma^Nq\,\chi(M)=\chi(M)$, we obtain
	\[
	\chi_\ast(LM)=\gamma^{-1}\max_{1\leq i\leq N}\gamma^i\chi(L^iM)
	\leq\gamma^{-1}\max_{0\leq i\leq N-1}\gamma^i\chi(L^iM)=\gamma^{-1}\chi_\ast(M).
	\]
	Hence $q_{\chi_\ast}(L)\leq\gamma^{-1}<1$.

	(b) Apply (a) to $L:=S(\lambda_0)$ and put $k_0:=q_{\chi_\ast}(L)<1$. By \eqref{eq:sc-q-rules}, used for the norm
	$\|\cdot\|_\ast$, we have $q_{\chi_\ast}(S(\lambda))\leq k_0+\|S(\lambda)-L\|_\ast$, where $\|\cdot\|_\ast$ also
	denotes the induced operator norm. Since the norms are equivalent, $\lambda\mapsto S(\lambda)$ is continuous in this
	operator norm. Hence $\Lambda_0:=\{\lambda\in\Lambda:\|S(\lambda)-L\|_\ast<\frac{1-k_0}2\}$ and $k:=\frac{1+k_0}2$
	have the asserted properties. Now let $K\subset\Lambda_0$ be compact, let $M\subset X$ be nonempty and bounded, put
	$\varrho:=\sup_{x\in M}\|x\|_\ast$, and let $\delta>0$. The set $\{S(\lambda):\lambda\in K\}$ is compact in the
	operator norm and therefore has a finite $\delta$-net $S(\lambda_1),\ldots,S(\lambda_m)$ with $\lambda_j\in K$. Then
	\[
	\{S(\lambda)x:\lambda\in K,\ x\in M\}\subset\bigcup_{j=1}^mS(\lambda_j)M+\{y\in X:\|y\|_\ast\leq\delta\varrho\},
	\]
	and the union and subadditivity rules for $\chi_\ast$ give the bound $k\chi_\ast(M)+2\delta\varrho$. Letting
	$\delta\downarrow0$ yields \eqref{eq:local-renorming-joint}.
\end{proof}

\begin{remark}[On the renorming]
	\label{rem:local-renorming}
	\TBrev{For the renorming problem in complex Banach spaces, see Leggett~\cite{leggett:73}. The proof of part~(a) above uses Nussbaum's formula.} The neighborhood $\Lambda_0$ in~(b) \TBrev{cannot in general be enlarged to cover an arbitrary prescribed compact parameter interval}, even if $r_{\mathrm{ess}}(S(\lambda))<1$ for all $\lambda$.
	Indeed, let $E$ be an infinite-dimensional Banach space, $X:=E\oplus E$ with the maximum norm, and
	\[
	S(\lambda):=\begin{pmatrix}0&\sqrt2(1-\lambda)I_E\\ \sqrt2\lambda I_E&0\end{pmatrix}\qquad(0\leq\lambda\leq1).
	\]
	Then $S(\lambda)^2=2\lambda(1-\lambda)I_X$, hence $r_{\mathrm{ess}}(S(\lambda))=\sqrt{2\lambda(1-\lambda)}\leq1/\sqrt2$.
	If one equivalent norm made $S(0)$ and $S(1)$ strict set contractions, then $q_{\chi_\ast}(S(0)S(1))<1$. But
	$S(0)S(1)=2I_E\oplus0$ has essential spectral radius $2$, and $r_{\mathrm{ess}}\leq q_{\chi_\ast}$ for every
	equivalent norm by Nussbaum's formula, a contradiction.
\end{remark}

If the inclusion $F_t(U_t\times A)\subset U_{t+1}$ in \textup{(PO1)} is dropped, the partial orbits
$\varphi_\alpha(t;u)$ are still defined for $0\leq t\leq\theta$ on the set
\[
\mathcal D:=\{(u,\alpha)\in U_0\times A:\varphi_\alpha(t;u)\in U_t\text{ for }0<t<\theta\},
\]
which is relatively open in $U_0\times A$ by continuity, and the period map $\pi(u,\alpha):=\varphi_\alpha(\theta;u)$ is continuous on
$\mathcal D$ with values in $X_0$. The definitions of $\theta$-periodic orbits, of $\Xi$, $T$, $\Sigma$, $\cS_\theta$
and $\cB_\theta$ do not use the inclusion, and, as in Lemma~\ref{lem:periodic-correspondence}(a), $R$ is continuous on
$\mathcal D$ and maps the fixed points of $\pi$ in $\mathcal D$ onto the $\theta$-periodic orbits.

\begin{theorem}[Local bifurcation of periodic orbits]
	\label{thm:periodic-local}
	Assume \textup{(PO1)} without the inclusion $F_t(U_t\times A)\subset U_{t+1}$, \textup{(PO2)} and \textup{(PO4)}.
	Let $[a_0,b_0]\subset\operatorname{int}A$ and $\alpha_0$ satisfy
	$a_0<\alpha_0<b_0$ and $\Sigma\cap[a_0,b_0]=\{\alpha_0\}$.
	Assume $r_{\mathrm{ess}}(\Xi(\alpha))<1$ for every $\alpha\in[a_0,b_0]$.
	Then $T(\alpha)$ is Fredholm of index zero for
	$\alpha\in[a_0,b_0]$, and the following conditions are equivalent:
	\begin{enumerate}
		\item[(i)] $\sigma_{\mathrm{FP}}(T,[a_0,b_0])=-1$;
		\item[(ii)] $\nu(\Xi(a_0))+\nu(\Xi(b_0))$ is odd.
	\end{enumerate}
	If they hold, then $\alpha_0\in\cB_\theta$, and there is $\rho_0>0$ such that the connected component $\cC$ of
	$\cS_\theta$ containing $(\phi(\alpha_0),\alpha_0)$ meets $\{(\psi,\alpha)\in\ell_\theta(U)\times A:\|\psi-\phi(\alpha)\|_\theta=\rho\}$
	for every $\rho\in(0,\rho_0)$.
\end{theorem}

Such an interval $[a_0,b_0]$ exists whenever $\alpha_0\in\operatorname{int}A$ is isolated in $\Sigma$ and
$r_{\mathrm{ess}}(\Xi(\alpha_0))<1$, because $\Xi$ is norm-continuous and $r_{\mathrm{ess}}$ is upper semicontinuous
\cite{Nussbaum1970}.

\begin{proof}
	For $\alpha\in[a_0,b_0]$ and $t\in[0,1]$, the operator $I_{X_0}-t\,\Xi(\alpha)$ is Fredholm, since
	$r_{\mathrm{ess}}(t\,\Xi(\alpha))<1$; its index is zero by continuity from $t=0$. In particular, $T(\alpha)$ is
	Fredholm of index zero.

	\emph{Equivalence of \textup{(i)} and \textup{(ii)}.} By Lemma~\ref{lem:local-renorming}(b), every
	$\alpha\in[a_0,b_0]$ has a relatively open neighborhood in $[a_0,b_0]$ on which $\Xi$ is a uniform strict set
	contraction for a suitable equivalent norm. By compactness there are $a_0=c_0<c_1<\cdots<c_m=b_0$ such that each
	$[c_{i-1},c_i]$ lies in one of these neighborhoods; since $\Sigma\cap[a_0,b_0]=\{\alpha_0\}$, we may take all $c_i$
	regular. On $[c_{i-1},c_i]$, Proposition~\ref{prop:sc-fredholm-parity} and \eqref{eq:sc-parity-spectral}, applied
	in the corresponding norm, give $\sigma_{\mathrm{FP}}(T,[c_{i-1},c_i])=(-1)^{\nu(\Xi(c_{i-1}))+\nu(\Xi(c_i))}$,
	because $\sigma_{\mathrm{FP}}$ and $\nu$ do not depend on the norm. Fredholm parity multiplies under
	concatenation at invertible points \cite{fitzpatrick:pejsachowicz:91}. Taking the product over $i$ gives
	$\sigma_{\mathrm{FP}}(T,[a_0,b_0])=(-1)^{\nu(\Xi(a_0))+\nu(\Xi(b_0))}$.

	\emph{Local reduction.} Put $u^\ast(\alpha):=\phi(\alpha)_0$, and let $\mathcal N\subset\mathcal D$ be the set of
	$(u,\alpha)$ such that $(\varphi_\alpha(s;u),\alpha)$ lies in the neighborhood of \textup{(PO4)} for $F_s$, for
	every $0\leq s<\theta$. As in the proof of Theorem~\ref{thm:periodic-rabinowitz}, $\mathcal N$ is relatively open, contains
	the graph of $u^\ast$, and $\pi$ is continuously differentiable with respect to $u$ on $\mathcal N$ with
	$D_1\pi(u^\ast(\alpha),\alpha)=\Xi(\alpha)$. Lemma~\ref{lem:local-renorming}(b), applied to $S:=\Xi$ on
	$\Lambda:=(a_0,b_0)$, gives, after restriction, an open interval $\Lambda_0\ni\alpha_0$, an equivalent norm $\|\cdot\|_\ast$ on $X_0$ and
	$k<1$. Choose a compact interval $J\subset\Lambda_0$ with $\alpha_0\in\operatorname{int}J$, and regular $a<\alpha_0<b$
	with $[a,b]\subset\operatorname{int}J$. Since $T(a)$ and $T(b)$ are invertible, there is $c>0$ with
	$\|T(\alpha)v\|_\ast\geq c\|v\|_\ast$ for $\alpha\in\{a,b\}$ and $v\in X_0$. Fix
	$0<\varepsilon<\min\{\frac{1-k}2,c\}$. Because the graph of $u^\ast$ over $J$ is compact, $\mathcal N$ is relatively open and
	$D_1\pi$ is continuous, there is $r_1>0$ such that $(u^\ast(\alpha)+v,\alpha)\in\mathcal N$ and
	$\|D_1\pi(u^\ast(\alpha)+v,\alpha)-\Xi(\alpha)\|_\ast\leq\varepsilon$ whenever $\|v\|_\ast\leq r_1$ and $\alpha\in J$.
	Define
	\[
	\widehat F(v,\alpha):=\pi(u^\ast(\alpha)+v,\alpha)-u^\ast(\alpha),\qquad
	\widehat R(v,\alpha):=\widehat F(v,\alpha)-\Xi(\alpha)v
	\qquad(\|v\|_\ast\leq r_1,\ \alpha\in J).
	\]
	Then $\widehat F(0,\alpha)=0$, $\widehat F$ is continuous, and $\widehat R(\cdot,\alpha)$ is $\varepsilon$-Lipschitz
	with $\widehat R(0,\alpha)=0$ for every $\alpha\in J$. In particular, $\widehat F$ is bounded, and
	$\|\widehat F(v,\alpha)-\Xi(\alpha)v\|_\ast\leq\varepsilon\|v\|_\ast$; since $\varepsilon$ can be decreased by
	decreasing $r_1$, condition \textup{(H3$'$)} holds with $S=\Xi$. Let $\varnothing\ne M\subset\{\|v\|_\ast<r_1\}$ and
	$d>\chi_\ast(M)$. Cover $M$ by finitely many nonempty subsets of $M$ of $\|\cdot\|_\ast$-diameter at most $d$ and choose a point $v_j$
	in each. Then $\widehat R(M\times J)$ lies in the sum of the compact set $\bigcup_j\widehat R(\{v_j\}\times J)$ and
	the closed $\|\cdot\|_\ast$-ball of radius $\varepsilon d$, so $\chi_\ast(\widehat R(M\times J))\leq2\varepsilon d$.
	Letting $d\downarrow\chi_\ast(M)$ and applying \eqref{eq:local-renorming-joint} with $K=J$ gives
	\[
	\chi_\ast\bigl(\widehat F(M\times J)\bigr)\leq(k+2\varepsilon)\chi_\ast(M),\qquad k+2\varepsilon<1.
	\]
	Thus, in $(X_0,\|\cdot\|_\ast)$, the map $\widehat F$ satisfies \textup{(H0)--(H2)} and \textup{(H3$'$)} on
	$\mathcal U_\rho\times(a,b)$, where $\mathcal U_\rho:=\{v:\|v\|_\ast<\rho\}$ and $0<\rho<r_1$. Its critical set in
	$(a,b)$ is $\{\alpha_0\}$. Moreover, for $\alpha\in\{a,b\}$ and $0<\|v\|_\ast\leq r_1$,
	\[
	\|v-\widehat F(v,\alpha)\|_\ast\geq\|T(\alpha)v\|_\ast-\|\widehat R(v,\alpha)\|_\ast\geq(c-\varepsilon)\|v\|_\ast>0.
	\]

	\emph{Local continuum.} By Proposition~\ref{prop:sc-fredholm-parity} in $(X_0,\|\cdot\|_\ast)$, the parity of
	Corollary~\ref{thm:rabinowitz-global-alternative} on an isolating interval $[a',b']\subset(a,b)$ around $\alpha_0$
	equals $\sigma_{\mathrm{FP}}(T,[a',b'])$, which is $\sigma_{\mathrm{FP}}(T,[a_0,b_0])=-1$, since the outer intervals
	are regular. Fix $\rho\in(0,r_1)$. Corollary~\ref{thm:rabinowitz-global-alternative}, in its \textup{(H3$'$)} form,
	applied to $\widehat F$ on $\mathcal U_\rho\times(a,b)$, shows that $(0,\alpha_0)$ is a bifurcation point of
	$\widehat F$, and its component $\cC_\rho$ satisfies one of the alternatives there. Alternative $(a)$ fails since the
	domain is bounded, and alternative $(b)$ fails since $\cB\subset\Sigma$. Hence the closure $\overline{\cC_\rho}$ in
	$X_0\times\R$ contains a boundary point $(\bar v,\bar\alpha)$ of $\mathcal U_\rho\times(a,b)$.
	Since $\overline{\mathcal U_\rho}\times[a,b]\subset\mathcal U_{r_1}\times\operatorname{int}J$,
	the entire closure $\overline{\cC_\rho}$ lies in the relative closure of the nontrivial fixed points
	in this larger domain. Thus it consists of fixed points, and by
	Lemma~\ref{lem:weaker-branch-properties}\textup{(b)} its only possible trivial point is $(0,\alpha_0)$.
	The endpoint estimate above excludes nonzero fixed points at $a$ and $b$.
	Consequently $\bar\alpha\in(a,b)$ and $\|\bar v\|_\ast=\rho$.

	\emph{Periodic orbits.} The map $\Phi(v,\alpha):=R(u^\ast(\alpha)+v,\alpha)$ is continuous on
	$\{\|v\|_\ast\leq r_1\}\times J$. It maps fixed points of $\widehat F$ with $v\neq0$ to $\theta$-periodic orbits
	$(\psi,\alpha)$ with $\psi_0=u^\ast(\alpha)+v\neq\phi(\alpha)_0$, and $\Phi(0,\alpha_0)=(\phi(\alpha_0),\alpha_0)$.
	Hence $\Phi(\overline{\cC_\rho})$ is a connected subset of $\cS_\theta$ containing $(\phi(\alpha_0),\alpha_0)$, which
	is a limit of nontrivial periodic orbits. Thus $\alpha_0\in\cB_\theta$ and $\Phi(\overline{\cC_\rho})\subset\cC$.
	Choose $c_\ast>0$ with $\|v\|\geq c_\ast\|v\|_\ast$ on $X_0$. The point $(\bar\psi,\bar\alpha):=\Phi(\bar v,\bar\alpha)$
	satisfies $\|\bar\psi-\phi(\bar\alpha)\|_\theta\geq\|\bar v\|\geq c_\ast\rho$. The continuous function
	$(\psi,\alpha)\mapsto\|\psi-\phi(\alpha)\|_\theta$ vanishes at $(\phi(\alpha_0),\alpha_0)$, so on the connected set
	$\Phi(\overline{\cC_\rho})$ it attains every value in $[0,c_\ast\rho]$. Since $\rho\in(0,r_1)$ was arbitrary, the
	assertion holds with $\rho_0:=c_\ast r_1$.
\end{proof}

\begin{remark}[On the hypotheses of Theorem~\ref{thm:periodic-local}]
	\label{rem:periodic-local}
	(i) Neither the joint Darbo estimate \textup{(PO3)} nor the inclusion $F_t(U_t\times A)\subset U_{t+1}$ is used;
	\TBrev{the essential spectral radius bound is needed only at $\alpha_0$ to obtain the local estimate. The negative parity condition is still required for the criterion. The essential spectral radius bound holds, for instance, if some factor}
	$D_1F_t(\phi(\alpha_0)_t,\alpha_0)$ is compact, or if $\Xi(\alpha_0)$ is a strict set contraction.

	(ii) Under the assumptions of Theorem~\ref{thm:periodic-rabinowitz}, the period operators are strict set
	contractions (Lemma~\ref{lem:joint-linearization}), and condition~(ii) is the parity hypothesis of that theorem by
	\eqref{eq:sc-parity-spectral}. With a local bifurcation function of the period map, condition~(i) is a sign
	change, as in Remark~\ref{rem:periodic-hypotheses}(i).
\end{remark}
\endgroup

\section{Applications}
\label{sec:applications}

In two subsequent papers with C.~P{\"o}tzsche, we apply the results of
Section~\ref{sec:periodic-orbits} to population dynamics. The first paper
treats periodic difference equations in Banach spaces. The second uses
this framework to study spatial models with dispersal.

\paragraph{Periodic difference equations.}
Many populations reproduce in discrete generations, and seasonal effects
make their dynamics periodic in time. In~\cite{poetzsche:skiba:topological:26}
we ask when new periodic solutions branch off from a known family of
periodic solutions as a parameter $\alpha$ varies. We construct a real bifurcation
function as the determinant of an $n\times n$ matrix, where $n$ is the geometric
multiplicity of the eigenvalue $1$ of the linearized period map. Its entries
are obtained from a basis of eigenvectors, the corresponding dual vectors
and the solutions of $n$ linear equations. Under the hypotheses of Theorem~\ref{thm:periodic-local}, a sign
change at an isolated interior critical parameter gives local bifurcation.
The paper also examines the limits of criteria based on the linearization alone.
The sign criterion does not require the algebraic multiplicity of the eigenvalue.

Under the joint estimate \textup{(PO3)} and the other hypotheses of
Theorem~\ref{thm:periodic-rabinowitz}, the component is unbounded, meets the
known family at another parameter, or contains a sequence whose initial values
and parameters converge to a point of $\partial(U_0\times A)$.
Under \textup{(PO5)}, the last alternative implies that the closure of the
component meets the boundary in the space of orbits and parameters.
For isolated critical parameters, the signed degree changes on a compact
interior component sum to zero by Corollary~\ref{cor:closed-critical-discrete}
and Remark~\ref{rem:nonzero-branch}. An age-structured population model illustrates these results.

\paragraph{Integrodifference equations.}
The second paper \cite{poetzsche:skiba:IDE} treats integrodifference
equations. They describe populations that grow at each point of a habitat
$\Omega$ and then disperse. A typical example is
\[
u_{t+1}(x)=\vartheta g_t(x,u_t(x),\alpha)
+(1-\vartheta)\int_\Omega k_t(x,y)g_t(y,u_t(y),\alpha)\,{\rm d}\mu(y),
\]
in which a fraction $\vartheta$ of the offspring stays where it was born.
For $\vartheta>0$, the local term need not be compact, so the Leray--Schauder
degree need not apply. At a fixed parameter $\alpha$, suppose the integral
term is compact and $g_t$ is Lipschitz in the state variable with constant
$L_t(\alpha)$ uniform in $x$. Then the measure of noncompactness of the image
of a bounded set is at most $\vartheta L_t(\alpha)$ times that of the set.
The paper gives conditions on the growth functions and dispersal kernels
ensuring the joint estimate \textup{(PO3)} for the period map and
computes the bifurcation function from finitely many linear integral
equations. In a spatial version of the Maynard Smith--Slatkin model, solutions
of period two appear where the theory predicts them, and numerical
continuation confirms this. In a model with three bifurcation points, the
balance identity shows that at least one of the bifurcating continua is
unbounded.

    \section*{Declarations}
    \noindent\textbf{Data availability.} This work is theoretical.
    No datasets were generated or analyzed.\par
    \medskip
    \noindent\textbf{Use of artificial intelligence.} 
    While preparing this paper, the author used ChatGPT (OpenAI) to help edit the language and to critically examine the mathematical arguments.
    The author also used ChatGPT to prepare the figures with the TikZ package.
    The author has reviewed and verified all resulting material and takes full responsibility for the content of the paper.

\end{document}